\ifdefined\WithSupplement\else\def\PaperOnly{1}\fi

\documentclass[11pt,reqno]{amsart}
\usepackage[T1]{fontenc}
\usepackage{amsmath,amssymb,mathtools}
\usepackage{lmodern,mathrsfs}
\usepackage[letterpaper,textwidth=6.18in,textheight=9.19in,centering,headsep=15pt]{geometry}
\usepackage[expansion=false]{microtype}
\usepackage{booktabs,xcolor,tikz}
\usepackage{enumitem}
\definecolor{deep}{HTML}{164F66}
\definecolor{rust}{HTML}{A94C26}
\usepackage[colorlinks=true,linkcolor=deep,citecolor=deep,urlcolor=deep,bookmarksnumbered=true]{hyperref}
\hypersetup{pdftitle={The sign of the square-root terms in the limiting variance of Fricke-Hecke traces},pdfauthor={Yifan Luo, Tianze Wang and Haigang Zhou}}
\setlist[enumerate]{label=\textup{(\roman*)},leftmargin=2.1em,itemsep=3pt,topsep=4pt}
\allowdisplaybreaks[1]
\numberwithin{equation}{section}
\newtheorem{theorem}{Theorem}[section]
\newtheorem{lemma}[theorem]{Lemma}
\newtheorem{prop}[theorem]{Proposition}
\newtheorem{cor}[theorem]{Corollary}
\theoremstyle{remark}
\newtheorem{remark}[theorem]{Remark}
\newcommand{\R}{\mathbb R}

\newcommand{\Z}{\mathbb Z}
\newcommand{\E}{\mathbb E}
\newcommand{\Prob}{\mathbb P}
\newcommand{\A}{\mathcal A}
\newcommand{\K}{\mathcal K}
\newcommand{\Hh}{\mathcal H}
\newcommand{\T}{\mathcal T}
\newcommand{\W}{\mathbf W}
\newcommand{\U}{\mathbf U}
\newcommand{\zz}{\mathbf z}
\newcommand{\ee}{\varepsilon}
\newcommand{\ind}{\mathbf 1}
\newcommand{\leg}[2]{\left(\frac{#1}{#2}\right)}
\newcommand{\norm}[1]{\lVert #1\rVert}
\newcommand{\dd}{\mathrm d}
\newcommand{\new}{\mathrm{new}}
\DeclareMathOperator{\Var}{Var}
\DeclareMathOperator{\Cov}{Cov}
\DeclareMathOperator{\Tr}{Tr}
\newcommand{\doi}[1]{\href{https://doi.org/#1}{\texttt{doi:#1}}}
\newcommand{\arxiv}[1]{\href{https://arxiv.org/abs/#1}{arXiv:#1}}

\title[The variance of Fricke--Hecke traces]{The sign of the square-root terms in the\\
limiting variance of Fricke--Hecke traces}
\date{}
\begin{document}

\author[Yifan Luo, Tianze Wang and Haigang Zhou]{Yifan Luo$^{1}$, Tianze Wang$^{1,2}$ and Haigang Zhou$^{3}$}

\address{$^{1}$Institute of Mathematics, Henan Academy of Sciences, Zhengzhou, China, 450046}
\email{kotori@hnas.ac.cn}

\address{$^{2}$School of Mathematics and Statistics, North China University of Water Resources and \mbox{Electric Power}, Zhengzhou, China, 450046}
\email{wtz@ncwu.edu.cn}

\address{$^{3}$School of Mathematical Sciences, Tongji University, Shanghai, China, 200092}
\email{haigangz@tongji.edu.cn}

\begin{abstract}
We prove that in weight two the limiting variance of the normalized
Fricke--Hecke trace has a negative square-root term at $y=m^2/4$
for every positive integer $m$. The coefficient $V_m$ of
$\sqrt{y-m^2/4}$ satisfies $-V_m\asymp\sqrt m$. The corresponding
term in the mean is positive. We take the trace of
$-T_pW_N^{\rm Fr}/N$ on the newspace of trivial character, giving equal
weight to squarefree $N\in(X,X+X^\theta]$ prime to $p$. Here $X=p/y$.
For fixed $y>0$ and $1/5-\eta\le\theta<1$, with some absolute $\eta>0$,
both limits exist as the prime $p$ tends to infinity.
The proof uses covariances of Hurwitz class numbers and a finite
calculation by interval arithmetic.
\end{abstract}
\maketitle

\section{Introduction}\label{sec:intro}

In weight two, Zubrilina's formula \cite[Theorem~1]{Zub} for the
mean of $\ee(f)a_p(f)$ over newforms contains a positive multiple
of $\sqrt{4y-m^2}$ for each integer $1\le m<2\sqrt y$. Here $y$
is the limiting ratio of the prime $p$ to the level. We sum first
at each level and take the variance of the normalized sums over
the levels. At every $m^2/4$ the square-root term in the limiting
variance has the opposite sign.

Let $p$ be an odd prime. For squarefree $N>1$ prime to $p$ put
\begin{equation}\label{ktrace}
 T_{2,p}(N)=\frac1N\sum_{f\in\mathcal B_2^\new(N)}\ee(f)a_p(f).
\end{equation}
Here $f$ runs over the normalized newforms of weight two, level
$N$ and trivial character, conjugates counted separately. We write
$a_p(f)$ for the $p$th Fourier coefficient and $\ee(f)$ for the
root number. Thus \eqref{ktrace} is $-1/N$ times the trace of
$T_pW_N^{\rm Fr}$ on the newspace, where $W_N^{\rm Fr}$ denotes
the Fricke involution (Appendix~\ref{sec:weights}).

Give each level equal weight. For $y>0$ and $0<\theta<1$ put
\[
 X(y)=p/y,\qquad I(y)=(X(y),X(y)+X(y)^\theta],\qquad
 \sigma_p^2(y)=\Var_{I(y)}T_{2,p}.
\]
Subscripts $I$ on $\E,\Prob,\Var,\Cov$ refer to the uniform
measure on $\mathcal S_p(I)=\{N\in I\cap\Z:\mu^2(N)=1,\ p\nmid N\}$.
Since $p/N\to y$ uniformly from below on $I(y)$, the Hurwitz class number
$H(4pN-m^2N^2)$ in \eqref{trace2} enters the limiting trace precisely
when $y>y_m$, where $y_m=m^2/4$.

\begin{theorem}\label{moving}
There is an absolute $\eta>0$ such that for $1/5-\eta\le\theta<1$
and each $y>0$ the limit
$\sigma^2(y)=\lim_{p\to\infty}\sigma_p^2(y)$ exists and is independent
of $\theta$. For each positive integer $m$ and $0<h\le y_{m+1}-y_m$,
\begin{equation}\label{allvar}
 \sigma^2(y_m+h)-\sigma^2(y_m)
 =V_m\sqrt h+O\big(h(\log(2m))^{2/3}\big),\qquad
 \frac{\sqrt m}{250\pi^2}<-V_m\ll\sqrt m .
\end{equation}
There is an absolute $c>0$ such that
\begin{equation}\label{mainfall}
 -(\sigma^2)'(y_m+h)\asymp\sqrt{m/h}
 \qquad\left(0<h\le\frac{cm}{(\log(2m))^{4/3}}\right).
\end{equation}
All implied constants are absolute.
\end{theorem}

Thus $\sigma^2$ decreases just to the right of each $y_m$, yet by Theorem~\ref{growth}
\[
 \sigma^2(y)=\frac{c_{\rm sf}}{12}y+O(y^{2/3}),\qquad
 c_{\rm sf}=\prod_q\left(1-\frac1{q(q+1)}\right),
\]
where $q$ runs over the primes. From $y_m$ to $y_{m+1}$ the main
term increases by $c_{\rm sf}(2m+1)/48$. The error $O(m^{4/3})$
at either end leaves even the sign of the net change undecided.

\subsection{The coefficient of the square root}
Write $H(D)$ for the Hurwitz class number of discriminant $-D$,
including imprimitive forms, with $H(3)=1/3$ and $H(4)=1/2$.
For $a\ge0$ integral and $a^2N<4p$ put
\[
 U_a(N)=\frac{\pi H(4pN-a^2N^2)}{\sqrt{4pN-a^2N^2}} .
\]
Let $\mu_a$ and $K(a,b)$ denote the limiting mean of $U_a$ and
the limiting covariance of $U_a,U_b$ on intervals where they
occur (Lemma~\ref{pairunif}).

At $p/N=y_m+h$ the new term in \eqref{trace2} is
$2\sqrt h\,U_m(N)/\pi$. For fixed $m$, as $h\downarrow0$,
\[
 \lim_{p\to\infty}
 \big(\E_{I(y_m+h)}T_{2,p}-\E_{I(y_m)}T_{2,p}\big)
 =\frac{2\mu_m}{\pi}\sqrt h+O_m(h).
\]
Here $\mu_m>0$. The new term has variance of order $h$. The
variance of the sum of the earlier terms changes by $O_m(h)$.
Only their covariances with the new term contribute to $V_m$.
In fact
\begin{equation}\label{Sdef}
 \frac{\pi^2}4 V_m=S_m,\qquad
 S_m=\frac m2K(0,m)+\sum_{1\le a<m}\sqrt{m^2-a^2}\,K(a,m).
\end{equation}
The inequality $V_1<0$ is simply $K(0,1)<0$. For $m=3$ we have
$K(0,3)>0$, but $\sqrt5\,K(2,3)$ alone more than offsets its
contribution. Every row of $K$ contains entries of both signs.

Counting roots at each prime, we show in Section~\ref{sec:pairs}
that $K(a,m)$ has mean zero in $a$. Each Euler product in $K(a,m)$
leads to sums of $\sqrt{m^2-a^2}$ over progressions. Replacing each
sum by the integral divided by the modulus gives $\pi m^2\mu_m/4$
for both products. These terms cancel.

The endpoint errors give $S_m\ll\sqrt m$. For the sign we use the
positions of the progressions relative to $\pm m$. At odd primes
only the classes $a\equiv0,\pm m\pmod{q^j}$ occur. Section~\ref{sec:only} reduces
$S_m<-\sqrt m/1000$ to finitely many inequalities. The finite
calculation in \S\ref{sec:cert} is part of the proof of Theorem~\ref{nonzero}.
The linear main term in Theorem~\ref{growth} is independent of it.

\subsection{Intervals of decrease}
Write $s_m=(\sigma^2)'_-(y_m)$. The right derivative is $-\infty$. We prove that
\begin{equation}\label{twochanges}
 (\sigma^2)'(y_m+h)=\frac{V_m}{2\sqrt h}+s_m+O(1)
          \qquad(0<h<y_{m+1}-y_m).
\end{equation}
A large positive $s_m$ can shorten the interval of decrease. In
Sections~\ref{sec:all}--\ref{sec:length} we express $s_m$ as a cosine
sum up to $O(1)$, estimate high moments of a truncation and average
the full sum on two progressions.

For a positive proportion of $m$ the variance decreases strictly
throughout $[y_m,y_{m+1}]$. Along a subsequence the initial interval
of decrease has length $o(m)$. With $\epsilon M$ exceptions allowed
in $M\le m<2M$, the largest initial fraction of the gap on which
strict decrease is assured has order $(\log\log(1/\epsilon))^{-2}$
for small $\epsilon$ and $M$ sufficiently large in terms of $\epsilon$
(Corollary~\ref{fraction}). The difference
$\sigma^2(y_{m+1})-\sigma^2(y_m)=ms_m/2+O(m)$ takes values of
both signs and modulus $\gg M\log\log M$ in every sufficiently
large such block (Corollary~\ref{neighbours}).

For fixed $p$ the variance is a step function of $y$.
Theorem~\ref{samplefall} gives
$\sigma_p^2(y_m)-\sigma_p^2(y_m+h)\asymp\sqrt{mh}$ in the range
\eqref{mainfall} for $m\le p^\alpha$ and $h\ge p^{-4\alpha}$
with some $\alpha=\alpha(\theta)>0$.

A nonzero linear combination of the limiting traces \eqref{Tmodel}
has eventually strictly increasing variance precisely when its
square-root terms cancel, as in $3\T_2+\T_4$ (Theorem~\ref{criterion}).
For fixed distinct even weights the change in the covariance matrix
from $y_m$ to $y_m+h$ has just one negative eigenvalue in
\eqref{mainfall} for all large $m$ (Corollary~\ref{inertia}).

\subsection{Relation to the first moment}
Zubrilina's mean gives equal weight to each newform, ours to
each level. Summing over $N\in\mathcal S_p(I(y))$ gives
\begin{equation}\label{bridge}
 \frac{\sum_N\sum_{f\in\mathcal B_2^\new(N)}\ee(f)a_p(f)}
      {\sum_N|\mathcal B_2^\new(N)|}
   =\frac{12}{c_{\rm sf}}\E_{I(y)}T_{2,p}+o(1).
\end{equation}
This follows from \eqref{meanlevel}, the bounded second moment of
$T_{2,p}$ and the uniform convergence $N/X\to1$. The limit is $12\E\T_2(y)/c_{\rm sf}$ throughout
the range of Theorem~\ref{moving}. We identify the three constants in
\cite[Theorem~1]{Zub} after Theorem~\ifdefined\PaperOnly S3.3\else\ref{newformmean}\fi\
of the supplement. For $p\asymp X$, Nelson, Ross, Wassercug and Xue
\cite[Theorem~1.1]{NRWX} cover $9/13<\theta<1$ on taking
$\delta_2=1-\theta$ and $\delta_1>0$ sufficiently small.
For varying weights see \cite{BBLL,Cardi}.

Serre \cite[Th\'eor\`eme~1]{Serre} determined the limiting
distribution of individual normalized Hecke eigenvalues for fixed
$p$. Here $p/N\to y>0$, and squaring \eqref{ktrace} pairs
newforms of the same level. The arguments $4pN-a^2N^2$ and
$4pN-m^2N^2$ of the two class numbers have a common factor $N$
and differ by $(m^2-a^2)N^2$. For fixed shifts see \cite{Kum,Walker}.

Granville and Soundararajan \cite{GS} modelled $L(1,\chi_d)$ by a
random Euler product. Our two products share a parameter at each
prime. The odd part of $N$ divides both fundamental discriminants,
limiting the multiplicity of exceptional conductors
(Appendix~\ref{sec:sieve}). By Theorem~\ifdefined\PaperOnly S7.1\else\ref{introlaw}\fi\
of the supplement, $V_m/\sqrt m$ has a smooth limiting density of
compact support in $(-\infty,0)$, even under any fixed condition
$\gcd(m,l)=g$ with $g\mid l$.

\subsection*{Methodology}
We began with the pair in Problem~1 of the unpublished notes
\emph{Three research problems on class numbers and newform traces}
(25 December 2026, pp.~1--2) and an earlier manuscript on joint
distributions. We chose to study the sign of $V_m$ for every $m$.

AI tools helped formulate the initial problems. OpenAI Codex (GPT-6)
assisted in deriving and checking the local formulae and the proof
of the sign (Sections~\ref{sec:pairs}--\ref{sec:only}), the Fourier
and moment estimates (Sections~\ref{sec:all}--\ref{sec:length}),
the comparison of weights (Section~\ref{direction} and
Appendix~\ref{sec:weights}) and the distribution argument in the
supplement. It also assisted in writing, testing and running the
programs, checking references and drafting the paper. ChatGPT~6.3
helped edit the text and identify possible errors.

Two C++ programs verify Lemma~\ref{certprop} by integer interval
arithmetic. They use different meshes and orders of summation but
share the estimates and the reduction to $945$ classes in
Section~\ref{sec:only} and Appendix~\ref{sec:num}. The Python tests,
including a direct check at seven indices, are supplementary. No
formal proof assistant was used. The programs, class bounds, logs
and instructions accompany the paper.

\section{The contribution of a new class number}\label{sec:reduction}

Pairing $a$ with $-a$ in \cite[(2.1)]{Martin}, with half weight at zero, gives for $y=p/N$
\begin{equation}\label{trace2}
 T_{2,p}(N)=\frac1\pi\left(\sqrt y\,U_0(N)+
  \sum_{1\le a<2\sqrt y}\sqrt{4y-a^2}\,U_a(N)\right)-\frac{p+1}{N}.
\end{equation}

\subsection{The common local parameter}
The factors in $U_aU_b$ share the level $N$. For a set $\A$ of $d\ge1$
nonnegative integers and $a\in\A$, write
\begin{equation}\label{def:Da}
 P_a(t)=t(a^2t-4),\qquad
 \Delta_a(N)=a^2N^2-4pN=p^2P_a(N/p),\qquad
 U_a(N)=\Hh(\Delta_a(N)),
\end{equation}
where $\Hh(\Delta)=\pi H(-\Delta)/\sqrt{|\Delta|}$ for negative discriminants. We use $U_a(N)$ only for $\Delta_a(N)<0$.

For each prime $\ell$ choose $t_\ell$ independently with normalized Haar measure on $\Z_\ell\setminus\ell^2\Z_\ell$. Define
\begin{equation}\label{F}
 F_\ell(b)=
 \sum_{\substack{j\ge0\\ \ell^{2j}\mid b}}^{*}
 \ell^{-j}\left(1-\frac1\ell\leg{b/\ell^{2j}}{\ell}\right)^{-1}.
\end{equation}
At $2$ the star restricts $b/4^j$ to $0,1\bmod 4$, and the symbol is the Kronecker symbol. At odd primes no extra restriction is imposed. Divisibility includes $b=0$, so the definition gives a convergent series at zero as well. Set
\begin{equation}\label{model}
 Y_{a,\ell}=F_\ell(P_a(t_\ell)), \qquad W_a=\prod_\ell Y_{a,\ell},\qquad
 \W=(W_a)_{a\in\A}.
\end{equation}
Since \eqref{F} is invariant under multiplication by a unit square,
the substitution $N=pt_\ell$ in \eqref{def:Da} removes $p$ from all
the factors at $\ell\ne p$. We need this only for $\ell<p$. At each
prime all indices use the same $t_\ell$.

By Appendix~\ref{sec:sieve} each $W_a$ converges almost surely
and has finite moments of all orders. Taking the intersection of
these countably many events of probability one, we put
\[
 \mu_a=\E W_a,\qquad K(a,b)=\Cov(W_a,W_b).
\]
Fix $0<c<C$. Let $I$ be an interval in $[cX,CX]$ of length $Y$ with
\begin{equation}\label{window}
 Y\ge X^{1/5-\eta},
\end{equation}
where $\eta$ is as in Theorem~\ref{moving}. We call $I$ admissible
for an index if its discriminant is negative throughout $I$.
No lower bound on $|\Delta_a|/X^2$ is required.

\begin{lemma}[Uniform first and second moments]\label{pairunif}
For $cX\le p\le X^2$ and $a,b\ge0$ with both discriminants negative
throughout $I$, there is an absolute $\delta_0>0$ such that
\[
 \E_I U_a=\mu_a+O(X^{-\delta_0}),\qquad
 \E_I U_a U_b=\E W_a W_b+O(X^{-\delta_0}).
\]
The implied constants are independent of $p,a,b$, including $a=b$.
\end{lemma}

Thus $\Cov_I(U_a,U_b)=K(a,b)+O(X^{-\delta_0})$. The proof is in
Appendix~\ref{sec:sieve}. For fixed $y$ only finitely many pairs
occur. Section~\ref{sec:moving} needs the uniform estimate.

\subsection{The limiting variance}
Replace $U_a$ by $W_a$ in \eqref{trace2} and omit $-1/N$. This gives
\begin{equation}\label{Tdef}
 \T_2(y)=\frac1\pi\left(\sqrt y\,W_0+
        \sum_{1\le a<2\sqrt y}\sqrt{4y-a^2}\,W_a\right)-y.
\end{equation}
Fix $y>0$ and write $X=p/y$. On $I(y)$ we have
$0<y-p/N\ll_y X^{\theta-1}$. For large $p$ the indices in
\eqref{trace2} are precisely those in \eqref{Tdef}, ending at
$m-1$ if $y=y_m$. The coefficients vary by $O_y(X^{\theta-1})$.
Since $\E_{I(y)}U_a^2\ll_y1$, replacing them by their values at $y$
costs $o(1)$ in $L^2$. The first and mixed second moments in
Lemma~\ref{pairunif} now give $\lim_{p\to\infty}\E_{I(y)}T_{2,p}=\E\T_2(y)$ and
\begin{equation}\label{limitvariance}
 \sigma^2(y)=\lim_{p\to\infty}\sigma_p^2(y)=\Var\T_2(y).
\end{equation}
\subsection{The expansion at \texorpdfstring{$y_m$}{ym}}
Throughout $0\le h\le y_{m+1}-y_m=m/2+1/4$ we have
\begin{equation}\label{split}
 \T_2(y_m+h)=T_0(h)+\frac{2\sqrt h}{\pi}W_m,\qquad
 T_0(h)=\frac1{2\pi}\sum_{|a|<m}\sqrt{m^2+4h-a^2}\,W_{|a|}-y_m-h .
\end{equation}
At $y=y_{m+1}$ the coefficient of $W_{m+1}$ is zero.
Thus $\sigma^2$ is continuous at every $y_m$.
Each radicand in $T_0(h)$ is positive at zero, so this sum extends
analytically to the left and there coincides with $\T_2(y_m+h)$.
Taking expectations gives the increase of the mean stated in
the introduction, since $\E W_m=\mu_m>0$. Also
$(\Var T_0)'(0)=s_m$. The exact identity
\begin{equation}\label{cross}
 \sigma^2(y_m+h)=\Var T_0(h)
  +\frac{4\sqrt h}{\pi}\Cov(T_0(h),W_m)+\frac{4h}{\pi^2}K(m,m)
\end{equation}
gives
\begin{equation}\label{enters}
 V_m=\frac4\pi\Cov(\T_2(y_m),W_m)=\frac4{\pi^2}S_m .
\end{equation}
This proves \eqref{Sdef}. For fixed $m$ the error after the term
$V_m\sqrt h$ is $O_m(h)$. We shall first determine the sign of
$S_m$ and then estimate this error uniformly in $m$.

\section{The variance near \texorpdfstring{$y=1/4$}{y = 1/4}}\label{sec:cov}

For $0<y\le1$ only $W_0$ and $W_1$ can occur in \eqref{Tdef}.
Writing $t_+=\max(t,0)$, we have
\begin{equation}\label{vformula}
 \pi^2\sigma^2(y)
 =yK(0,0)+(4y-1)_+K(1,1)
    +2K(0,1)\sqrt{y(4y-1)_+}.
\end{equation}
Only the last term can account for a decrease. We prove that
the two local factors have negative covariance at every prime.

For $0<N<4p$ put
\begin{equation}\label{example}
 U=\frac{\pi H(4pN)}{\sqrt{4pN}},\qquad
 V=\frac{\pi H(N(4p-N))}{\sqrt{N(4p-N)}} .
\end{equation}
Thus $U=U_0(N)$ and $V=U_1(N)$. For $p<N<4p$ formula \eqref{trace2} reads
\begin{equation}\label{two:trace}
 T_{2,p}(N)=\frac1\pi\left(\sqrt{p/N}\,U+\sqrt{4p/N-1}\,V\right)-\frac{p+1}{N}.
\end{equation}
For this pair the notes cited in the introduction (Problem~1)
give the common parameter, the first and mixed local moments and
the observation behind \eqref{multiplicity}. We give the calculation
since the same factors recur in Section~\ref{sec:pairs}.

Put
\[
 A_\ell=\E Y_{0,\ell},\quad B_\ell=\E Y_{1,\ell},\quad
 C_\ell=\E(Y_{0,\ell}Y_{1,\ell}).
\]
Write also $D_\ell=\E Y_{0,\ell}^2$ and $E_\ell=\E Y_{1,\ell}^2$.
Then $K(0,1)=\prod_\ell C_\ell-\mu_0\mu_1$.

\begin{prop}[The first covariance]\label{thm:cov}
With the notation of \eqref{example}, at every prime $\ell$ we have
\begin{equation}\label{localneg}
 C_\ell-A_\ell B_\ell=
 \begin{cases}
 -2/81,&\ell=2,\\[2pt]
 \displaystyle-\frac{\ell(\ell^3+\ell^2+1)}{(\ell-1)^3(\ell+1)^4},&\ell>2.
 \end{cases}
\end{equation}
On every interval $I$ admissible for $0,1$ as in Lemma~\ref{pairunif},
we have $\Cov_I(U,V)=K(0,1)+O(X^{-\delta_0})$, where
\[
 -0.09467830088<K(0,1)<-0.09467830086.
\]
\end{prop}

\begin{proof}
\smallskip\noindent\textit{Odd primes.}
Write $q=\ell$, $x=1/q$, $R=(1-x^2)^{-1}$, and $F=F_q$. Let $J_i$ and $K_i$ denote the means of $F^i$ on $\Z_q$ and $q\Z_q$, respectively, each with probability measure. For $q\mid b$,
\[
 F(b)=1+x\ind_{q^2\mid b} F(b/q^2),
\]
where the second term is read as zero unless $q^2\mid b$. On units $F(b)=R(1+x(\frac bq))$. Conditioning gives
\begin{align}
 J_1&=(1-x)R+xK_1,& K_1&=1+x^2J_1,\label{j1}\\
 J_2&=(1-x)R^2(1+x^2)+xK_2,&
 K_2&=1+2x^2J_1+x^3J_2.\label{j2}
\end{align}
Thus $J_1=K_1=R$ and $K_2=(1+x+x^3)/((1-x)^2(1+x)^3)$.

In our squarefree model $v_q(t_q)=1$ with probability $1/(q+1)$, in which case both factors are $1$. Conditional on a unit, put
\[
 e=\leg{-4t_q}q,\qquad b=\leg{t_q(t_q-4)}q.
\]
Their means and the mean of their product over $\mathbb F_q^\times$ are
\[
 \E e=0,\qquad \E b=-1/(q-1),\qquad \E(eb)=-1/(q-1).
\]
The second identity is the complete quadratic character sum. For the third, cancel the square $t_q^2$ and remove the term at zero in the resulting linear sum. At the residue $t_q=4\bmod q$, the map $t\mapsto t(t-4)$ carries Haar measure on that class to Haar probability on $q\Z_q$, since its derivative is a unit there. The conditional mean of the second factor is therefore $R(1+xb)$ even for $b=0$. The first factor is constant on each unit class. We obtain
\begin{align}
 A_q&=\frac{1+qR}{q+1},&
 B_q&=\frac{1+qR(1-x/(q-1))}{q+1},\label{AB}\\
 C_q&=\frac{1+qR^2(1-(x+x^2)/(q-1))}{q+1}.\label{Clocal}
\end{align}
For later use, conditioning in the same way on the exceptional residue gives
\begin{align}
 D_q&=\frac{1+qR^2(1+x^2)}{q+1},\nonumber\\
 E_q&=\frac{1}{q+1}\left(1+\frac{q}{q-1}
       \left[R^2\big((q-2)(1+x^2)-2x\big)+K_2\right]\right).
 \label{DE}
\end{align}
\smallskip\noindent\textit{The prime two.}
All admissible residue classes modulo $8$ have probability $1/6$. The star in \eqref{F} gives
\[
\begin{array}{c|cccccc}
 t_2\bmod 8&1&2&3&5&6&7\\ \hline
 Y_{0,2}&1&1&4/3&1&1&2\\
 Y_{1,2}&2/3&1&2/3&2/3&1&2/3
\end{array}
\]
For example, for odd $t$ the second argument is $5\bmod8$, whereas the first permits a further term precisely when $-t\equiv1\bmod4$. Thus
\[
 (A_2,B_2,C_2,D_2,E_2)=(11/9,7/9,25/27,44/27,17/27).
\]
Subtracting the product of the means proves \eqref{localneg}.
All the products converge absolutely to positive values. Hence
$\prod_\ell C_\ell<\mu_0\mu_1$. Lemma~\ref{pairunif} gives the
assertion about $\Cov_I(U,V)$, and \S\ref{prodcheck} gives the
numerical bounds.
\end{proof}

Taking the uniform measure on $\mathcal S_p((p,4p))$ gives
\begin{equation}\label{intro:cov}
 \lim_{p\to\infty}\Cov(U,V)=K(0,1),\qquad
 V_1=\frac{2K(0,1)}{\pi^2}<0 .
\end{equation}
In particular
\begin{equation}\label{varintro}
 \sigma^2(1/4+h)-\sigma^2(1/4)=\frac{2K(0,1)}{\pi^2}\sqrt h+O(h).
\end{equation}
\subsection{The first local minimum}
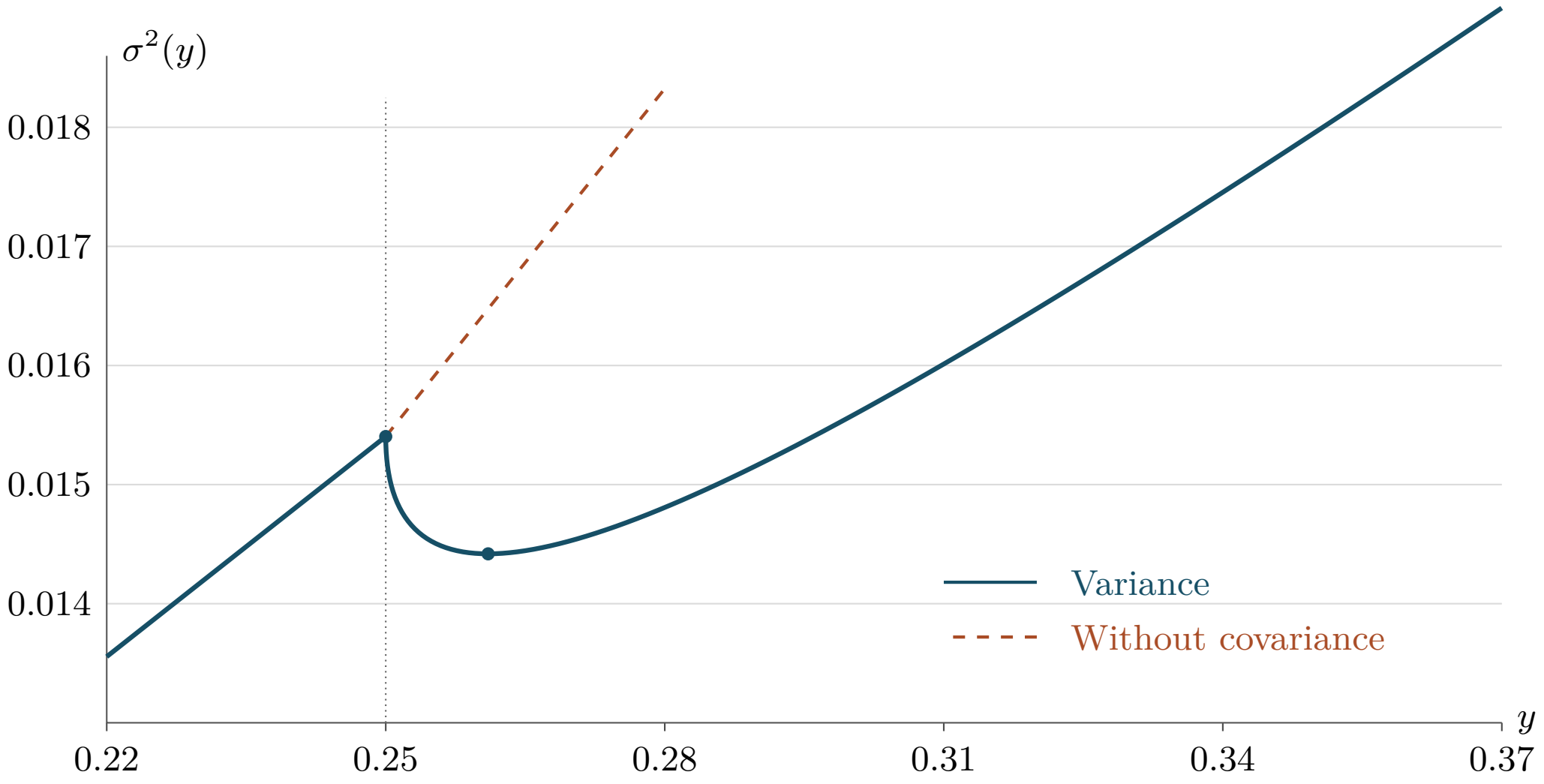
\begin{figure}[htbp]
\centering
\begin{tikzpicture}[x=.082cm,y=1.05cm,font=\footnotesize]
 \foreach \v/\lab in {1/0.014,2/0.015,3/0.016,4/0.017,5/0.018}{
  \draw[black!14] (0,\v) -- (150,\v);
  \node[anchor=east] at (0,\v) {\lab};
 }
 \foreach \u/\lab in {0/0.22,30/0.25,60/0.28,90/0.31,120/0.34,150/0.37}{
  \draw[black!70] (\u,0) -- ++(0,-.07);
  \node[anchor=north] at (\u,-.08) {\lab};
 }
 \draw[black!65] (0,5.6) -- (0,0) -- (150,0);
 \draw[densely dotted,black!60] (30,0) -- (30,5.25);
 \draw[deep,very thick] (0,.55517) -- (30,2.403603);
 \draw[rust,thick,dashed] (30,2.403603) -- (60,5.324334);
 \draw[deep,very thick] plot[domain=0:3.4641016,samples=100,variable=\s]
  ({30+10*\s*\s},{2.403603+.97357683*\s*\s-3.837167*\s*sqrt(.25+.01*\s*\s)});
 \fill[deep] (30,2.403603) circle[radius=1.65pt];
 \fill[deep] (41.00937,1.41852) circle[radius=1.65pt];
 \node[anchor=west,deep] at (102,1.18) {Variance};
 \draw[deep,thick] (100,1.18)--(90,1.18);
 \node[anchor=west,rust] at (102,.72) {Without covariance};
 \draw[rust,thick,dashed] (100,.72)--(90,.72);
 \node[anchor=west] at (150,0) {$y$};
 \node[anchor=west] at (0,5.65) {$\sigma^2(y)$};
\end{tikzpicture}
\caption{The limiting variance. The dots mark $y=1/4$ and the
first local minimum at $y_{\min}=0.26100937\ldots$. The dashed
segment omits the covariance in \eqref{vformula}. The curves
agree for $y\le1/4$.}
\label{fig:var}
\end{figure}

Put $D=K(0,0)+4K(1,1)$. On $(1/4,1)$ the derivative of the
right side of \eqref{vformula} is
\[
 D+K(0,1)\frac{8y-1}{\sqrt{4y^2-y}} .
\]
It increases strictly from $-\infty$. The bounds in
\S\ref{prodcheck} give $D>4|K(0,1)|$ and put its only zero
in $(1/4,1)$. Thus the variance has its minimum on this interval at
\begin{equation}\label{turn}
 y_{\min}=\frac{1+(1-16K(0,1)^2/D^2)^{-1/2}}8
          =0.26100937\ldots\,.
\end{equation}
The variance decreases from about $0.015404$ to $0.014419$.
Figure~\ref{fig:var} shows the effect of the last term in
\eqref{vformula}.

\section{Cancellation in a row of the covariance matrix}\label{sec:pairs}

The argument for $m=1$ would prove $V_m<0$ for all $m$ if
$K(a,m)<0$ whenever $a<m$. The local calculation below gives
$K(0,3)>0$ and an identity for the mean of each row.

\subsection{The mean with the local parameter fixed}
At a prime $q$ write
\[
 M_q(a)=\E Y_{a,q},\qquad J_q(a,b)=\E(Y_{a,q}Y_{b,q}).
\]
The expectation is over $t_q\in\Z_q\setminus q^2\Z_q$ as in
\eqref{model}. In an index such as $a$ we always use Haar measure
of mass one on the whole of $\Z_q$. The distinction is important.
We can average over the index before taking the expectation.

\begin{lemma}\label{masslem}
For each $t\in\Z_q\setminus q^2\Z_q$,
\begin{equation}\label{mass}
 \int_{\Z_q}F_q(t(a^2t-4))\,\dd a=1.
\end{equation}
\end{lemma}
\begin{proof}
If $q\parallel t$ the integrand is one. At $2$, writing $t=2u$,
we have $a^2u^2-2u\equiv2$ or $3\bmod4$, so that the star
in \eqref{F} excludes every further term. For unit $t$, divide
the argument by $t^2$ and put $z=t^{-1}$.

Let $N_i(a,z)$ count the roots of $X^2-aX+z$ modulo $q^i$, with
$N_0=1$. We use the identity
\begin{equation}\label{roots}
 F_q(a^2-4z)=\frac1{1+q^{-1}}\sum_{i\ge0}q^{-i}N_i(a,z).
\end{equation}
This form of the local factor of Zagier's $L$-series holds
for all $a,z\in\Z_q$. For the root count and its Fourier expansion at
$z=1$ see Soundararajan and Young \cite[\S2, Lemma~2.3]{SY}.

To check \eqref{roots}, put $D=a^2-4z$. If $q\nmid D$, each
root lifts uniquely and $N_i=1+\leg Dq$ for $i\ge1$. At $2$
there are two roots for $D\equiv1\bmod8$ and none for
$D\equiv5\bmod8$. This gives \eqref{roots} in either case.
If $q\mid D$ there is one double root $u\bmod q$. It lifts
modulo $q^2$ precisely when $q^2\mid D$ and, at $2$,
$D/4\equiv0,1\bmod4$. This follows by completing the square,
using $(X-a/2)^2=D/4$ when $q=2$.

Without a lift both sides of \eqref{roots} are one. With a lift,
put $X=u+qY$ and divide by $q^2$. The resulting monic polynomial
has discriminant $D/q^2$ and $N_i=qN'_{i-2}$ for $i\ge2$,
the prime referring to this polynomial. Thus both sides are
one plus $q^{-1}$ times their values at the next step.
The recursion gives $N_i\le2q^{\lfloor i/2\rfloor}$, which
also justifies iteration at $D=0$.

For a unit $z$ every root $u$ is a unit. Conversely each unit
gives just one class $a=u+z\bar u\bmod q^i$, where $\bar u$
denotes its inverse. Hence $\int N_i(a,z)\,\dd a=1-1/q$ for
$i\ge1$. Substitution in \eqref{roots} proves \eqref{mass}.
\end{proof}

Taking the expectation, first directly and then after multiplication
by $Y_{b,q}$, gives
\begin{equation}\label{localmass}
 \int_{\Z_q}M_q(a)\,\dd a=1,\qquad
 \int_{\Z_q}J_q(a,b)\,\dd a=M_q(b).
\end{equation}

\subsection{Two indices at the same prime}
The same count gives the local factors in $K(a,b)$ and the
Fourier coefficients needed to estimate $s_m$.
Write $e(u)=\exp(2\pi i u)$. In a character of $\Z_q$
the numerator is reduced modulo the denominator. Our Fourier
coefficients have the minus sign in the exponent.

\begin{lemma}\label{localtransform}
Let $Q=q^j$, $j\ge1$, $(r,s,q)=1$ and $R=(1-q^{-2})^{-1}$.
With $c_Q(n)=\sum_{u\bmod Q}^{*}e(nu/Q)$ we have at every prime
\begin{equation}\label{unified}
 \widehat J_q(r/Q,s/Q)
 =\frac{R^3}{Q^4}
 \left\{c_Q(r^2-s^2)+
 \ind_{j=1}\big((q+1)\ind_{q\mid rs}-q^{-1}\big)\right\}.
\end{equation}
\end{lemma}
\begin{proof}
By symmetry suppose $q\nmid r$. The coefficient in $a$
at $r/Q$ in \eqref{mass} vanishes if $q\parallel t$. For unit $t$
use \eqref{roots}. Terms with $i<j$ vanish. For $i\ge j$ each
unit modulo $Q$ has $q^{i-j}$ lifts, so that the coefficient of
$N_i$ is $Q^{-1}\sum_{u\bmod Q}^{*}e(-r(u+z\bar u)/Q)$.
Summing the geometric series and replacing $ru$ by $u$ gives
\[
 \int_{\Z_q} F_q(a^2-4z)e(-ra/Q)\,\dd a
   =\frac{R}{Q^2}S_r(z),\qquad
 S_r(z)=\sum_{u\bmod Q}^{*}e\big(-(u+r^2z\bar u)/Q\big).
\]
In the original measure $t$ is a unit with probability $q/(q+1)$,
and then $z$ is uniform on the units.

First let $q\nmid s$. Orthogonality on all residues gives
\[
 \sum_{z\bmod Q} S_r(z)S_s(z)=Q c_Q(r^2-s^2),
\]
since the second summation variable must be $-s^2u/r^2\bmod Q$.
For $j\ge2$ and $q\mid z$ the sum $S_r(z)$ vanishes on adding
the $q$ lifts of each unit modulo $Q/q$. For $j=1$ the omitted
residue $z=0$ contributes $(-1)^2=1$. Multiply the remaining sum
by $qR^2/((q+1)\varphi(Q)Q^4)=R^3/Q^5$.

If $q\mid s$ and $j\ge2$, the second coefficient depends only
on $z\bmod Q/q$ by the one-variable formula at lower conductor,
or by \eqref{mass} at frequency zero. Over the lifts of each such
unit class the sum of $S_r(z)$ is zero. For $j=1$ the second
coefficient is one and $\sum_{z\bmod q}^{*} S_r(z)=1$.
The double coefficient is then $R^2/q^3$, as in \eqref{unified}.
\end{proof}

\subsection{The local formula}
We invert \eqref{unified}. The distinction between odd primes
and $2$ enters through the roots of $v^2\equiv u^2\bmod q^j$
for a unit $u$. Write $v_q(0)=\infty$ and $x^{-\infty}=0$
for $x>1$.

For positive $a$ put
\begin{equation}\label{nu}
 \nu(a)=\prod_{q\mid a}\left(1+\frac{q^2}{q^4-2q^2-q+1}\right).
\end{equation}
\begin{theorem}[Local formula]\label{pairformula}
For every prime $q$ we have
\begin{equation}\label{meansall}
 M_q(a)=B_q+(A_q-B_q)\ind_{q\mid a}.
\end{equation}
For $q>2$, put $x=1/q$, $R=(1-x^2)^{-1}$, and
\[
 G_q=C_q-\frac{x^2R^2}{1-x},\qquad
 T_q=R^4(1-x^3),\qquad v=v_q(a^2-b^2).
\]
Then
\begin{equation}\label{oddjoint}
 J_q(a,b)=
 \begin{cases}
 D_q & q\mid a,\ q\mid b,\\
 C_q & q\text{ divides exactly one of }a,b,\\
 G_q+T_q x^2(1-x^{2v}) & q\nmid ab .
 \end{cases}
\end{equation}
At $2$, with $w=v_2(a^2-b^2)$,
\begin{equation}\label{twojoint}
 J_2(a,b)=
 \begin{cases}
 17/27 & a,b\text{ odd},\\
 25/27 & a+b\text{ odd},\\
 13/9 & a,b\text{ even},\ a\not\equiv b\bmod4,\\
 14/9 & 4\mid a,\ 4\mid b,\ a\not\equiv b\bmod8,\\
 44/27 & 4\mid a,\ 4\mid b,\ a\equiv b\bmod8,\\
 \displaystyle 13/9+5/36+\frac7{324}\big(1-4^{5-w}\big)
       & a\equiv b\equiv2\bmod4 .
 \end{cases}
\end{equation}
These formulas include $a=b$ and indices equal to zero. In particular
\begin{equation}\label{globalk}
 K(a,b)=\prod_q J_q(a,b)-\mu_a\mu_b,\qquad
 \mu_0=\prod_q A_q,\quad \mu_a=\mu_1\nu(a)\quad(a\ge1).
\end{equation}
\end{theorem}

\begin{proof}
Put $R=(1-q^{-2})^{-1}$ also for $q=2$. By \eqref{localmass},
setting $s=0$ in \eqref{unified} gives the nonconstant coefficients
of $M_q$. Hence
\[
 M_q(a)=1+R^2q^{-3}c_q(a),
\]
which gives \eqref{meansall} by \eqref{AB} and the values at $2$.
For $q\nmid u$ write
\[
 H_{q,j}(u,b)=\int_{\Z_q}J_q(a,b)e(-ua/q^j)\,\dd a .
\]
Only frequencies in $b$ of denominator dividing $Q=q^j$ occur
here, since at
higher conductor the first numerator would be divisible by $q$
and the second a unit, giving zero in \eqref{unified}. Thus
$H_{q,j}$ is obtained by summing \eqref{unified} at $(u/Q,v/Q)$
against $e(vb/Q)$ over $v\bmod Q$. Since
\[
 c_Q(n)=Q\ind_{Q\mid n}-(Q/q)\ind_{Q/q\mid n},
\]
the result, divided by $R^3/Q^3$, is
\begin{align*}
 &\sum_{\substack{v\bmod Q\\v^2\equiv u^2\bmod Q}}e(vb/Q)
 -\ind_{q\mid b}\sum_{\substack{v\bmod Q/q\\v^2\equiv u^2\bmod Q/q}}
                  e(vb/Q)
 +\ind_{j=1}\frac{q+1-\ind_{q\mid b}}q .
\end{align*}
In the second sum $e(vb/Q)$ is well defined when $q\mid b$.
All local functions are continuous by the uniform convergence
in \eqref{F}. The displayed formula gives $H_{q,j}\ll q^{-3j}$,
so inversion in $a$ is absolutely convergent.

For odd $q$ the roots modulo $q^j$ are $\pm u$ for all $j\ge1$. Hence
\begin{equation}\label{localhat}
 \frac{q^{3j}}{R^3}H_{q,j}(u,b)=
 \begin{cases}
  2\ind_{j=1},&q\mid b,\\
  (1+q^{-1})\ind_{j=1}+2\cos(2\pi ub/q^j),&q\nmid b.
 \end{cases}
\end{equation}
The constant term in $a$ is $M_q(b)$ by \eqref{localmass}.
For $q\mid b$ this gives $A_q+2R^3q^{-3}c_q(a)$,
hence the first two cases of \eqref{oddjoint} by symmetry.
For $q\nmid ab$, use the identity
\begin{equation}\label{ramtail}
 \sum_{j\ge l}q^{-3j}c_{q^j}(n)
 =(1-q^{-3})\sum_{l\le j\le v_q(n)}q^{-2j}
   -q^{-2l-1}\ind_{q^{l-1}\mid n}\quad(l\ge1).
\end{equation}
It follows by shifting the second sum in the formula for $c_Q$.
Taking $l=1$ and $n=a\pm b$, at most one of which is divisible
by $q$, we obtain
\[
 B_q-(3+q^{-1})R^3q^{-3}
       +R^3(1-q^{-3})\sum_{j=1}^{v}q^{-2j}.
\]
The first two terms give $G_q$, proving \eqref{oddjoint}.

At $2$ the roots are the odd residues for $j\le3$. For $j\ge3$
they are $\pm u,\ \pm u+2^{j-1}$. The latter assertion follows
since one of $v-u,v+u$ is exactly divisible by $2$ for odd $u,v$.
Substitution gives
\begin{equation}\label{twohat}
\begin{array}{c|cccc}
 H_{2,j}(u,b)& j=1 & j=2 & j=3 & j\ge4\\ \hline
 2\nmid b &4/27&0&0&0\\
 4\mid b &8/27&1/27&e(-ub/8)/108&0\\
 2\parallel b &8/27&-1/27&0&
             4R^3\,2^{-3j}\cos(2\pi ub/2^j)
\end{array}
\end{equation}
For instance at $j\ge4$ the first sum vanishes for odd $b$.
For even $b$ the difference of the two sums is
$2(1-(-1)^{b/2})\cos(2\pi ub/2^j)$.

For odd $b$ inversion gives $7/9+(4/27)(-1)^a$.
For $a,b$ even the terms through $j=2$, including the constant,
give $41/27+c_4(a-b)/27$. If $4\mid b$ add $c_8(a-b)/108$.
This proves all but the last case by symmetry. For $a,b\equiv2\bmod4$,
one of $a\pm b$ has valuation two and the other has valuation $w-2$.
By \eqref{ramtail} with $l=4$ the result is
\[
 \frac{43}{27}+2R^3
  \left\{(1-2^{-3})\sum_{4\le j\le w-2}4^{-j}-2^{-9}\right\},
\]
which gives the last line of \eqref{twojoint}.
Finally $A_q/B_q=\nu(q)$ for all $q$. Taking products gives
\eqref{globalk}.
\end{proof}

\subsection{The sign when \texorpdfstring{$m=3$}{m = 3}}\label{sec:third}
Set $C=\prod_q C_q$ and $G=\prod_{q>2}G_q$ in this section and in
the formulas for $S_m$ below. For $b>0$ and $0<a<b$ define
\begin{align}
 c_b&=\frac{J_2(0,b)}{C_2}\prod_{\substack{q\mid b\\q>2}}\frac{D_q}{C_q},
 &
 j_{a,b}&=J_2(a,b)\prod_{\substack{q\mid ab(b^2-a^2)\\q>2}}
                    \frac{J_q(a,b)}{G_q}.\label{finitepair}
\end{align}
Both $c_b$ and $j_{a,b}$ are positive rationals. Then
\begin{equation}\label{paircomparison}
 K(0,b)=C c_b-\mu_0\mu_1\nu(b),\qquad
 K(a,b)=G j_{a,b}-\mu_1^2\nu(a)\nu(b).
\end{equation}
In particular the two comparisons $c_b/\nu(b)$ with $\mu_0\mu_1/C$
and $j_{a,b}/(\nu(a)\nu(b))$ with $\mu_1^2/G$ give exact sign criteria.

For $m=3$ the three terms in \eqref{Sdef} involve
\begin{align*}
 K(0,3)&=\frac{334}{253}C-\frac{70}{61}\mu_0\mu_1,\\
 K(1,3)&=\frac{4301}{5373}G-\frac{70}{61}\mu_1^2,\\
 K(2,3)&=\frac{22017325}{17870598}G-\frac{110}{61}\mu_1^2.
\end{align*}
Indeed $3^2-1^2=8$ and $3^2-2^2=5$, so only $2,3,5$ can enter
the finite products. The bounds in Appendix~\ref{sec:num} give
\[
 K(0,3)=0.05805711\ldots,\quad
 K(1,3)=-0.02695027\ldots,\quad K(2,3)=-0.06130743\ldots .
\]
Using the unrounded bounds in \eqref{Sdef} gives
$-0.126228815<S_3<-0.126228813$. The positive contribution from
$a=0$ is already outweighed by the term with $a=2$.

\subsection{The mean of a row}
The quantities $M_q(a)-1$ and $J_q(a,b)-1$ are $O(q^{-2})$
uniformly in $a,b$. Hence the products in \eqref{globalk} converge
uniformly and $K$ extends to a continuous function on
$\widehat{\Z}^2$. We likewise put $\mu_b=\prod_q M_q(b)$ for
$b\in\widehat{\Z}$. We average in $a$ with Haar probability measure.

\begin{lemma}\label{row}
For each $b\in\widehat{\Z}$,
\begin{equation}\label{rowmean}
 \int_{\widehat{\Z}}K(a,b)\,\dd a=0 .
\end{equation}
\end{lemma}
\begin{proof}
Multiply the identities in \eqref{localmass} over the primes.
The two products in \eqref{globalk} both have integral $\mu_b$
in the first index, by uniform convergence.
\end{proof}

In particular every row contains entries of both signs. Indeed
$J_q(b,b)\ge M_q(b)^2$ by Schwarz's inequality, with strict
inequality at $2$ by \eqref{twojoint}. The products are positive,
so $K(b,b)>0$. By continuity
$K(a,b)>0$ on a neighbourhood of $a=b$, so \eqref{rowmean}
forces $K(a,b)<0$ on another open set. Each contains an arithmetic
progression.\ifdefined\PaperOnly\else\
The densities are considered in \S\ref{sec:signs}.\fi

Even for a positive semidefinite kernel, \eqref{rowmean} alone
does not decide the sign in \eqref{Sdef}. For example take
$g(a)=1-5\ind_{5\mid a}$. With $g(a)g(b)$ in place of $K(a,b)$
every row still has mean zero, but
\[
 S_1=-2,\qquad S_4=-8+\sqrt{15}+\sqrt{12}+\sqrt7>0.
\]
In our problem the zero mean will cancel two integrals. For
the sign we must also compare the errors at the two ends
of each progression.

\section{Negativity of the square-root coefficient}\label{sec:only}

By \eqref{enters}, it suffices to estimate the weighted sum $S_m$.

\begin{theorem}\label{nonzero}
For every positive integer $m$,
\begin{equation}\label{strict}
 S_m<-\frac{\sqrt m}{1000}.
\end{equation}
\end{theorem}

By \eqref{paircomparison},
\begin{align}
 S_m={}&\frac m2\big(Cc_m-\mu_0\mu_1\nu(m)\big)\nonumber\\
 &+G\sum_{1\le a<m}\sqrt{m^2-a^2}\,j_{a,m}
   -\mu_1^2\nu(m)\sum_{1\le a<m}\sqrt{m^2-a^2}\,\nu(a).
   \label{finiteS}
\end{align}
For $m<2^{15}$ we use this formula directly. For larger $m$
we expand the row in progressions and subtract the integral
on each. Lemma~\ref{row} cancels the integrals. We compare
the errors by a finite calculation uniform in the prime
divisors of $m$ and $m^2-a^2$.

\subsection{The error on one progression}
Put $Z(t)=\zeta(-1/2,\{t\})$, with value $\zeta(-1/2)$ at the
integers. Thus $Z$ is continuous and periodic of period one. For a
positive integer $D$ and an integer $r$ write
\[
 E_D(r)=\frac1{2\sqrt{2mD}}\left\{
 \sum_{\substack{|a|<m\\a\equiv r\bmod D}}\sqrt{m^2-a^2}
             -\frac{\pi m^2}{2D}\right\}.
\]
Dependence on $m$ will be understood.

\begin{lemma}\label{arc}
Uniformly in $m,D,r$ we have
\begin{align}
 -0.227&\le E_D(r)\le0.112,\label{crudeArc}\\
 \left|E_D(r)-\frac12\left\{Z\left(\frac{m-r}{D}\right)
                    +Z\left(\frac{m+r}{D}\right)\right\}\right|
 &\le 0.0091\, D/m .\label{fineArc}
\end{align}
\end{lemma}
\begin{proof}
Put $H=2m/D$ and $t=(m-r)/D$.
On writing $a=m-Du$ we have
\[
 2E_D(r)=\sum_{u\in(t+\Z)\cap[0,H]}\sqrt{u(1-u/H)}
                  -\frac{\pi}{8}H^{3/2}.
\]
The last term is the integral over $[0,H]$.
For $n>0$ deform the Fourier integral with kernel $e(-nu)$ into
the lower half-plane. The two vertical sides, at $0$ and $H$, give
\[
 \int_0^\infty v^{1/2}e^{-2\pi nv}
 \left\{ e(-3/8)(1+iv/H)^{1/2}
       +e(3/8-nH)(1-iv/H)^{1/2}\right\}\,\dd v .
\]
Use the branches obtained by continuation from positive values on
$(0,H)$. The horizontal side tends to zero
exponentially and small arcs at the endpoints contribute $o(1)$.
The formula gives an absolutely convergent Fourier series for the
continuous periodization.

Replace each $(1\pm iv/H)^{1/2}$ by $1$. By the Hurwitz formula
\cite[\S25.11]{DLMF},
\[
 Z(t)=\frac{2\Gamma(3/2)}{(2\pi)^{3/2}}\,\Re
             \sum_{n\ge1}\frac{e(nt-3/8)}{n^{3/2}} .
\]
Thus the two ends contribute $Z(t)+Z(H-t)$ to $2E_D(r)$.
The replacement costs at most $v/(2H)$ at either end, by integration
along the segment. The two ends and the two signs of the frequency,
with the factor $1/2$ in $E_D(r)$, give a total error at most
\[
 \frac{\Gamma(5/2)\zeta(5/2)}{(2\pi)^{5/2}H}<\frac{0.0181}{H}.
\]
Since $H=2m/D$, the last expression is less than
$0.0091D/m$. We use $-0.208<Z(t)<0.0935$, verified
in \S\ref{sec:cert}. This gives \eqref{crudeArc} for $H\ge1$.
For $H<1$ there is at most one point. The bounds are then
$-\pi H^{3/2}/16$ and $\sqrt H/4-\pi H^{3/2}/16$. The second
expression never exceeds $1/(3\sqrt{3\pi})<0.112$.
\end{proof}

\subsection{Expansion in progressions}
For the duration of the proof put
\[
 P(a)=\prod_q\frac{J_q(a,m)}{M_q(m)},\qquad Q(a)=\prod_q M_q(a).
\]
Thus $K(a,m)=\mu_m(P(a)-Q(a))$. The integrals of $P$ and $Q$
over $\widehat{\Z}$ are both one by \eqref{localmass}. We shall
use this equality before estimating either error.

In the progression sums $h$ denotes a modulus.
We write $(h,r,w)$ for the summand
$(w/\sqrt h)\ind_{a\equiv r\bmod h}$. For an unrestricted term $h=1$ and $r=0$.
For triples at distinct primes multiply the moduli and the
weights, and combine the residues by the Chinese remainder theorem. The list for the
factor of $Q$ at $q$ is
\[
 (1,0,B_q),\qquad(q,0,\sqrt q\,(A_q-B_q)).
\]
For $P$ and an odd prime $q\mid m$ the list is
\[
 (1,0,C_q/A_q),\qquad(q,0,\sqrt q\,(D_q-C_q)/A_q).
\]
For $q\nmid 2m$ it is
\begin{equation}\label{listodd}
 (1,0,G_q/B_q),\quad(q,0,\sqrt q\,(C_q-G_q)/B_q),\quad
 \left(q^j,\ \pm m,\ \frac{R^3(1-q^{-3})}{B_q q^{3j/2}}\right)
 \quad(j\ge1),
\end{equation}
where $R=(1-q^{-2})^{-1}$. Indeed $A_q-B_q=q^{-2}R^2$,
$D_q-C_q=2q^{-2}R^3$ and $C_q-G_q=q^{-2}R^2/(1-q^{-1})$.
For $q\nmid 2m$ the two classes are distinct. At modulus $q^j$
the increment of $J_q$ for either sign is
$T_q(1-q^{-2})q^{-2j}$. Multiplication by $q^{j/2}/B_q$
gives the stated weight.

At $2$ the list for odd $m$ is
$(1,0,17/21),(2,0,8\sqrt2/21)$. For even $m$ it starts with
$(1,0,25/33),(2,0,14\sqrt2/33)$. Complete the latter list by
\begin{equation}\label{listtwo}
\begin{array}{ll}
 4\mid m & (4,0,2/11),\quad (8,m,2\sqrt8/33),\\[2pt]
 2\parallel m & (4,2,5/22),\quad
 (2^j,\ \pm m,\ (7\cdot256/528)\,2^{-3j/2})\quad(j\ge4).
\end{array}
\end{equation}
In the last line, when $a\equiv m\bmod4$, exactly one of
$a-m,a+m$ has valuation two and the other has valuation at least
three. Thus the increments from the two signs run from
$j=4$ through $v_2(a^2-m^2)-2$, with an empty sum at valuation five.
Only one sign occurs for each such $j$. Before division
by $11/9$, the increment at $j=4$ is $7/432$ and successive
increments have ratio $1/4$. This gives \eqref{listtwo}.

All weights are positive. Their local sums are $1+O(q^{-3/2})$
at odd primes, uniformly in $m$. The products of the unrestricted
coefficients converge to positive limits. The sum of all the
weights is bounded by an absolute constant. The integral of a term of modulus $D$ is $w/D^{3/2}$.
Consequently
\[
 \sum_P wD^{-3/2}=\sum_Q wD^{-3/2}=1 .
\]
In the half sum over $|a|<m$ a triple $(D,r,w)$ contributes
\[
 \frac{w}{2\sqrt D}
 \sum_{\substack{|a|<m\\a\equiv r\bmod D}}\sqrt{m^2-a^2}
 =\frac{\pi m^2w}{4D^{3/2}}+w\sqrt{2m}\,E_D(r).
\]
The first terms sum to $\pi m^2/4$ in each list. On subtraction
they cancel. Since $K(a,m)=\mu_m(P(a)-Q(a))$, we obtain
\begin{equation}\label{progSum}
 \frac{S_m}{\mu_m\sqrt{2m}}
   =\sum_P w E_D(r)-\sum_Q w E_D(r).
\end{equation}
Since $\mu_m\ll1$ and the
weights have bounded sum, \eqref{crudeArc} proves $S_m\ll\sqrt m$.
To determine the sign we use \eqref{fineArc}. At fixed $m,D$
negation permutes the residues of either list with their weights.
Hence the two terms involving $Z$ have equal sums, including the
residues fixed by negation. We can retain the first term with
full weight. This equality holds for the sum over the residues
and need not hold for a single residue.

\subsection{A finite comparison}
For $q>7$ divide each local list by its unrestricted coefficient.
For $P$ the product of these coefficients is
\[
 \Pi=\prod_{\substack{q>7\\ q\mid m}}\frac{C_q}{A_q}
       \prod_{\substack{q>7\\ q\nmid m}}\frac{G_q}{B_q}.
\]
For $Q$ it is $\prod_{q>7} B_q$. These operations divide the first sum
in \eqref{progSum} by $\Pi$. To divide the second by the same
number we must multiply its new value by $\prod_{q>7}B_q/\Pi$.
We shall use
\begin{equation}\label{boundsPi}
 1\le \prod_{q>7}B_q/\Pi\le1.004,\qquad
 \sqrt2\,\mu_m\Pi>1 .
\end{equation}
In fact each ratio is either $A_qB_q/C_q$ or $B_q^2/G_q$.
Both exceed one, and the second is the larger since
$(C_q-G_q)/(A_q-B_q)=(1-1/q)^{-1}>G_q/B_q$.
The product bound is checked in \S\ref{sec:cert}.
Also $B_q=1-q^{-3}(1-q^{-2})^{-2}$ gives $\prod_{q>7}B_q>0.99$
by comparison with $\sum_{n>10}n^{-3}$, and $\mu_m\ge\mu_1>0.73$
by Appendix~\ref{sec:num}. Thus
$\sqrt2\,\mu_m\Pi>\sqrt2\cdot0.73\cdot0.99/1.004>1$.

We explain the finite comparison, since a bound independent of $m$
is essential. According as $m$ is odd, divisible by four, or twice
an odd number, take
\begin{equation}\label{bases}
 L=630,\quad 840,\quad 1680,
\end{equation}
respectively. Write $D=dh$, putting in $d$ precisely those powers
$q^j\parallel D$ for which $q^j\nmid L$. Thus $h\mid L$ and
$(h,d)=1$. We group \eqref{progSum}
by $d$. Put $n=\prod_{q^i\parallel L,\ q\nmid d}q^i$, so $h\mid n$.
For fixed $m\bmod L$ and $d$, choose $b,k$ by
\[
 db\equiv m\pmod n,\qquad nk\equiv m\pmod d .
\]
Here $b\bmod n$ is fixed, while $k\bmod d$ is subject to
$nk\equiv m\bmod L/n$. Indeed $(n,d)=1$ and $(d,L)=L/n$.
Thus the last congruence is precisely the compatibility condition
on the prescribed residues of $m$ modulo $d$ and $L$.
A choice of residues on $d$ gives
a number $s\bmod d$ by replacing the coordinate of $k$ at $q^j\parallel d$
by $k,0,2k$, according as the chosen residue is $0,m,-m$.
The rule for $Q$ always gives $s=k$. In particular the residues
$k$ arising from a fixed class of $m$ modulo $L$ are consecutive
steps of length $L/n$ modulo $d$, since adding $L$ to $m$
adds $L/n$ to $k$.

For the primes dividing $n$ form the list at index $b$, keeping
only local moduli dividing $n$. After the two ends have been
combined, a choice on $d$ contributes to the approximating sum,
apart from its weight,
\begin{equation}\label{Ztable}
 \sum_{(h,r,w)}w Z\left(\frac{b-r+ns/d}{h}\right).
\end{equation}
Indeed, the congruences
$a\equiv dr\bmod h$, $m-a\equiv ns\bmod d$ determine one class
modulo $dh$. Conversely every class in the two lists is obtained
in this way. Multiplication by $d$ is invertible on the primes
of $n$ and carries the signs at $b$ to those at $m$, preserving
the weights and, at $2$, the class $2\bmod4$. Since
$(m-a-ns)/d\equiv b-r\bmod h$, periodicity gives \eqref{Ztable}.
Negating $a$ replaces $(r,s)$ by $(-r,2k-s)$ modulo $h,d$,
respectively. Thus the two ends have already been paired at
fixed $d$ before any maximization. This argument works also for
even $d$.
If $2\mid d$, the dyadic factor is taken wholly on $d$.
In that case only the list for $2\parallel m$ can occur, and it
forces $32\mid d$ and $nk\equiv m\bmod16$.
For a cutoff $D_0$ use \eqref{Ztable} for $d\le D_0$, allowing
the error in \eqref{fineArc}. For the remaining $d$ we use
\eqref{crudeArc} and a bound for \eqref{Ztable}. For several $d$
divisible by the same prime $q>7$ we may first fix $m\bmod q$,
sum the separate bounds and only then maximize over $m\bmod q$.
This is the only extra congruence used in \S\ref{sec:cert}.

In \S\ref{sec:cert} we evaluate \eqref{finiteS} directly for $m<2^{15}$
and use the actual residues in \eqref{Ztable} for $2^{15}\le m<2^{23}$.
For $m\ge2^{23}$ we need just $315+210+420=945$ uniform bounds,
one for each admissible residue class in \eqref{bases}.

\begin{lemma}[Finite inequalities]\label{certprop}
For $1\le m<2^{15}$ we have $S_m<-\sqrt m/40$. For $m\ge2^{15}$
we have
\[
 \frac{S_m}{\mu_m\Pi\sqrt{2m}}<-\frac{21}{20000}.
\]
\end{lemma}

\begin{proof}[Proof of Theorem~\ref{nonzero}]
For $m<2^{15}$ the assertion is immediate from Lemma~\ref{certprop}.
Otherwise $\sqrt2\,\mu_m\Pi>1$ by \eqref{boundsPi}, so that
$S_m/\sqrt m<-21/20000<-1/1000$.
\end{proof}

By \eqref{enters} and the bound following \eqref{progSum},
\begin{equation}\label{signsize}
 \frac{\sqrt m}{250\pi^2}<-V_m\ll\sqrt m\qquad(m\ge1).
\end{equation}
To estimate the remainder in \eqref{allvar} we return to \eqref{cross}.

\section{The left derivative of the variance}\label{sec:all}

The coefficient of $\sqrt h$ involved one row of $K$. The
derivative of the variance of $T_0(h)$ involves every pair of
indices less than $m$. We shall expand $K$ in both indices.
The terms with equal or opposite frequencies give a single
cosine sum. The other terms contribute a bounded error.

\subsection{Fourier coefficients in one index}
For $\alpha\in\mathbb Q/\Z$ denote by
$e(\alpha a)$ the character of $\widehat{\Z}$ obtained by reduction
modulo the denominator. Put
\[
 \widehat K_b(\alpha)=
 \int_{\widehat{\Z}}K(a,b)e(-\alpha a)\,\dd a .
\]
These coefficients are real and even in $\alpha$. We require
a bound in terms of the denominator, including its prime powers.

\begin{lemma}\label{fourierrow}
We have $\widehat K_b(0)=0$ and, for $d\ge2$, $(n,d)=1$,
\begin{equation}\label{kdecay}
 \sup_{b\in\widehat{\Z}}|\widehat K_b(n/d)|\ll \frac{A(d)}{d^3},
 \qquad A(d)=\prod_{q\mid d}(3+C_*/q)
\end{equation}
for an absolute $C_*>0$. All coefficients depend continuously on $b$.
Moreover
\begin{equation}\label{Aavg}
 \sum_{d\le t} A(d)\ll t\log^2(2t)\qquad(t\ge1).
\end{equation}
\end{lemma}
\begin{proof}
The constant term vanishes by Lemma~\ref{row}. At $q^j$ and
$q\nmid u$ the coefficients of the two local factors are
$H_{q,j}(u,b)$ in \eqref{localhat}, \eqref{twohat} and
\[
 H^0_{q,j}(u,b)=\ind_{j=1}M_q(b)(A_q-B_q)/q
\]
respectively. Their constant terms are both $M_q(b)$.
By the two formulas for $H_{q,j}$ and the identity
$A_q-B_q=q^{-2}(1-q^{-2})^{-2}$, the coefficients of conductor
$q^j$ are bounded in modulus by $(3+C_*/q)q^{-3j}$.
Multiply by the Chinese remainder theorem, with the corresponding
unit numerators at the primes dividing $d$. The remaining constant
terms have bounded product, giving \eqref{kdecay} after subtraction.
Continuity follows from the uniform convergence in \eqref{globalk}.

Write $A=\tau_3*h$ under Dirichlet convolution, where $\tau_3$
counts ordered triples of factors. The local series for $h$, with
variable $z$, is $(1-z)^2(1+(2+C_*/q)z)$. Its linear coefficient
is $C_*/q$ and all other coefficients are bounded. Hence
$\sum_{r\ge1}|h(r)|/r<\infty$, and \eqref{Aavg} follows from
$\sum_{d\le t}\tau_3(d)\ll t\log^2(2t)$ by summing over two factors.
\end{proof}

\subsection{Fourier coefficients in both indices}\label{sec:twoindex}
We shall need more than the separate bounds in \eqref{kdecay}.
For $\alpha,\beta\in\mathbb Q/\Z$ put
\[
 \widehat K(\alpha,\beta)=
 \int_{\widehat{\Z}^{\,2}}K(a,b)e(-\alpha a-\beta b)\,\dd a\,\dd b .
\]
It vanishes on both axes by \eqref{rowmean}.
The two frequencies will always be written with their least common
denominator.

\begin{lemma}\label{pairhat}
Let $d\ge1$ and $(r,s,d)=1$. For every $\epsilon>0$,
\begin{equation}\label{off}
 |\widehat K(r/d,s/d)|\ll_\epsilon
       d^{-4+\epsilon}\big(d,rs(r^2-s^2)\big).
\end{equation}
If $(r,d)=1$, then
\begin{equation}\label{diag}
 \widehat K(r/d,\pm r/d)=
 \frac{f(d)}{d^3}-\frac{\mu^2(d)}{d^6}\prod_{q\mid d}(1-q^{-2})^{-4},
\end{equation}
where $\mu$ is the M\"obius function and $f$ is multiplicative, with
\begin{equation}\label{fdiag}
 f(q)=\frac{1-q^{-1}-q^{-2}}{(1-q^{-2})^3},\qquad
 f(q^j)=\frac{1-q^{-1}}{(1-q^{-2})^3}\quad(j\ge2).
\end{equation}
These formulas include $q=2$. The double Fourier series of $K$
converges absolutely.
\end{lemma}

\begin{proof}
By \eqref{globalk} we take the difference of two products.
At $q^j\parallel d$ multiply $r,s$ by the inverse of $d/q^j$
modulo $q^j$, obtaining $u,v$. By symmetry suppose $q\nmid u$.
On $v=\pm u$ formula \eqref{unified} gives $f(q^j)/q^{3j}$
since $c_{q^j}(0)=\varphi(q^j)$. For all $v$ its modulus is at most
\[
 (1-q^{-2})^{-3}(1+q^{-1})q^{-4j}(q^j,rs(r^2-s^2)).
\]
Indeed $|c_Q(b)|\le(Q,b)$. For $j=1$ and $q\mid v$ the
quantity in braces in \eqref{unified} is $q-q^{-1}$.
For the product of the means the local coefficient is zero for
$j>1$. For $j=1$ it is $(1-q^{-2})^{-2}q^{-3}$ if $q\mid v$,
and $(1-q^{-2})^{-4}q^{-6}$ otherwise. Both constant terms
are one by \eqref{localmass}. Multiplying separately, and using
$\prod_{q\mid d}(1+O(1/q))\ll_\epsilon d^\epsilon$, gives
\eqref{off} and \eqref{diag}, including $d=1$.

For each product, at conductor $q$ only $O(q)$ pairs have
$q\mid rs(r^2-s^2)$. The sum of the absolute values at this
conductor is therefore $O(q^{-2})$. For $j\ge2$ the bound
$O(q^{-3j})$ on each of at most $q^{2j}$ pairs gives
$O(\sum_{j\ge2}q^{-j})=O(q^{-2})$ in all. The products of the local
absolute sums converge, and continuity gives Fourier inversion
everywhere.
\end{proof}

We record a consequence used also in Appendix~\ref{sec:weights}.
For $0\le a,b<2$ and $a+b<3$,
\begin{equation}\label{sumtrick}
 \sum_{\substack{d\ge2,\ 0<|r|,|s|\le d/2\\
            (r,s,d)=1,\ r^2\ne s^2}}
 |\widehat K(r/d,s/d)|
 \left(\frac{d}{|r|}\right)^a\left(\frac{d}{|s|}\right)^b
 \ll_{a,b}1 .
\end{equation}
We may increase the exponents so that both exceed one and their
sum is still less than three. Choose $0<\epsilon<3-a-b$ for
these enlarged exponents. By \eqref{off} the sum over $d$,
apart from $|r|^{-a}|s|^{-b}$, is at most a constant times
\begin{equation}\label{gcd}
 \sum_{d\ge1}\frac{(d,B)}{d^{4-a-b-\epsilon}}
 =\zeta(4-a-b-\epsilon)\sum_{l\mid B}
             \frac{\varphi(l)}{l^{4-a-b-\epsilon}}
 \ll_{a,b,\epsilon}\tau(B),\qquad B=|rs(r^2-s^2)|.
\end{equation}
This follows on writing $(d,B)=\sum_{l\mid(d,B)}\varphi(l)$.
Now $\tau(B)\ll_\nu B^\nu\le |rs|^{3\nu}$.
Taking $0<3\nu<\min(a-1,b-1)$ gives convergence even with the
restriction $\max(|r|,|s|)\le d/2$ removed in this majorant.
For $a+b<2$ we may include $r^2=s^2$, by \eqref{diag} and
$\sum_{d\ge2}d^{-3}\sum_{1\le r\le d/2}(d/r)^{a+b}<\infty$.

\subsection{The derivative of the variance}\label{sec:fall}
In \eqref{cross} the derivative of $\Var T_0(h)$ at zero is $s_m$.
The covariance gives the singular term in the derivative of
$\sigma^2$, and the term in $K(m,m)$ gives a constant.

\begin{prop}\label{leftprop}
Uniformly for $0<h<y_{m+1}-y_m$ we have
\begin{equation}\label{sharpslope}
 (\sigma^2)'(y_m+h)=\frac{V_m}{2\sqrt h}+s_m
        +\frac{4K(m,m)}{\pi^2}+O\big(\sqrt{h/m}\big).
\end{equation}
For integers $M\ge1$ and $M\le m<2M$ we have
\begin{equation}\label{leftseries}
 s_m
   =-\frac1{\pi^3}\sum_{d\le M}\frac{f(d)}d
     \sum_{\substack{1\le r<d/2\\(r,d)=1}}
         \frac{\cos(4\pi mr/d)}{r^2}+O(1).
\end{equation}
\end{prop}
\begin{proof}
Put $x=\sqrt{m^2+4h}$. The exponential sum belonging to $T_0(h)$
in \eqref{split} is
\[
 P(v,h)=\sum_{|a|<m}\sqrt{x^2-a^2}\,e(va).
\]
Primes on $P$ and $T_0$ denote differentiation in $h$. Write
$\|v\|$ for the distance of $v$ to the nearest integer. For
$0<\|v\|\le1/2$ and $0\le h\le y_{m+1}-y_m$ we claim that
\begin{align}
 |P(v,h)|&\ll\min(m^2,\sqrt m\,\|v\|^{-3/2}),\nonumber\\
 |P'(v,h)|&\ll\min(1,(m\|v\|)^{-1/2}),\qquad
 |P''(v,h)|\ll m^{-3/2}.\label{ab}
\end{align}
Indeed the coefficient in $P'$ is $2/\sqrt{x^2-a^2}$.
Since $x^2-a^2\ge m(m-|a|)$ for $|a|<m$, the sum of its
absolute values is bounded uniformly for $0\le h\le y_{m+1}-y_m$.
The terms with
$m-|a|\le\|v\|^{-1}$ contribute $O((m\|v\|)^{-1/2})$.
On either half of the remaining interval $(x^2-a^2)^{-1/2}$ is
monotone and $O((\|v\|/m)^{1/2})$. Partial summation gives the
same bound for the sum there. A second differentiation costs
$\ll\sum_{|a|<m}(m^2-a^2)^{-3/2}\ll m^{-3/2}$.

At $h=0$ Poisson summation gives
\[
 P(v,0)=\sum_{n\in\Z}
       \frac{m}{2|n-v|}J_1(2\pi m|n-v|).
\]
Indeed the Fourier transform of $\sqrt{(m^2-t^2)_+}$ at a positive
frequency $u$ is $mJ_1(2\pi mu)/(2u)$, by the substitution
$t=m\cos\vartheta$ and the recurrence for Bessel functions
\cite[\S\S10.6, 10.9]{DLMF}. The translates converge absolutely
by $J_1(z)\ll z^{-1/2}$ for $z>0$. This gives the first estimate
in \eqref{ab} at zero. Since $h\le m/2+1/4\le 3m/4$,
integration of the bound for $P'$ costs at most
$O(\sqrt m\,\|v\|^{-1/2})$. The trivial estimate $O(m^2)$
is uniform on the same interval.

\smallskip\noindent\textit{The terms with $|a|<m$.}
Since $K$ is even in each variable, Lemma~\ref{pairhat} gives
\begin{equation}\label{old}
 \frac{\dd}{\dd h}\Var T_0(h)
 =\frac1{2\pi^2}\sum_{d\ge2}
 \sum_{\substack{-d/2<r,s\le d/2\\rs\ne0,\ (r,s,d)=1}}
 \widehat K(r/d,s/d)P(r/d,h)P'(s/d,h).
\end{equation}
The same expansion applies after another differentiation.
Indeed the original sums over $a,b$ are finite, and the Fourier
series of $K$ is absolutely convergent.

For $r^2\ne s^2$ the factors $\sqrt m$ and $1/\sqrt m$ in
\eqref{ab} cancel. By \eqref{sumtrick} with $a=3/2$, $b=1/2$
the contribution is $O(1)$.
On $s=\pm r$, \eqref{diag} and
\eqref{ab} give for each $d$ a bound
\[
 \ll d^{-3}\sum_{1\le r\le d/2}\min(m^2,d^2/r^2)
 \ll\begin{cases}
 d^{-1},& d\le m,\\
 m/d^2,& d>m.
 \end{cases}
\]
For $d>m$ we split at $r=d/m$. Thus the diagonals with $d>M$
cost $O(1)$ when $M\le m<2M$. Those with $d=2$, where
$1/2$ has only one representative, cost $O(1)$ as well.
The term subtracted in \eqref{diag} contributes
$O(\sum_d d^{-4})$.

The derivative of the right side of \eqref{old} is $O(1/m)$.
In fact, by \eqref{sumtrick} including the diagonals,
\[
 \sum_{d,r,s}|\widehat K(r/d,s/d)|
               \left(\frac d{|r|}\right)^{3/2}<\infty
\]
over the range in \eqref{old}. The same holds with $s$ in place
of $r$. By \eqref{ab} the derivative of the product of the two
exponential sums is
\[
 \ll\frac1m
   \left(\frac{d}{\sqrt{|rs|}}+\left(\frac d{|r|}\right)^{3/2}\right).
\]
The first term in parentheses is at most the sum of the two
weights just considered. This proves the assertion.

Evaluating at zero we obtain
\begin{equation}\label{oldchange}
 \frac{\dd}{\dd h}\Var T_0(h)=s_m+O(h/m).
\end{equation}
\smallskip\noindent\textit{The two diagonals.}
Let $v=r/d$ with $0<r<d/2$ and $d\le M$. We have
\begin{align*}
 P(v,0)&=\frac{m}{2v}J_1(2\pi mv)+O(\sqrt m),\\
 P'(v,0)&=2\pi J_0(2\pi mv)+O(m^{-1/2}).
\end{align*}
For the first formula retain $n=0$ in the Poisson sum above.
For the second compare $P'(v,0)$ directly with
\[
 2\int_{-m}^m \frac{e(vt)}{\sqrt{m^2-t^2}}\,\dd t=2\pi J_0(2\pi mv).
\]
The two end intervals of length one cost $O(m^{-1/2})$.
On the remainder the supremum and total variation of the
coefficient are $O(m^{-1/2})$. On every subinterval the sum of
$e(va)$ differs from the integral of $e(vt)$ by $O(1)$, by the
geometric sum and $1/(e(v)-1)-1/(2\pi i v)=O(1)$. Partial
summation gives the stated error.

As $mv\ge1$, the leading terms of the two Bessel functions have
phases $2\pi mv-3\pi/4$ and $2\pi mv-\pi/4$, respectively
\cite[\S10.17]{DLMF}. Their product gives
\[
 P(v,0)P'(v,0)=-\frac{\cos(4\pi mv)}{2\pi v^2}
                  +O(v^{-3/2}+m^{-1}v^{-3}).
\]
In fact the errors in the two leading terms are
$O(\sqrt m+m^{-1/2}v^{-5/2})$ and
$O(m^{-1/2}+(mv)^{-3/2})$. After multiplication by $f(d)/d^3$
and summation over $r$, the error in the product is
$O(d^{-3/2}+m^{-1})$ for each $d\le M$. There are four choices
of signs on $s=\pm r$ for each positive $r<d/2$. The factor
$1/(2\pi^2)$ in \eqref{old} therefore gives $-1/\pi^3$ in
\eqref{leftseries}.

\smallskip\noindent\textit{The new term.}
Expanding $K(a,m)$ in $a$ and using \eqref{kdecay} and \eqref{ab}
we find
\[
 |\Cov(T'_0(h),W_m)|\ll m^{-1/2}
    \sum_{d\ge2}\frac{A(d)}{d^3}\sum_{1\le r\le d/2}(d/r)^{1/2}
 \ll m^{-1/2}
\]
by \eqref{Aavg}. Thus $\Cov(T_0(h),W_m)=S_m/\pi+O(h/\sqrt m)$.
The derivative of the middle term of \eqref{cross} is consequently
$V_m/(2\sqrt h)+O(\sqrt{h/m})$. Adding \eqref{oldchange} and
$4K(m,m)/\pi^2$ proves \eqref{sharpslope}, since $h/m\le3/4$.
\end{proof}

Since $K(m,m)\ll1$, this proves \eqref{twochanges}. Integration
of \eqref{sharpslope} gives, uniformly for $0\le h\le y_{m+1}-y_m$,
\begin{equation}\label{nextterm}
 \sigma^2(y_m+h)-\sigma^2(y_m)
 =V_m\sqrt h+
 \left(s_m+\frac{4K(m,m)}{\pi^2}\right)h
       +O(h^{3/2}/\sqrt m).
\end{equation}
The singularity at $h=0$ is integrable. Continuity in \eqref{cross}
gives the formula at $y_{m+1}$ by passage to the limit from the left.

\section{The length of the interval of decrease}\label{sec:length}

By \eqref{twochanges} and \eqref{signsize}, the longest subinterval
of $[y_m,y_{m+1}]$ with left endpoint $y_m$ on which $\sigma^2$
decreases strictly has length comparable to
\begin{equation}\label{lengthscale}
 \frac{m}{(1+\max(0,s_m))^2}.
\end{equation}
For the lower bound take $h$ at most a sufficiently small multiple
of the expression on the right. The derivative is then negative.
If $s_m$ is sufficiently large and positive, the derivative is
positive at $h=Cm/s_m^2$ for a suitable absolute $C$, and
$h\le m/2$. In all other cases the gap itself gives the upper bound.

\subsection{Proof of the main theorem}
Throughout this section sums and counts over $m$ refer to
$M\le m<2M$, with $M$ a positive integer. For $1\le D\le M$ put
\[
 \mathcal P_D(m)=\sum_{d\le D}\frac{f(d)}d
    \sum_{\substack{1\le r<d/2\\(r,d)=1}}\frac{e(2mr/d)}{r^2}.
\]
Thus $s_m=-\pi^{-3}\Re\mathcal P_M(m)+O(1)$ by \eqref{leftseries}.
We estimate $s_m$ and the mean square of the error in truncating
this sum. The latter estimate is used in \S\ref{sec:except}.

\begin{lemma}\label{leftbounds}
For $M\ge1$ we have
\begin{equation}\label{leftsize}
 |s_m|\ll(\log(2m))^{2/3},\qquad \sum_m |s_m|^2\ll M .
\end{equation}
Moreover
\begin{equation}\label{halfseries}
 s_m=-\pi^{-3}\Re\mathcal P_{\sqrt M}(m)+O(1),
\end{equation}
and, for $1\le D\le\sqrt M$,
\begin{equation}\label{tailsquare}
 \frac1M\sum_m|\mathcal P_{\sqrt M}(m)-\mathcal P_D(m)|^2\ll D^{-1}.
\end{equation}
All constants are absolute.
\end{lemma}

\begin{proof}
By \eqref{fdiag}, $0<f(d)\le32/27$. The factors at odd primes
are less than one. Write
\[
 \ind_{(d,r)=1}f(d)=\sum_{l\mid d}g_r(l).
\]
For $q\nmid r$ we have $g_r(q)=f(q)-1=O(1/q)$,
$g_r(q^2)=q^{-2}(1-q^{-2})^{-3}$ and $g_r(q^j)=0$ for $j>2$.
For $q\mid r$ the only nonzero coefficient beyond the constant
is $g_r(q)=-1$. Consequently, for each $\beta>0$,
\begin{equation}\label{grsum}
 \sum_{l\ge1}\frac{|g_r(l)|}{l^\beta}
 \ll_\beta\prod_{q\mid r}(1+q^{-\beta})\le\tau(r).
\end{equation}

In $\mathcal P_M-\mathcal P_D$ we may extend the sum over $r$
to all positive $r$ prime to $d$ at a cost
$O(\sum_{d>D}d^{-2})$. We allow $D=0$ here, with the second
sum empty. For each $r$ the sum over $d$, before multiplication
by $r^{-2}$, becomes
\begin{equation}\label{reciprocalpart}
 \sum_{l\le M}\frac{g_r(l)}{l}
    \sum_{D/l<n\le M/l}\frac{e(Q/n)}n,\qquad Q=2mr/l .
\end{equation}
Take first $D=\sqrt M$. The terms $n\le\sqrt Q$ in the inner
sum cost $O(1+\log(2rl))$, since the ratio of the
endpoints is $\sqrt Q/(\sqrt M/l)\le2\sqrt{rl}$.
Above $\sqrt Q$ the difference between the sum and the corresponding
integral is
\[
 \ll Q^{-1/2}+\int_{\sqrt Q}^\infty(x^{-2}+Qx^{-3})\,\dd x\ll1 .
\]
On putting $v=Q/x$, the integral, when present, becomes an integral
of $e(v)/v$ with lower limit $2mr/M\ge2$, and is bounded.
As $(1+\log(2rl))/l\ll\log(2r)/\sqrt l$, \eqref{grsum} with
$\beta=1/2$ bounds \eqref{reciprocalpart} by $O(\tau(r)\log(2r))$. Summation with weight $r^{-2}$ proves
\eqref{halfseries}.

For the individual estimate take $D=0$. By Suzuki
\cite[Lemma~3]{Suzuki}, for $P,Q\ge4$ and $P<P'\le2P$,
\[
 \left|\sum_{P<n\le P'} e(Q/n)\right|
 \ll P\exp\left(-\gamma\frac{(\log P)^3}{(\log Q)^2}\right)+P^2/Q
\]
with an absolute $\gamma>0$. Partial summation on dyadic intervals
gives
\begin{equation}\label{recip}
 \left|\sum_{n\le N}\frac{e(Q/n)}{n}\right|
 \ll (\log(2Q))^{2/3}\qquad(1\le N\le Q,\ Q\ge2).
\end{equation}
The terms with $n\le4$ and the case $2\le Q<4$ cost $O(1)$.
The exponential terms contribute
$\ll1+\int_0^\infty\exp(-\gamma t^3/(\log Q)^2)\,\dd t$,
and the other terms $O(1+N/Q)$. Since $M/l\le Q\le4Mr$,
\eqref{grsum} gives the first bound in \eqref{leftsize} on summing
$\tau(r)(\log(8Mr))^{2/3}/r^2$.

For \eqref{tailsquare} retain $0<r<d/2$. In a block
$H<d\le\min(2H,\sqrt M)$ the points $2r/d$ are distinct modulo
one. Indeed they lie in $(0,1)$ and $r/d$ is reduced. Their
distances on the circle are at least $1/(4H^2)$. The sum of the
squares of their coefficients is $\ll 1/H$. The large sieve
therefore gives
\[
 \left(\frac1M\sum_m
       |\mathcal P_{\min(2H,\sqrt M)}(m)-\mathcal P_H(m)|^2
       \right)^{1/2}\ll H^{-1/2}.
\]
For completeness, take disjoint arcs of length $1/(4H^2)$ about
the points and put $A(v)=\sum_m a_m e(mv)$. At each centre
$|A|^2$ is bounded by its mean on the arc plus the integral of
$2|AA'|$ there. Parseval's identity and Schwarz's inequality
give a total $\ll(H^2+M)\sum_m|a_m|^2$. Duality gives the
displayed bound since $H^2\le M$. Sum over $H=D,2D,\ldots$
by the triangle inequality. This proves \eqref{tailsquare}.
Taking $D=1$ and using \eqref{halfseries} gives the mean square
in \eqref{leftsize}.
\end{proof}

\begin{proof}[Completion of the proof of Theorem~\ref{moving}]
The limit was obtained in \eqref{limitvariance}, and the inequalities
for $-V_m$ in \eqref{signsize}. By \eqref{nextterm}, uniformly for
$0\le h\le y_{m+1}-y_m$,
\begin{equation}\label{intfall}
 \sigma^2(y_m+h)-\sigma^2(y_m)=V_m\sqrt h+hs_m+O(h).
\end{equation}
Lemma~\ref{leftbounds} gives \eqref{allvar}. For a sufficiently
small absolute $c$ and $0<h\le cm/(\log(2m))^{4/3}$, the last
two terms of \eqref{twochanges} together have modulus at most
$|V_m|/(4\sqrt h)$. This proves \eqref{mainfall} and, on integration,
\begin{equation}\label{uniformdrop}
 \sigma^2(y_m)-\sigma^2(y_m+h)\asymp\sqrt{mh}
 \qquad\left(0<h\le\frac{cm}{(\log(2m))^{4/3}}\right).
\end{equation}
\end{proof}

\subsection{Exceptional indices}\label{sec:except}
We count the indices $m$ for which $(\sigma^2)'$ is nonnegative
somewhere in $(y_m,y_m+um]$, and those for which $\sigma^2$
exceeds $\sigma^2(y_m)$ throughout $[y_m+um,y_{m+1}]$.

\begin{theorem}\label{exceptional}
Let $M\ge2$ and $0<u\le1/2$. Among $M\le m<2M$ let $E$ count
those indices for which
\[
  (\sigma^2)'(y_m+h)\ge0\qquad\text{for some }0<h\le um,
\]
and let $R$ count those for which
\begin{equation}\label{recovery}
 \sigma^2(y_m+h)>\sigma^2(y_m)
       \qquad\text{for every }um\le h\le y_{m+1}-y_m .
\end{equation}
There are absolute constants $C_0>C>c>0$ and $0<u_0<1/2$ such
that
\begin{equation}\label{typical}
 R\le E\ll M\exp(-c/\sqrt u)
\end{equation}
throughout this range. If $u\le u_0$ and
$M\ge\exp(\exp(C_0/\sqrt u))$, then
\begin{equation}\label{twotails}
 \exp\big(-\exp(C/\sqrt u)\big)
 \le\frac RM\le\frac EM\le
 \exp\big(-\exp(c/\sqrt u)\big).
\end{equation}
\end{theorem}

Put $t=u^{-1/2}$. For suitable absolute $0<a<b$ and all
sufficiently large $t$ we have
\begin{equation}\label{twoevents}
 \#\{m:s_m>bt\}\le R\le E\le\#\{m:s_m>at\}.
\end{equation}
Indeed for $h\ge um$ the first term on the right of
\eqref{intfall} has modulus $\ll th$. For $h\le um$ the first
term on the right of \eqref{twochanges} is negative and has
modulus $\gg t$. Both assertions use \eqref{signsize}. The middle
inequality holds for every $u$ by the mean value theorem on
$[y_m,y_m+um]$.

\begin{proof}[Proof of the upper bounds]
Since $|\mathcal P_D(m)|\ll\log(2D)$, take
$D=\min(\sqrt M,\exp(\delta t))$ with $\delta>0$ sufficiently
small. By \eqref{halfseries}, for large $t$ a slope $s_m>at$
requires $|\mathcal P_{\sqrt M}(m)-\mathcal P_D(m)|\gg t$.
This is impossible if $D=\sqrt M$. Otherwise \eqref{tailsquare}
gives $E/M\ll t^{-2}\exp(-\delta t)$, proving \eqref{typical}
after adjustment of the constants for bounded $t$.

The sharper bound depends on a restriction on the prime factors
of the denominators. For every integer $k\ge1$ and $1\le D\le M$
we have, with an absolute constant $A\ge1$,
\begin{equation}\label{highmoments}
 \frac1M\sum_m|\mathcal P_D(m)|^{2k}
 \le (A\log(2k))^{2k}+\frac{(AD)^{2k}}M .
\end{equation}
In the expansion of $\mathcal P_D^k\overline{\mathcal P_D}^{\,k}$
the frequency of a term is a signed sum of $2r_i/d_i$,
$1\le i\le2k$. If it is not integral, the exponential has mean
zero over a period dividing $[d_1,\ldots,d_{2k}]$. Hence its mean
over our interval has modulus at most $d_1\cdots d_{2k}/M$.
The denominators in the coefficients cancel this product.
Summing first over the numerators with weight $r_i^{-2}$ gives
the second term in \eqref{highmoments}.

For an integral frequency no odd prime can divide just one
denominator. Indeed, on multiplication by the least common
multiple, the sum would be divisible by that prime, whereas
exactly one summand would be a unit, since $(r_i,d_i)=1$.
This necessary condition suffices for an upper bound.
Sum absolutely over the numerators and remove the upper bound
on the denominators. Imposing the condition only at primes
$q>2k$ gives, apart from an absolute constant to the power $2k$,
\[
 \prod_{q\le2k}(1-1/q)^{-2k}
 \prod_{q>2k}\left(1+\sum_{j=2}^{2k}
               \binom{2k}{j}(q-1)^{-j}\right).
\]
Here $j$ counts the denominators divisible by $q$ and
$\sum_{i\ge1}q^{-i}=1/(q-1)$. It is essential to allow an even denominator to occur alone.
For example $2/10+2/5-4/5-4/5=-1$.
Since $2k/(q-1)\le1$ in the second product, its logarithm is
$\ll k^2\sum_{q>2k}q^{-2}\ll k$. The first product is at most
$(A_1\log(2k))^{2k}$ by Mertens' inequality. To see the bound
directly, take $x=2k$ and $\alpha=1+1/\log x$. The logarithm
of $\prod_{q\le x}\frac{1-q^{-\alpha}}{1-q^{-1}}$ is at most
\[
 \frac1{\log x}\sum_{q\le x}\frac{\log q}{q-1}\le 4,
\]
since $\lfloor x/q\rfloor\ge x/(2q)$ and
$\sum_{q\le x}\lfloor x/q\rfloor\log q\le\log(x!)$.
Now $\zeta(\alpha)\le1+\log x$. This proves \eqref{highmoments}.

By \eqref{halfseries}, $s_m>at$ implies
$|\mathcal P_{\sqrt M}(m)|>2\kappa t$ for some absolute
$\kappa>0$ and all large $t$. Take
\[
 k=\lfloor\exp(\delta t)\rfloor,\qquad D=\exp(k),
\]
decreasing $\delta$ so that $A\log(2k)\le\kappa t/2$. If
$\log M\ge6k^2$, then $D\le\sqrt M$ and $(AD)^{2k}/M\le e^{-k^2}$
for large $k$. Either the short sum or the remainder must have
modulus greater than $\kappa t$. By \eqref{tailsquare} and
\eqref{highmoments},
\[
 \frac EM\ll\frac{e^{-k}}{t^2}+2^{-2k}
                         +\frac{e^{-k^2}}{(\kappa t)^{2k}}.
\]
This is at most $\exp(-\exp(ct))$ for any fixed $0<c<\delta$
and sufficiently large $t$. The condition on $M$ is satisfied
if $C_0>2\delta$ and $t$ is large enough.
\end{proof}

\subsection{Two arithmetic progressions}
The lower bound in \eqref{twotails} requires large positive values
of $s_m$. We average \eqref{leftseries} on two progressions.
The second gives large negative values of $s_m$.

\begin{lemma}\label{leftmean}
Let $M\ge4$ and let $L$ be odd, $1\le L\le\sqrt M$. The mean of
$s_m$ on either of the indicated progressions in $M\le m<2M$ is
\begin{equation}\label{progression}
 \frac{\zeta(2)}{\pi^3}
 \left(\sum_{b\mid L}\frac{f(b)}b\prod_{q\mid b}(1-q^{-2})\right)
 \begin{cases}
   \phantom{-}1/2,&4m\equiv1\pmod L,\\
   -11/9,&m\equiv0\pmod L
 \end{cases}
 +O(1).
\end{equation}
The error is absolute.
\end{lemma}

\begin{proof}
Each mean is over $M/L+O(1)\asymp M/L$ terms. As $(r,d)=1$,
$e(2mr/d)$ is constant on a progression of difference $L$
precisely when $d\mid2L$. For $d\nmid2L$ the modulus of its mean
is $\ll\min(1,L/(M\|2Lr/d\|))$. For $d\le M/L$ use the bound
$O(Ld/M)$. Summing with weight $O(1/(dr^2))$ costs $O(1)$.
For $d>M/L$ and $r<d/(4L)$ use $O(d/(Mr))$, again at a total
cost $O(1)$. The remaining terms cost
$O(\sum_{d>M/L}L/d^2)=O(L^2/M)$. These estimates are independent
of the residue class.

All divisors of $2L$ occur since $2L\le M$. Write them as
$b$ and $2b$, with $b\mid L$. On the first progression write
$4m=1+jb$, where $j$ is odd. For $d=b$ the cosine is
$(-1)^r\cos(\pi r/b)$. Replacing the second factor by one
and extending the sum to all positive $r$ prime to $b$ costs
\[
 \ll b^{-2}\sum_{r<b/2}1+\sum_{r\ge b/2}r^{-2}\ll b^{-1}.
\]
The even terms contribute one quarter of the unsigned sum.
Thus the inner sum in \eqref{leftseries} is
\[
 -\tfrac12\zeta(2)\prod_{q\mid b}(1-q^{-2})+O(1/b).
\]
For $d=2b$, $r$ is odd and
$\cos(\pi rj/2+\pi r/(2b))=O(r/b)$. The inner sum is now
$O(\log(2b)/b)$.

On the second progression every surviving cosine is one.
For $d=b,2b$ the inner sum equals
$\zeta(2)\prod_{q\mid d}(1-q^{-2})+O(1/d)$.
Combining the two denominators multiplies the main term for
$b$ by
\[
 1+\frac{f(2)}{2}(1-2^{-2})=1+\frac29=\frac{11}9 .
\]
All errors after multiplication by $f(d)/d$ sum to $O(1)$.
The minus sign in \eqref{leftseries} gives \eqref{progression}.
\end{proof}

\begin{proof}[Proof of the lower bound in \eqref{twotails}]
Take $L=\prod_{3\le q\le z}q$ over odd primes. The divisor sum
in \eqref{progression} is
\begin{equation}\label{primeslope}
 \prod_{3\le q\le z}
 \left(1+\frac{f(q)(1-q^{-2})}{q}\right)\asymp\log z
 \qquad(z\ge3).
\end{equation}
Indeed each factor multiplied by $1-1/q$ is positive and
$1+O(q^{-2})$, by \eqref{fdiag}. The upper bound follows as above,
and $\prod_{q\le z}(1-1/q)^{-1}\ge\sum_{n\le z}1/n$ gives the
lower bound.

Let $z=\exp(Bt)$ with $B$ so large that the mean on
$4m\equiv1\bmod L$ exceeds $bt+1$ whenever $L\le\sqrt M$ and
$t$ is large. Let $\A$ consist of the $m$ in $[M,2M)$ on this
progression with $s_m>bt$. Summing $s_m-bt$ and discarding
nonpositive terms, we obtain the first inequality below. The
others follow from Schwarz's inequality and \eqref{leftsize}.
\[
 M/L\ll\sum_{m\in\A}s_m
 \le\left(|\A|\sum_{M\le m<2M}|s_m|^2\right)^{1/2}
 \ll(M|\A|)^{1/2}.
\]
By \eqref{twoevents}, $R\ge|\A|\gg M/L^2$. Since $\log L\le z\log z$,
\[
 \frac RM\gg L^{-2}\ge\exp(-2Bt\exp(Bt)).
\]
For any fixed $C>B$ and all sufficiently large $t$ the right
side, even after multiplication by the implied constant,
exceeds $\exp(-\exp(Ct))$. Choose $C_0>\max(C,2\delta)$ and then $u_0$
sufficiently small. Both $L\le\sqrt M$ and $\log M\ge6k^2$
hold in the asserted range. This completes the proof of
Theorem~\ref{exceptional}.
\end{proof}

\subsection{A prescribed proportion of exceptions}
We can now give the order of the fraction of a gap on which the
variance must decrease if a small proportion of exceptions is
allowed.

\begin{cor}\label{fraction}
Let $0<\epsilon<1$. Take the supremum of the numbers
$\lambda\in[0,1]$ for which $\sigma^2$ is strictly decreasing on
\[
 [y_m,\,y_m+\lambda(y_{m+1}-y_m)]
\]
for all but at most $\epsilon M$ integers $M\le m<2M$. For
$\epsilon$ sufficiently small this supremum is
\begin{equation}\label{fractionorder}
 \asymp\frac1{(\log\log(1/\epsilon))^2}
 \qquad\big(M\ge\exp((\log(1/\epsilon))^A)\big)
\end{equation}
for an absolute $A>0$. The constants of comparison are absolute.
\end{cor}

\begin{proof}
Apply \eqref{twotails} with
\[
 u_-=\left(\frac{c}{2\log\log(1/\epsilon)}\right)^2,
 \qquad
 u_+=\left(\frac{2C}{\log\log(1/\epsilon)}\right)^2 .
\]
Both values are admissible for $A>2C_0/c$ and small $\epsilon$.
At $u_-$ the upper bound for $E/M$ is
$\exp(-(\log(1/\epsilon))^2)<\epsilon$.
Outside this set the derivative stays negative up to $u_-m$.
Since $y_{m+1}-y_m\le m$, the fraction $u_-$ is admissible.

At $u_+$ the lower bound for $R/M$ is
$\exp(-\sqrt{\log(1/\epsilon)})>\epsilon$.
On each of these indices the variance already exceeds its value
at $y_m$ when $h=u_+m$. Since $y_{m+1}-y_m>m/2$, no fraction
as large as $2u_+$ is admissible. This proves \eqref{fractionorder}.
\end{proof}

For each fixed $0<u\le1/2$ and all sufficiently large $M$, a
positive proportion of the indices satisfy \eqref{recovery}. For $u>u_0$ this follows by inclusion.
There are also, in every sufficiently large block, indices for
which the variance exceeds its initial value throughout
\begin{equation}\label{early}
 \frac{C_1m}{(\log\log m)^2}\le h\le y_{m+1}-y_m
\end{equation}
with an absolute $C_1$. Indeed take $u=(C_0/\log\log M)^2$ in
\eqref{twotails}, and increase the constant to replace $M$ by $m$.
Thus no fixed fraction works for every large $m$. The optimal
uniform length between \eqref{mainfall} and \eqref{early} remains
open.

\smallskip\noindent\textit{The minimum and the return.}
Along any sequence with $s_m\to+\infty$, for all sufficiently large
$m$ the variance has just one minimum between $y_m$ and $y_{m+1}$
and returns just once to its value at $y_m$. The distances of these
points from $y_m$ are respectively asymptotic to
\[
 \left(\frac{V_m}{2s_m}\right)^2,\qquad
 \left(\frac{V_m}{s_m}\right)^2.
\]
Indeed, in the open gap
\[
 (\sigma^2)''(y_m+h)=-\frac{V_m}{4h^{3/2}}+O\big((mh)^{-1/2}\big).
\]
The estimate following \eqref{old} bounds the second derivative of
$\Var T_0(h)$ by $O(1/m)$. In \eqref{cross} the covariance differs
from its initial value by $O(h/\sqrt m)$. Its derivatives of
orders one and two are $O(m^{-1/2})$ and $O(m^{-3/2})$, the latter
by summing the absolute second derivatives of the coefficients as
in \eqref{ab} and using $K(a,m)\ll1$. The last term is linear.

By \eqref{signsize} the variance is strictly convex up to $h=c_1m$
for some absolute $0<c_1<1/2$. For $c_1m\le h<y_{m+1}-y_m$
both $(\sigma^2)'(y_m+h)$ and $\sigma^2(y_m+h)-\sigma^2(y_m)$
are positive for all sufficiently large $m$ in the sequence,
by \eqref{twochanges} and \eqref{intfall}. Since the right
derivative at $y_m$ is $-\infty$, uniqueness follows. Equating
the derivative and the change of variance in turn to zero gives
the two asymptotic formulae. Thus along this sequence the return
point is asymptotically four times as far from $y_m$ as the minimum.

\subsection{Differences at consecutive points \texorpdfstring{$y_m$}{ym}}
The two progressions of Lemma~\ref{leftmean} give changes of
opposite signs over a whole gap. Both can exceed in modulus
the increase of the linear term in \eqref{law} by an arbitrarily
large factor.

\begin{cor}\label{neighbours}
For each choice of sign and every sufficiently large integer $M$,
\begin{equation}\label{twosigns}
 \max_{M\le m<2M}
 \left(\pm\frac{\sigma^2(y_{m+1})-\sigma^2(y_m)}{m}\right)
       \gg\log\log M .
\end{equation}
For a positive proportion of the indices in each such block
the variance decreases strictly throughout $[y_m,y_{m+1}]$.
\end{cor}

\begin{proof}
Put $h=m/2+1/4$ in \eqref{intfall}. Since $|V_m|\ll\sqrt m$
and $s_m/m\ll1$ by \eqref{leftsize}, we have
\begin{equation}\label{gap}
 \frac{\sigma^2(y_{m+1})-\sigma^2(y_m)}{m}
     =\tfrac12s_m+O(1).
\end{equation}
Take $z=\sqrt{\log M}$ and $L$ as in \eqref{primeslope}. Then
$\log L\le z\log z$ gives $L\le\sqrt M$ for large $M$.
By \eqref{progression} and \eqref{primeslope}, the mean of $s_m$
is $\gg\log\log M$ on the first progression and that of $-s_m$
is $\gg\log\log M$ on the second. This proves \eqref{twosigns}.

Now choose $B$ larger than the absolute error bound in
\eqref{twochanges}. Fix $z$ so large that the mean of $-s_m$
on the multiples of $L$ exceeds $B+1$. As in the proof of the
lower bound in \eqref{twotails}, $\gg M/L^2$ indices have $s_m<-B$. For each of them \eqref{twochanges} and $V_m<0$
give a negative derivative throughout the open gap. Continuity
gives strict decrease on the closed interval. Here $L$ is fixed
independently of $M$.
\end{proof}

\section{The variance for a fixed prime}\label{sec:moving}

For fixed $p$ the set of levels in $I(y)$ changes discontinuously
with $y$. We compare the variances on $I(y_m)$ and $I(y_m+h)$.

\begin{theorem}\label{samplefall}
Let $\theta$ and $c$ be as in Theorem~\ref{moving}. There is an
$\alpha=\alpha(\theta)>0$ such that, for all sufficiently large $p$,
\begin{equation}\label{empirical}
 \sigma_p^2(y_m)-\sigma_p^2(y_m+h)\asymp\sqrt{mh}
 \quad\left(1\le m\le p^\alpha,\quad
 p^{-4\alpha}\le h\le\frac{cm}{(\log(2m))^{4/3}}\right).
\end{equation}
\end{theorem}

\begin{proof}
We need the uniformity in the indices of Lemma~\ref{pairunif},
since their number can grow with $p$. Take $\epsilon_0=1-\theta$.
We establish a uniform estimate valid
also for $I=(X,X+Y]$ with
$X^{1/5-\eta}\le Y\le X^{1-\epsilon_0}$. There are $\rho,\delta>0$
depending only on $\epsilon_0$, with $4\rho<\delta$, such that
\begin{equation}\label{levelbound}
 \Var_I T_{2,p}=\sigma^2(y)+O_{\epsilon_0}(X^{-\delta})
 \qquad(1/8\le y=p/X\le X^{2\rho}).
\end{equation}
Suppose first that $p\le X^2$ and $y\ge1/8$. At most
$O(\sqrt{1+y})$ indices occur in \eqref{trace2} on $I$.
Since $|p/N-y|\ll yX^{-\epsilon_0}$, each coefficient is
$O(\sqrt{1+y})$ and differs from its value at $y$ by
$O(\sqrt{1+y}\,X^{-\epsilon_0/2})$. Here a missing term has
coefficient zero. Omit the terms which cease to occur anywhere
in $I$ and replace the remaining coefficients by their values
at $y$. The omitted coefficients satisfy the same difference
bound since they vanish somewhere in the interval. Replace
$(p+1)/N$ by $y$ as well.

By \eqref{rough}, applied with $X^2$ in place of $X$ since
$|\Delta_a|\le4pN\ll X^3$, these changes cost
$O((1+y)X^{-\epsilon_0/2}\log^2 X)$ per trace. Omitting the same
indices in \eqref{Tdef} costs $O((1+y)X^{-\epsilon_0/2})$ in
$L^2$, since $\sup_a \E W_a^2<\infty$ by Theorem~\ref{pairformula}.
Both traces have $L^2$ norm $O((1+y)\log^2 X)$ in their respective
measures. The sum of the absolute coefficients is $O(1+y)$.
Thus Lemma~\ref{pairunif} applied to the retained terms gives a
total error in the variance of
\[
 \ll_{\epsilon_0}(1+y)^2\log^4 X
             \big(X^{-\epsilon_0/2}+X^{-\delta_0}\big).
\]
Choose $8\rho<\min(\epsilon_0/2,\delta_0)$, then
$4\rho<\delta<\min(\epsilon_0/2,\delta_0)-4\rho$. This proves
\eqref{levelbound}.

Now put $X=X(y_m+h)$. For $0<h\le y_{m+1}-y_m$ and $m\le X^\rho$
we have
$1/4\le y_m<y_m+h\le m^2$ and $X(y_m)\ge X$. Thus \eqref{levelbound} gives
\begin{equation}\label{twowindows}
 \sigma_p^2(y_m+h)-\sigma_p^2(y_m)
 =\sigma^2(y_m+h)-\sigma^2(y_m)+O_\theta(X^{-\delta}).
\end{equation}
Choose any fixed $0<\alpha<\rho/(1+2\rho)$. For $m\le2p^\alpha$
one has $X\gg p^{1-2\alpha}$ and $m\le X^\rho$ for sufficiently
large $p$. Since $\delta(1-2\alpha)>4\rho(1-2\alpha)>4\alpha$,
we have $X^{-\delta}=o(p^{-4\alpha})$.
For $p^{-4\alpha}\le h\le cm/(\log(2m))^{4/3}$ this is
$o(\sqrt{mh})$ uniformly. Now \eqref{uniformdrop} gives \eqref{empirical}.
\end{proof}

The lower bound on $h$ in \eqref{empirical} makes the errors in
the two averages negligible compared with $\sqrt{mh}$.
At $h=y_{m+1}-y_m$ we may also apply \eqref{twowindows}.
Consequently \eqref{twosigns} holds also with $\sigma_p^2$ in
place of $\sigma^2$, uniformly for sufficiently large $M\le p^\alpha$.
Both assertions compare values at the same prime. Strict decrease
throughout an interval refers to the limiting variance.

\section{Linear combinations of traces of different weights}\label{direction}

Fix a finite set of distinct even weights $k\ge2$. Put
\begin{equation}\label{generaltrace}
 T_{k,p}(N)=\frac{p^{1-k/2}}{N}
       \sum_{f\in\mathcal B_k^\new(N)}\ee(f)a_p(f),\qquad
 \lambda_k=(-1)^{k/2-1}(k-1).
\end{equation}
We take the same levels for all weights. Write $\T_k(y)$ for
the limiting traces of \eqref{Tmodel}. By Theorem~\ref{growth}
their covariances are the limits of the covariances over levels.
For $y=y_m+h$ the term of index $m$ in $\T_k$ is, to first
order, $2\lambda_k\sqrt h\,W_m/\pi$. Thus the coefficient of
$\sqrt h\,W_m$ vanishes on a hyperplane of linear combinations. On that hyperplane the
derivative of the variance has a positive limit.

\begin{theorem}\label{criterion}
For fixed real $t_k$, not all zero, the variance of
$T=\sum_k t_k\T_k$ is eventually strictly increasing if and
only if
\begin{equation}\label{cancel}
 \sum_k t_k\lambda_k=0.
\end{equation}
In this case the variance is continuously differentiable on
$y>0$ and
\begin{equation}\label{drift}
 \frac{\dd}{\dd y}\Var T(y)
 =\frac{c_{\rm sf}}{12}\sum_k (k-1)t_k^2
 +O_\epsilon\left(y^{-1/2+\epsilon}\sum_k t_k^2\right).
\end{equation}
The implied constant depends only on $\epsilon$ and the set of weights.

If \eqref{cancel} fails, then for all sufficiently large $m$ the
variance decreases strictly on an interval to the right of $y_m$.
The longest such interval beginning at $y_m$ and contained in
$[y_m,y_{m+1}]$ has length comparable to \eqref{lengthscale},
with constants which may depend on the coefficients.
\end{theorem}

In weight two the coefficient of $\sqrt h$ is negative for every
$m$. In weight four it is positive for $m=1$ by \eqref{weightedV}
and negative for all sufficiently large $m$. For the sum we have
\[
 \frac{\dd}{\dd y}\Var(3\T_2+\T_4)=c_{\rm sf}
          +O_\epsilon(y^{-1/2+\epsilon}).
\]
Indeed $3R_2(u)+R_4(u)=4(1-u^2)$ in the notation of
Appendix~\ref{sec:weights}. The extra factor $1-u^2$ permits
us to estimate the derivative itself. Differentiating the error
term in the linear asymptotic \eqref{law} would give no such
conclusion.

\begin{proof}[Proof of Theorem~\ref{criterion}]
If \eqref{cancel} holds, the even polynomial $\sum_k t_kR_k(v)$
vanishes at $1$ and hence is divisible by $1-v^2$. Thus at $y_m$
the entering term of \eqref{Tmodel} is $(y-y_m)_+^{3/2}$ times
a smooth function of $y$ times $W_m$. Local finiteness and finite
second moments give continuous differentiability of the variance.
In \eqref{smoothslope} take both arguments equal to
$T/(\sum_k t_k^2)^{1/2}$. Since $m\asymp\sqrt y$, the error
$m^{-1+\epsilon}$ there is $O_\epsilon(y^{-1/2+\epsilon/2})$.
This proves \eqref{drift} and hence eventual strict increase.

Otherwise put $a=\sum_k t_k\lambda_k\ne0$. By \eqref{weightasy}
and \eqref{vasy},
\[
 \sum_{k,k'}t_kt_{k'}V_{k,k';m}=a^2 V_m+O_t(\log^2(2m)).
\]
For this fixed vector the sum is negative with modulus
$\asymp_t\sqrt m$ for large $m$, by \eqref{signsize}.
By \eqref{slope} and \eqref{twochanges}, throughout the open gap,
\begin{equation}\label{transfer}
 \frac{\dd}{\dd h}\Var T(y_m+h)
 =\frac{\sum_{k,k'}t_kt_{k'}V_{k,k';m}}{2\sqrt h}
     +a^2s_m+O_t(1).
\end{equation}
The derivative is negative up to a sufficiently small multiple
of \eqref{lengthscale}. For sufficiently large positive $s_m$
it is positive at $h=C_t m/s_m^2$ with $C_t$ suitably large
and $h\le m/2$. Otherwise the gap gives the upper bound.
Neither constant need be uniform as $a$ tends to zero.
\end{proof}

Write $\Sigma(y)$ for the matrix of covariances of the $\T_k(y)$
and $\Sigma_p(y)$ for that of the $T_{k,p}$ on $I(y)$.
Here $\theta$ is as in Theorem~\ref{moving}. Let $\lambda$ be the
column with entries $\lambda_k$. The matrices $\Sigma(y)$ and
$\Sigma_p(y)$ themselves are positive semidefinite.

\begin{cor}\label{inertia}
For all sufficiently large $m$ and
\begin{equation}\label{matrixrange}
 0<h\le cm/(\log(2m))^{4/3}
\end{equation}
with $c$ as in Theorem~\ref{moving}, each of
\[
 \Sigma'(y_m+h),\qquad \Sigma(y_m+h)-\Sigma(y_m)
\]
has one negative eigenvalue and all its other eigenvalues are
positive. The positive eigenvalues are $\gg1$ and $\gg h$,
respectively. The negative eigenvalues have moduli of orders
$\sqrt{m/h}$ and $\sqrt{mh}$, respectively. In both cases the
negative eigenspace tends to the line spanned by $\lambda$,
uniformly in \eqref{matrixrange} as $m\to\infty$.

The same assertions on eigenvalues and the negative eigenspace
hold for $\Sigma_p(y_m+h)-\Sigma_p(y_m)$ as $m,p\to\infty$,
subject also to $m\le p^\alpha$ and $h\ge p^{-4\alpha}$, for
some sufficiently small $\alpha=\alpha(\theta)>0$.

If the list contains at least two weights, the coefficient of
$\sqrt h$ in $\Sigma(y_m+h)-\Sigma(y_m)$ has rank two for all
sufficiently large $m$. Its negative eigenvalue has modulus
$\asymp\sqrt m$, while its positive eigenvalue is
$O(m^{-1/2}\log^4(2m))$.
\end{cor}
\begin{proof}
On the unit sphere in the hyperplane \eqref{cancel},
\eqref{drift} bounds the quadratic form of $\Sigma'(y)$
below by $c_{\rm sf}/24$ for all sufficiently large $y$.
Integration gives the lower bound $c_{\rm sf}h/24$ for the
difference on this sphere. Since the hyperplane has codimension
one, the minimax principle gives these lower bounds for all but
the least eigenvalue of each matrix. For one weight this
assertion is empty.

By \eqref{weightasy}, \eqref{vasy} and \eqref{slope},
\[
 \Sigma'(y_m+h)=\lambda\lambda^{\mathsf T}(\sigma^2)'(y_m+h)
         +O\left(1+\frac{\log^2(2m)}{\sqrt h}\right)
\]
in operator norm. Divide by $(\sigma^2)'(y_m+h)$, or integrate
first and divide by $\sigma^2(y_m+h)-\sigma^2(y_m)$.
By \eqref{mainfall} and \eqref{uniformdrop} both quotients are
\begin{equation}\label{directionlimit}
 \lambda\lambda^{\mathsf T}
   +O\left(\sqrt{h/m}+m^{-1/2}\log^2(2m)\right).
\end{equation}
The error tends uniformly to zero since
$\sqrt{h/m}\ll(\log(2m))^{-2/3}$. The largest eigenvalue
of each quotient tends to the simple eigenvalue
$\sum_k\lambda_k^2>0$, and its eigenspace tends to $\R\lambda$.
Both divisors are negative, of moduli $\asymp\sqrt{m/h}$ and
$\asymp\sqrt{mh}$, respectively. This accounts for the least
eigenvalue in each case, whether or not weight two occurs.

For the difference at finite $p$ take $\epsilon_0=1-\theta$ in
Proposition~\ref{growing} and choose $0<\alpha<\rho/(1+2\rho)$.
At both endpoints $1/4\le y\le m^2$ and $X=p/y\ge p^{1-2\alpha}$.
Thus $y\le X^{2\rho}$ and the perturbation of the difference
in operator norm is
\[
 O(p^{-\delta(1-2\alpha)})=o(p^{-4\alpha})=o(h)
\]
since $4\rho<\delta$. This preserves both the lower bound
of order $h$ on the hyperplane and the limit in
\eqref{directionlimit}, since $h\ll\sqrt{mh}$.

We return to the limiting matrix. Put $S_{k,m}=\pi\Cov(\T_k(y_m),W_m)$. The coefficient
of $\sqrt h$ has entries
$2(\lambda_k S_{k',m}+\lambda_{k'}S_{k,m})/\pi^2$ by
\eqref{weightedV}. Thus its rank is at most two. For distinct
$k,k'$ the corresponding principal minor is
\[
 -\frac4{\pi^4}\big(\lambda_k S_{k',m}-\lambda_{k'}S_{k,m}\big)^2 .
\]
This is strictly negative for all sufficiently large $m$ by \eqref{freeRow}
and Lemma~\ref{isolatedprime} applied to
$\lambda_k R_{k'}-\lambda_{k'}R_k$, a nonzero polynomial since
the degrees differ. The rank is therefore two, with one eigenvalue
of each sign. By \eqref{weightasy} we have
$\lambda\lambda^{\mathsf T}V_m+O(\log^2(2m))$ for the whole
matrix. Thus the negative eigenvalue has modulus $\asymp\sqrt m$.
The product of the two nonzero eigenvalues is the sum of the
displayed minors over $k<k'$. Each is $O(\log^4(2m))$ by
\eqref{weightedS}, since the leading terms cancel. This gives
the asserted bound for the positive eigenvalue.
\end{proof}

\appendix
\section{The two moments over levels}\label{sec:sieve}

We prove Lemma~\ref{pairunif}. We allow $cX\le p\le X^2$ and
$I\subset[cX,CX]$, with $0<c<C$ fixed. The indices may coincide.
The odd part of the level divides the conductor
of each primitive quadratic character that occurs. This will allow
us to discard exceptional conductors even on short intervals.

\subsection{Periodic weights}
Choose $0<\eta<1/200$ so that $4\eta$ is smaller than the saving
in the exponent $1/5$ in Pandey's theorem \cite[Theorem~1.1]{Pandey}.
Throughout the proof we may take
\begin{equation}\label{auxlength}
 Y=|I|\ge X^{1/5-2\eta}.
\end{equation}
Thus for some absolute $\gamma>0$
\begin{equation}\label{sf}
 \sum_{N\in I\cap\Z}\mu^2(N)=Y/\zeta(2)+O(YX^{-\gamma}).
\end{equation}
Here and below the implied constants may depend on $c,C$.
An interval longer than its left endpoint can first be divided
into a bounded number of equal parts.

\begin{lemma}[Transfer to periodic weights]\label{period}
Let $f$ be a complex function of period $q$ on the integers, with $q\le X^{1/10}$. Under \eqref{auxlength} there is a constant $\gamma_1>0$ independent of $q,f$ for which
\[
 \E_I f(N)=\E f(\mathbf t)+O(\norm f_\infty X^{-\gamma_1}),
 \qquad \mathbf t=(t_\ell)_\ell .
\]
On the right, $f$ is evaluated modulo $q$ by the Chinese remainder theorem. If $p\nmid q$, we may replace $\mathbf t$ by $p\mathbf t$.
\end{lemma}
\begin{proof}
First let $\mathbf n$ be Haar uniform on $\widehat{\Z}=\prod_\ell\Z_\ell$, with no squarefree restriction. For $D=X^{1/50}$ set
\[
 S_D(n)=\left(\sum_{\substack{d\le D\\d^2\mid n}}\mu(d)\right)^2 .
\]
Then $S_D(n)\ge\mu^2(n)$ for positive integers. For a pair $d,e$ put $l=[d,e]$, their least common multiple. The function $f(l^2j)$ has period dividing $q$, so completion of periods in $j$ gives
\[
 \frac1Y\sum_{N\in I\cap\Z}S_D(N)f(N)
  =\sum_{d,e\le D}\frac{\mu(d)\mu(e)}{[d,e]^2}
      \E f([d,e]^2\mathbf n)
   +O\left(\frac{qD^2}{Y}\norm f_\infty\right).
\]
Here $qD^2/Y\le X^{-3/50+2\eta}$. Extending the sums over $d,e$ costs at most
$\norm f_\infty\sum_{l>D}\tau(l)^2/l^2\ll \norm f_\infty D^{-1/2}$,
where $\tau$ is the divisor function. The infinite sum equals
$\zeta(2)^{-1}\E f(\mathbf t)$. To see this, expand the square with all divisors supported on a finite set of primes. It is the indicator that none of their squares divides $\mathbf n$. Absolute convergence permits passage to the limit.

Taking $f=1$ and subtracting \eqref{sf} bounds the mean of $S_D-\mu^2$ by
$O(D^2/Y+D^{-1/2}+X^{-\gamma})$. Positivity gives the same bound times $\norm f_\infty$ for the cost of replacing $S_D$ by $\mu^2$ in the weighted sum. Omitting $p\mid N$ costs $O(\norm f_\infty/Y)$ since $p\ge cX$. The result follows by division by $|\mathcal S_p(I)|/Y$. The last assertion follows from invariance under local units.
\end{proof}

\subsection{The odd part of the class number formula}
For a negative discriminant $\Delta=d_0 f^2$, with $d_0$ fundamental, let $\chi_b(n)=(b/n)$ be the Kronecker character of discriminant $b$. The Dirichlet class number formula, applied to each content of a form, gives
\begin{equation}\label{class}
 \Hh(\Delta)=\sum_{e\mid f}\frac1e L(1,\chi_{\Delta/e^2}).
\end{equation}
Indeed the primitive class number of discriminant $b<0$ is counted with weight $2/|\mathcal O_b^\times|$, where $\mathcal O_b$ denotes the quadratic order. Its weighted value is $\sqrt{|b|}L(1,\chi_b)/\pi$. This includes the extra units at $-3$ and $-4$. In particular, for $|\Delta|\ll X^2$,
\begin{equation}\label{rough}
  X^{-1}\ll\Hh(\Delta)\ll(\log X)^2.
\end{equation}
The lower bound uses the principal class and the upper bound follows by summing a nonprincipal character over periods.

At an odd prime introduce the power series
\begin{equation}\label{G}
 G_\ell(b,x)=\sum_{\substack{j\ge0\\\ell^{2j}\mid b}}
             \frac{x^j}{1-(\frac{b/\ell^{2j}}{\ell})x}.
\end{equation}
It is defined for every $b\in\Z_\ell$, including $G_\ell(0,x)=(1-x)^{-1}$. If $b=\Delta$ and $v=v_\ell(f)$, direct summation gives
\begin{equation}\label{Gfactor}
 G_\ell(\Delta,x)=
 \frac{1+(1-\chi_{d_0}(\ell))\sum_{j=1}^{v}x^j}
      {1-\chi_{d_0}(\ell)x}.
\end{equation}
The same description applies locally for any $b\ne0$, with $v=\lfloor v_\ell(b)/2\rfloor$ and the symbol of $b/\ell^{2v}$ in place of $\chi_{d_0}(\ell)$. At $x=1/\ell$ this gives \eqref{F}. At $2$, division by $4^j$ is admissible exactly for $0\le j\le v_2(f)$ in \eqref{class}. Consequently, for
\[
 \mathcal L_\Delta(s)= L(s,\chi_{d_0})(1-\chi_{d_0}(2)2^{-s})
 \prod_{\substack{\ell\mid f\\\ell>2}}
 \left(1+(1-\chi_{d_0}(\ell))\sum_{j=1}^{v_\ell(f)}\ell^{-js}\right)
\]
we have
\begin{equation}\label{Lodd}
 \mathcal L_\Delta(s)=\prod_{\ell>2} G_\ell(\Delta,\ell^{-s})
 \quad(\Re s>1),\qquad
 \Hh(\Delta)= F_2(\Delta)\mathcal L_\Delta(1).
\end{equation}
For the last identity, insert
$L(1,\chi_{\Delta/e^2})=L(1,\chi_{d_0})\prod_{\ell\mid f/e}(1-\chi_{d_0}(\ell)/\ell)$ into \eqref{class}. In particular \eqref{Lodd} does not require absolute convergence of an arithmetic Euler product at $1$.

For $\ell>2$ the coefficient of $x^j$ in \eqref{G} has at
most one nonzero contribution. The summand with index $j$
requires $\ell^{2j}\mid b$, and one with $i<j$ requires
$v_\ell(b)=2i$. Thus the coefficient has modulus at most one. The coefficient depends only on
$b\bmod\ell^{2j}$. In particular the linear coefficient is
\begin{equation}\label{linear}
 b_{\ell,1}(b)=\leg b\ell+\ind_{\ell^2\mid b},\qquad
 \E b_{\ell,1}(P_a(t_\ell))=-\frac{\ind_{\ell\nmid a}}{\ell+1}.
\end{equation}
If $\ell\mid a$ the character sum is linear and the only root
modulo $\ell^2$ is excluded. Otherwise the complete character
sum modulo $\ell$ is $-1$ and there are two simple roots.
Removing $0\bmod\ell^2$ leaves the two contributions
$-\ell/(\ell^2-1)$ and $1/(\ell^2-1)$.

Since $\log Y_{a,\ell}=b_{\ell,1}(P_a(t_\ell))/\ell+O(\ell^{-2})$,
we have $\log Y_{a,\ell}\ll\ell^{-1}$ and
$\E\log Y_{a,\ell}\ll\ell^{-2}$ uniformly in $a$. At $2$ we have
$2/3\le Y_{a,2}\le4$ by \eqref{F}. Independence and the summability
of the variances give almost sure convergence of the logarithms
summed over primes. For any fixed finite set of indices and fixed
complex powers, the expectation of the local product of powers is
$1+O(\ell^{-2})$. Using twice the real parts of the powers gives
bounded second moments of the partial products. Thus the products
are uniformly integrable and their limiting expectations factor.

\subsection{Exceptional conductors}
For each $a$ with $\Delta_a<0$ throughout $I$ write
$\Delta_a(N)=d_a f_a^2$, with $d_a$ fundamental.
Here $|\Delta_a|\le X^4$ for large $X$.
An odd prime dividing $N$ divides $\Delta_a$ exactly once, since
$p\nmid N$ and $N$ is squarefree. Consequently
\begin{equation}\label{multiplicity}
 \#\{N\in\mathcal S_p(I):d_a=D\}\le 2\tau(|D|)\ll X^{o(1)}
 \qquad (0<|D|\le X^4).
\end{equation}
Also \eqref{rough} holds with $X^{-2}$ in the lower bound.

\begin{lemma}\label{strip}
For $0<\epsilon<1$ there is a $\lambda=\lambda(\epsilon)>0$,
less than $1/20$, with the following property. For each such $a$,
apart from $O(YX^{-1/10})$ levels depending on $a$,
$\mathcal L_{\Delta_a}(s)$ has a holomorphic logarithm on
\[
 1-\lambda\le\Re s\le 2,\qquad |\Im s|\le(\log X)^3 .
\]
The branch continued from the Euler product is
$O_\epsilon((\log X)^{\epsilon/2})$, uniformly in $a$.
\end{lemma}
\begin{proof}
By Gallagher \cite[(4)]{Gal} with $T=X^5$ and $\alpha=1-3\xi$,
only $X^{O(\xi)}$ primitive characters of conductor $\le X^5$
have a zero in $\Re s\ge1-2\xi$, $|\Im s|\le X^5$.
Fix $\xi>0$ so small that this is $O(X^{1/20})$.
A primitive quadratic character determines $d_a$, so by
\eqref{multiplicity} and \eqref{auxlength} we lose at most
$X^{1/20+o(1)}=O(YX^{-1/10})$ levels.

For the other characters consider $\log L(s,\chi_{d_a})$ in the
disk of radius $2\xi$ about $1+\lambda+it$, $|t|\le(\log X)^3$,
where $0<2\lambda<\xi$. Its real part is $O(\log X)$ from above
by partial summation over periods, and the logarithm is
$O_\lambda(1)$ on the disk of radius $\lambda/2$. By
Borel--Carath\'eodory it is $O_\lambda(\log X)$ on the disk of
radius $\xi$. Three circles at radius $2\lambda$ give
\[
 \ll_\lambda(\log X)^{\log 4/\log(2\xi/\lambda)} .
\]
Take $\lambda<\epsilon/4$ small enough that the exponent is below
$\epsilon/3$. Absolute convergence covers $\Re s\ge1+\lambda$.

For $|x|\le2/5$ the coefficient bound gives
$|G_\ell(b,x)-1|\le |x|/(1-|x|)\le2/3$. Thus the logarithm
vanishing at the origin is holomorphic and $O(|x|)$ on this disk.
The odd corrections to $\log L$ therefore cost
$\ll\sum_{\ell\mid f_a}\ell^{-1+\lambda}\ll_\lambda(\log X)^\lambda$
by splitting at $\log X$. The factor removing $2$ costs $O(1)$.
\end{proof}

\subsection{Averaging the coefficients}
\begin{proof}[Proof of Lemma~\ref{pairunif}]
Consider the product
$D_N(s)=\mathcal L_{\Delta_a}(s)\mathcal L_{\Delta_b}(s)$,
omitting the second factor for the first moment. Its coefficients
$c_n$ vanish for even $n$. For odd $n$,
$|c_n|\le\tau(n)$ and $c_n$ has period dividing $n^2$ in $N$,
by \eqref{G}. Let $m_n$ be the expectation of the same coefficient
with $\Delta_a,\Delta_b$ replaced locally by $P_a(t_\ell),P_b(t_\ell)$.
These expectations are multiplicative. By \eqref{linear},
$|m_\ell|\le2/(\ell+1)$, so
\[
 \sum_{n\ge1}|m_n|n^{-3/4}
 \le\prod_{\ell>2}\left(1+O(\ell^{-7/4}+\ell^{-3/2})\right)\ll1.
\]
The saving at the primes comes from averaging the linear
coefficient before taking its absolute value.

Take $Z=X^{1/100}$. Outside the union of the exceptional sets in
Lemma~\ref{strip} with $\epsilon=1/2$, Mellin inversion gives
\begin{equation}\label{smooth}
 D_N(1)=\sum_{\substack{n\le Z^2\\2\nmid n}}
           \frac{c_n}{n}e^{-n/Z}+O(Z^{-\lambda}X^{o(1)}).
\end{equation}
Move the line of integration of $\Gamma(w)Z^w D_N(1+w)$ from
$\Re w=1$ to $-\lambda$ at height $(\log X)^3$. The pole at
zero gives $D_N(1)$, the lemma bounds $D_N$ by $X^{o(1)}$, and
Stirling's formula bounds the horizontal integrals and the tails.
The terms beyond $Z^2$ are exponentially small since
$|c_n|\le\tau(n)$.

In each factor $F_2$ of \eqref{Lodd} keep $j\le
J=\lfloor\log Z/\log 2\rfloor$ in \eqref{F}. This changes the
bounded product of these factors by $O(Z^{-1})$. Multiply \eqref{smooth}
by this truncated product. We may restore the exceptional levels
at cost $O(X^{-1/10+o(1)})$ in the mean by \eqref{rough} and
$\sum_{n\le Z^2}\tau(n)/n\ll\log^2 X$.
Each term of the finite sum now has period dividing
$2^{2J+3}n^2\le8Z^6\le X^{1/10}$. At these primes $p$ is a unit.
By Lemma~\ref{period} substitute $N=pt_\ell$ simultaneously
in both arguments. The unit square $p^2$ in \eqref{def:Da} leaves
the local coefficients unchanged. Independence gives $m_n$ times
the expected truncated product at $2$, with total error
$O(X^{-\gamma_1}\log^2 X)$ after summation.

Restoring the factors at $2$ costs $O(Z^{-1})$ in the model.
Removing the cutoff and the smoothing costs $O(Z^{-1/4})$ by
the absolute bound above and $1-e^{-u}\le u^{1/4}$ for $u\ge0$.
For each odd prime $\ell$, absolute convergence of the two
series \eqref{G} at $1/\ell$ gives
$\sum_{j\ge0}m_{\ell^j}\ell^{-j}=\E(Y_{a,\ell}Y_{b,\ell})$.
The bound for $\sum_n |m_n|n^{-3/4}$ permits multiplication over
$\ell$. Adjoining the factor at $2$ gives $\E(W_aW_b)$ by uniform
integrability. The same argument with one factor gives $\E W_a$.
All estimates are uniform, including the case $a=b$.
\end{proof}

\section{The traces in different weights}\label{sec:weights}

We use the normalization \eqref{generaltrace}. The integral of a
product of two Bessel functions will give the rate of growth in
each weight. To compare derivatives near $y_m$ we must
first separate the terms coming from the ends of the semicircle.

\subsection{The trace formula}
Write $\mathscr U_j$ for the Chebyshev polynomial of the second kind,
so that $\sum_{j\ge0}\mathscr U_j(t)z^j=(1-2tz+z^2)^{-1}$.
It is convenient to put
\[
 R_k(t)=(-1)^{k/2-1}\mathscr U_{k-2}(t),\qquad
 \lambda_k=R_k(1)=(-1)^{k/2-1}(k-1).
\]
Then $R_k(0)=1$. For $y>0$ define
\begin{align}
 b_{k,0}(y)&=\frac{\sqrt y}{\pi},\nonumber\\
 b_{k,a}(y)&=\frac{1}{\pi}\sqrt{(4y-a^2)_+}
           R_k\left(\frac{a}{2\sqrt y}\right)
           \qquad(a\ge1),\label{coefftrace}\\
 \T_k(y)&=\sum_{0\le a<2\sqrt y} b_{k,a}(y)W_a-\ind_{k=2}y.\label{Tmodel}
\end{align}
Here $x_+=\max(x,0)$.

\begin{lemma}\label{exact}
For squarefree $N>1$, $p\nmid N$,
\begin{equation}\label{Texact}
 T_{k,p}(N)=\sum_{0\le a<2\sqrt{p/N}} b_{k,a}(p/N)U_a(N)
      -\ind_{k=2}\frac{p+1}{N}.
\end{equation}
\end{lemma}
\begin{proof}
In Skoruppa and Zagier \cite[\S2, (5), (7)]{SZ} take
$n_1=N$, $n_2=1$, $l=p$ and replace their $k$ by $1+k/2$.
See also \cite[Lemma~3.1]{NRWX}. We check the normalization.
With the determinant factor in the slash operator, $W_N^{\rm Fr}$
has eigenvalue $(-1)^{k/2}\ee(f)$ on $f$. For a newform of level
$M\mid N$, $M<N$, it interchanges the normalized oldforms indexed
by $d$ and $N/(Md)$. The indices are distinct since $N/M$ is
squarefree. As $p\nmid N$, $T_p$ acts by a scalar on their span.
Thus $T_pW_N^{\rm Fr}$ has trace zero on the oldspace.

For $k=2$ use \cite[(2.1)]{Martin}, where $W=-W_N^{\rm Fr}$.
For $k>2$ apply
\cite[Theorem~4]{Popa} with
$\ell=N$, $\ell'=1$ and $n=p$. The elliptic trace parameter is $sN$ with $s^2N<4p$ (equality would force $p\mid s$ and $p\mid4$). No odd prime dividing $N$ can occur in the content since it divides $4pN-s^2N^2$ exactly once. If $N=2M$ with $M$ odd, division by $4$ gives $2pM-s^2M^2\equiv1,2\bmod4$, inadmissible for the positive argument of $H$. The hyperbolic condition $uv=pN$, $N\mid u+v$ is impossible, since each prime of $N$ would divide both $u$ and $v$. Combining the two cases gives
\begin{align*}
 p^{1-k/2}\Tr(T_pW_N^{\rm Fr})
  &=-\frac12\sum_{s^2N<4p}\mathscr U_{k-2}\left(\frac{s\sqrt N}{2\sqrt p}\right)
              H(4pN-s^2N^2)+\ind_{k=2}(p+1).
\end{align*}
In fact the degree $k-2$ polynomial in the trace formula is the coefficient of $t^{k-2}$ in $(1-sNt+pNt^2)^{-1}$, with the normalization $(pN)^{1-k/2}$. Multiply by $(-1)^{k/2}/N$, pair $s$ with $-s$, and use $\mathscr U_{k-2}(0)=(-1)^{k/2-1}$. This gives \eqref{Texact}, including the subtraction of $(p+1)/N$
when $k=2$.
\end{proof}

For fixed $y>0$ apply Lemma~\ref{pairunif} to the two trace sums
in \eqref{Texact} for $k,k'$, with coefficients given by \eqref{coefftrace}.
As in \eqref{limitvariance}, this gives
\[
 \lim_{p\to\infty}\Cov_{I(y)}(T_{k,p},T_{k',p})
       =\Cov(\T_k(y),\T_{k'}(y)).
\]
We record the uniform version. Let $I=(X,X+Y]$ with
$X^{1/5-\eta}\le Y\le X^{1-\epsilon_0}$, where $\epsilon_0>0$
is fixed.

\begin{prop}\label{growing}
There exist $\rho,\delta>0$, depending only on $\epsilon_0$, with
$4\rho<\delta$, for which the following holds. Suppose
$1/8\le y=p/X\le X^{2\rho}$. For any fixed even $k,k'\ge2$ we have
\begin{align}
 \E_I T_{k,p}&=\E\T_k(y)+O_{k,\epsilon_0}(X^{-\delta}),\nonumber\\
 \Cov_I(T_{k,p},T_{k',p})
  &=\Cov(\T_k(y),\T_{k'}(y))+O_{k,k',\epsilon_0}(X^{-\delta}).
 \label{growcov}
\end{align}
\end{prop}

\begin{proof}
In the proof of \eqref{levelbound} replace the coefficients of the
semicircle by $b_{k,a}$ and $b_{k',a}$. For $y'=p/N$ and $a<2\sqrt y$,
the arguments $a/(2\sqrt y)$ and $a/(2\sqrt{y'})$ stay bounded
and differ by $O(X^{-\epsilon_0})$. Thus
\[
 |b_{k,a}(y)|\ll_k\sqrt{1+y},\qquad
 |b_{k,a}(y')-b_{k,a}(y)|\ll_k\sqrt{1+y}\,X^{-\epsilon_0/2}.
\]
An index not present throughout $I$ has a coefficient of the latter
order wherever present. Discarding these indices and replacing
the other coefficients by constants costs
$O_k((1+y)X^{-\epsilon_0/2}\log^2 X)$ in each trace in $L^2$.
For the retained sums Lemma~\ref{pairunif} gives errors
$O_k((1+y)X^{-\delta_0})$ for the means and
$O_{k,k'}((1+y)^2X^{-\delta_0})$ for the mixed moment. Thus the
error in the covariance has the same bound as in the proof of
\eqref{levelbound}, with constants depending also on $k,k'$.
The same choice of $\rho,\delta$ proves \eqref{growcov}.
\end{proof}

\subsection{The Fourier transform of the semicircle and the square-root term}
For each even $k\ge2$ put $w_k(t)=(1-t^2)_+^{1/2}R_k(t)$.
With the Fourier kernel $e(-ut)$ its transform is real and even,
and
\begin{equation}\label{weighttransform}
 \widehat w_k(u)=\frac{k-1}{2u}J_{k-1}(2\pi u)\qquad(u>0).
\end{equation}
Here $J_{k-1}$ denotes the Bessel function. To see this, substitute
$t=\cos\vartheta$ in the integral. The factor multiplying the
exponential is
$(-1)^{k/2-1}\sin\vartheta\sin((k-1)\vartheta)$.
Writing this as a difference of cosines and using
$J_{n-1}(z)+J_{n+1}(z)=2nJ_n(z)/z$ gives \eqref{weighttransform}
\cite[\S\S10.6, 10.9]{DLMF}. In particular
\begin{equation}\label{wdecay}
 |\widehat w_k(u)|+|\widehat w'_k(u)|\ll_k(1+|u|)^{-3/2}.
\end{equation}
Use the integral for $|u|\le1$, and the recurrence for the
derivative and the large argument expansion for $|u|\ge1$
\cite[\S\S10.6, 10.17]{DLMF}.

Extend $K$ evenly in both indices. By \eqref{Tmodel} and Poisson
summation, for every $b\ge0$,
\begin{align}
 \pi\Cov(\T_k(y_m),W_b)
 &=\frac12\sum_{|a|<m}\sqrt{m^2-a^2}\,R_k(a/m)K(a,b)
       \label{freeRow}\\
 &=m^2\sum_{d\ge2}\sum_{\substack{n\ge1\\(n,d)=1}}
          \widehat K_b(n/d)\widehat w_k(mn/d)\ll_k\sqrt m .
       \label{poissonvar}
\end{align}
Indeed the twisted periodizations are continuous with absolutely
summable Fourier coefficients by \eqref{wdecay}. Integer translates
of the frequencies give the indicated numerators after pairing
opposite signs. The constant Fourier coefficient vanishes, and
\eqref{kdecay}--\eqref{Aavg} give
$\sum_d A(d)d^{-3/2}<\infty$, proving absolute convergence and
the bound uniformly in $b$.

Put $S_{k,m}=\pi\Cov(\T_k(y_m),W_m)$, so that $S_{2,m}=S_m$.
Define on $\widehat{\Z}$
\begin{equation}\label{profile}
 \mathcal V(b)=\frac{2}{\pi^3}
 \sum_{d\ge2} d^{3/2}
 \sum_{\substack{n\ge1\\(n,d)=1}}
 \frac{\widehat K_b(n/d)}{n^{3/2}}\,
 \Re\big(e(-3/8)e(nb/d)\big).
\end{equation}
Lemma~\ref{fourierrow} gives absolute uniform convergence, with
tails $O(D^{-1/2}\log^2(2D))$ for $d>D$ and $O(N^{-1/2})$
for $n>N$. Thus $\mathcal V$ is continuous. For $u>0$ we have
\[
 m^2\widehat w_k(mu)=\frac{\sqrt m}{2\pi u^{3/2}}
 \left\{\lambda_k\cos(2\pi mu-3\pi/4)
          +O_k\big(\min(1,(mu)^{-1})\big)\right\}.
\]
For $mu<1$ use the boundedness of $\widehat w_k$.
Otherwise the phase for $J_{k-1}$ differs from that for $J_1$ by
$-(k/2-1)\pi$. By \eqref{kdecay} and partial summation in
\eqref{Aavg} the total error in \eqref{poissonvar} is
\begin{equation}\label{besselerr}
 \ll_k\sqrt m\left(
 m^{-1}\sum_{d\le m} A(d)d^{-1/2}
 +\sum_{d>m}A(d)d^{-3/2}\right)\ll_k\log^2(2m).
\end{equation}
It follows that
\begin{equation}\label{weightedS}
 \frac4{\pi^2}S_{k,m}
 =\lambda_k\sqrt m\,\mathcal V(m)+O_k(\log^2(2m)).
\end{equation}
In particular, at $k=2$,
\begin{equation}\label{vasy}
 V_m=\sqrt m\,\mathcal V(m)+O(\log^2(2m)).
\end{equation}
By \eqref{strict} we also have
\begin{equation}\label{profsign}
 \mathcal V(b)\le -\frac1{250\pi^2}\qquad(b\in\widehat{\Z}).
\end{equation}
Indeed choose integers $m\to\infty$ agreeing with $b$ modulo
successive factorials and use continuity. The inequality is
non-strict after passage to the limit.

\subsection{The linear main term}\label{sec:linear}
The main term comes from the two diagonals $r=\pm s$.

\begin{theorem}[The linear main term]\label{growth}
Let $k,k'\ge2$ be fixed even weights and $\theta$ as in
Theorem~\ref{moving}. For each $y>0$ the covariance
$\Cov_{I(y)}(T_{k,p},T_{k',p})$ has a limit as $p\to\infty$,
given by $\Cov(\T_k(y),\T_{k'}(y))$ in the notation of
\eqref{Tmodel}. As $y\to\infty$,
\begin{equation}\label{law}
 \Cov(\T_k(y),\T_{k'}(y))
 =\ind_{k=k'}\,\frac{(k-1)c_{\rm sf}}{12}\,y
       +O_{k,k'}(y^{2/3}).
\end{equation}
The same asymptotic holds for the covariance over levels when
$y=p/X\to\infty$ and $y\le X^{2\rho}$ for some
$\rho=\rho(\theta)>0$.
\end{theorem}

Thus $\sigma^2(y)\sim c_{\rm sf}y/12$. In weight $k$ the constant
is the limiting mean of $\dim S_k^\new(\Gamma_0(N))/N$ over
squarefree levels, by \eqref{meanlevel}. For distinct weights
the correlation is $O_{k,k'}(y^{-1/3})$. For any fixed set of at least two
distinct even weights the matrix of coefficients of $\sqrt h$ at $y_m$ has rank two for
all large $m$ (Corollary~\ref{inertia}). Divided by $V_m$, it tends to
the rank-one matrix $\lambda\lambda^{\mathsf T}$ by \eqref{signsize}
and \eqref{weightasy}.

The proof of \eqref{law} does not use the sign of $V_m$.

\begin{proof}[Proof of \eqref{law}]
Put $x=2\sqrt y$. Up to a constant, \eqref{Tmodel} is
$(2\pi)^{-1}\sum_{a\in\Z}xw_k(a/x)W_{|a|}$, with the correct
weight at $a=0$ since $R_k(0)=1$. By Lemma~\ref{pairhat} and
Poisson summation in both variables,
\begin{equation}\label{double}
 \Cov(\T_k(y),\T_{k'}(y))
 =\frac{x^4}{4\pi^2}\sum_{d\ge1}
 \sum_{\substack{rs\ne0\\(r,s,d)=1}}
 \widehat K(r/d,s/d)\widehat w_k(xr/d)\widehat w_{k'}(xs/d).
\end{equation}
Integer translates give each pair $r,s$ once. Terms with
$d\mid r$ or $d\mid s$ vanish. For fixed $x>0$, \eqref{wdecay}
gives absolute summability over the translates, uniformly in
the original frequencies, justifying the rearrangement.

First suppose $r^2\ne s^2$. Using \eqref{off} with $\epsilon=1/8$,
bound the transforms by $O_k(|xr/d|^{-5/4})$ and
$O_{k'}(|xs/d|^{-3/2})$ respectively. By \eqref{gcd} their total contribution
in \eqref{double} is
\[
 \ll_{k,k'}x^{5/4}\sum_{\substack{r,s\ge1\\r\ne s}}
          \frac{1}{r^{5/4}s^{3/2}}
          \sum_{d\ge1}\frac{(d,B)}{d^{9/8}}
 \ll_{k,k'}x^{5/4}.
\]
Here $r=\pm s$ refers to equality up to sign of the integers after
Poisson summation. Congruence up to sign modulo $d$ is allowed in
this estimate.

On the two diagonals the subtracted term of \eqref{diag} contributes
$O_{k,k'}(x\sum_{d,r\ge1}(dr)^{-3})=O_{k,k'}(x)$ by \eqref{wdecay}.
Put $F(v)=v^3\widehat w_k(v)\widehat w_{k'}(v)$ for $v>0$.
Then $F,F'$ are bounded and $F(v)\ll_{k,k'}v^3$ at zero.
The four choices of signs give for the remaining term
\begin{equation}\label{sumdiag}
 \frac{x}{\pi^2}\sum_{r\ge1}\frac1{r^3}
        \sum_{\substack{d\ge1\\(d,r)=1}} f(d) F(xr/d).
\end{equation}
For every $T>0$ we claim that
\begin{equation}\label{elementarysum}
 \sum_{n\ge1}F(T/n)
 =T\int_0^\infty F(v)\frac{\dd v}{v^2}+O_{k,k'}(T^{1/3}).
\end{equation}
For $T<1$ the sum is $O_{k,k'}(T^3)$ and the main term is
$O_{k,k'}(T)$. For $T\ge1$ compare the sum with the integral of
$F(T/t)$ over $t>0$, splitting at $H=\lfloor T^{5/9}\rfloor$.
By the same recurrences as in \eqref{wdecay}, $\widehat w_k''(v)
\ll_k (1+|v|)^{-3/2}$, so $F''$ is bounded as well.
On $t>H$ Euler summation with the second derivative remainder
gives an error
\[
 \ll_{k,k'} 1+T/H^2+
 \int_H^\infty(T/t^3+T^2/t^4)\,\dd t
 \ll_{k,k'}T^{1/3}.
\]
Indeed the second derivative of $F(T/t)$ is
$2Tt^{-3}F'(T/t)+T^2t^{-4}F''(T/t)$.
For $0<t\le H$ use the expansion preceding \eqref{besselerr},
which gives
\[
 F(T/t)=\frac{\lambda_k\lambda_{k'}}{8\pi^2}
          \{1+\cos(4\pi T/t-3\pi/2)\}+O_{k,k'}(t/T).
\]
The constant cancels between sum and integral. The errors together
give $O_{k,k'}(H^2/T)$, and an integration by parts gives
$\int_0^H e(2T/t)\,\dd t\ll H^2/T$.
We bound the first $T^{1/3}$ terms of the exponential sum trivially.
On each remaining dyadic interval $D<n\le\min(2D,H)$ the second
derivative of $2T/t$ has order $T/D^3$. Thus van der Corput's
estimate \cite[Theorem~2.2]{GK} gives
\[
 \left|\sum_{D<n\le\min(2D,H)} e(2T/n)\right|
       \ll (T/D)^{1/2}+D^{3/2}T^{-1/2}.
\]
Summing the two geometric progressions gives
$O(T^{1/3}+H^{3/2}T^{-1/2})=O(T^{1/3})$. This proves \eqref{elementarysum}.

Write $d=ln$ after expanding $\ind_{(d,r)=1}f(d)$ as in
\eqref{grsum}. Apply \eqref{elementarysum} with $T=xr/l$ and
use \eqref{grsum} with $\beta=1$ and $\beta=1/3$.
The interchange is absolute since $\sum_{n\ge1}|F(T/n)|\ll_{k,k'} T$
by splitting at $n=T$. The inner sum in \eqref{sumdiag} is
\[
 xr\left(\sum_{l\ge1}\frac{g_r(l)}l\right)
       \int_0^\infty v\widehat w_k(v)\widehat w_{k'}(v)\,\dd v
       +O_{k,k'}((xr)^{1/3}\tau(r)).
\]
The error in \eqref{sumdiag} is therefore
$O_{k,k'}(x^{4/3}\sum_{r\ge1}\tau(r)r^{-8/3})=O_{k,k'}(x^{4/3})$.

For the arithmetic factor write $z=q^{-1}$ in each Euler factor.
Since $\sum_{j\ge1}f(q^j)z^j=z(1-z^2)^{-2}$ by \eqref{fdiag},
\begin{align*}
 \sum_{r\ge1}\frac1{r^2}\sum_{l\ge1}\frac{g_r(l)}{l}
 &=\prod_q\left\{(1-z)
       \left(1+\sum_{j\ge1}f(q^j)z^j+\sum_{j\ge1}z^{2j}\right)\right\}\\
 &=\prod_q\frac{1-z^2/(1+z)}{1-z^2}
 =\zeta(2)c_{\rm sf}.
\end{align*}
The two series in each factor correspond to the mutually exclusive
conditions $q\mid d$ and $q\mid r$. The integral is given by
\eqref{weighttransform} and Bessel orthogonality
\cite[Eq.~10.22.55, $\nu=0$]{DLMF},
\[
 \int_0^\infty v\widehat w_k(v)\widehat w_{k'}(v)\,\dd v
 =\frac{(k-1)(k'-1)}4
        \int_0^\infty J_{k-1}(u)J_{k'-1}(u)\frac{\dd u}{u}
 =\ind_{k=k'}\frac{k-1}{8}.
\]
The main term in \eqref{sumdiag} is therefore
$\ind_{k=k'}(x^2/\pi^2)\zeta(2)c_{\rm sf}(k-1)/8$.
Since $x^2=4y$ and $x^{5/4}+x^{4/3}\ll y^{2/3}$ for $y\ge1$,
this gives \eqref{law}.
\end{proof}

\begin{proof}[Completion of the proof of Theorem~\ref{growth}]
Take $\epsilon_0=1-\theta$ in Proposition~\ref{growing}.
The error in \eqref{growcov} is absorbed by the one in \eqref{law}
as $y\to\infty$. This also proves the assertion throughout the
range of lengths $Y$ in the proposition.
\end{proof}

\subsection{Counting newforms}
For the comparison in \eqref{bridge} we need
\begin{equation}\label{meanlevel}
 \E_I\frac{|\mathcal B_k^\new(N)|}N
  =\frac{(k-1)c_{\rm sf}}{12}+O_k(X^{-\delta_1})
\end{equation}
for some $\delta_1>0$. Take $I=(X,X+Y]$ with $Y$ as in
Proposition~\ref{growing} and $cX\le p\le X^2$ for any fixed
$0<c<1$, allowing the implied constant to depend on $c$.
This covers $I(y)$ for every fixed $y>0$ on taking $c<\min(1,y)$
and $C=2$ in Lemma~\ref{period}.

On squarefree levels
$|\mathcal B_k^\new(N)|=(k-1)\varphi(N)/12+O_k(2^{\omega(N)})$
by G.~Martin \cite[Theorem~1]{GM}. In
$\varphi(N)/N=\sum_{d\mid N}\mu(d)/d$ the terms with
$d>X^{1/10}$ cost at most $\tau(N)X^{-1/10}$.
For squarefree $d\le X^{1/10}$ the mean of $\ind_{d\mid N}$
is $\prod_{q\mid d}(q+1)^{-1}+O(X^{-\gamma_1})$
by Lemma~\ref{period}. Thus the mean of $\varphi(N)/N$ is
$c_{\rm sf}+O(X^{-\gamma_1}\log X+X^{-1/10+o(1)})$, as required.

Divide both sums in \eqref{bridge} by $X|\mathcal S_p(I)|$.
Since $N/X=1+O(X^{-\epsilon_0})$, the denominator tends to
$c_{\rm sf}/12$ and the numerator differs from $\E_I T_{2,p}$
by $o(1)$ for fixed $y$, by the bounded second moment.
This proves \eqref{bridge}. Including the $O_y(1)$ squarefree levels
with $p\mid N$ costs $O_y(1/Y)$ in either normalized sum, since
$|a_p(f)|=1$ there \cite[p.~14]{NRWX}. If $p/y$ is integral for infinitely many
primes, then $1/y\in\Z$ and hence $p\mid X$. Thus including the left
endpoint also costs $O_y(1/Y)$ for all sufficiently large $p$.

\subsection{Comparison of the derivatives}\label{regsec}

For a pair of weights put
\begin{align}
 V_{k,k';m}
  &=\frac{2}{\pi^2}(\lambda_k S_{k',m}+\lambda_{k'} S_{k,m})
       \label{weightedV}\\
  &=\lambda_k\lambda_{k'}\sqrt m\,\mathcal V(m)
                     +O_{k,k'}(\log^2(2m)).\label{weightasy}
\end{align}
The first expression is the coefficient of $\sqrt h$ in the
covariance at $y_m$, by \eqref{coefftrace} and \eqref{freeRow}.
The second follows from \eqref{weightedS}. In particular
$V_{2,2;m}=V_m$. By \eqref{profsign} the sign for all large $m$
is $(-1)^{1+(k-k')/2}$ and the modulus is of order $\sqrt m$.
The restriction to large $m$ is necessary. For $m=1$,
$V_{k,k;1}=2\lambda_k K(0,1)/\pi^2$ is positive for $4\mid k$.

To obtain a remainder uniform down to $h=0$ we must subtract
the singular term with its exact coefficient \eqref{weightedV}.
The error in \eqref{weightasy} would be divided by $\sqrt h$.

\begin{theorem}\label{weightlaw}
Let $y=y_m+h$, $0<h<y_{m+1}-y_m$. For any fixed even weights
$k,k'\ge2$ and any $\epsilon>0$,
\begin{align}
 \frac{\dd}{\dd y}\Cov(\T_k(y),\T_{k'}(y))
     -\frac{V_{k,k';m}}{2\sqrt h}
 &=\lambda_k\lambda_{k'}\left((\sigma^2)'(y)
                -\frac{V_m}{2\sqrt h}\right)\nonumber\\
 &\quad+\frac{c_{\rm sf}}{12}
       \big((k-1)\ind_{k=k'}-\lambda_k\lambda_{k'}\big)
       +O_{k,k',\epsilon}(m^{-1/2+\epsilon}). \label{slope}
\end{align}
If $T=\sum_k t_k\T_k$ and $U=\sum_k u_k\T_k$ both satisfy
\eqref{cancel}, then, including both endpoints,
\begin{equation}\label{smoothslope}
 \frac{\dd}{\dd y}\Cov(T(y),U(y))
  =\frac{c_{\rm sf}}{12}\sum_k (k-1)t_ku_k
                      +O_\epsilon(m^{-1+\epsilon})
       \qquad(y_m\le y\le y_{m+1}).
\end{equation}
Here the weights range over a fixed finite set and the two
coefficient vectors have norm at most one.
\end{theorem}

\begin{proof}
Subtracting $\lambda_k\T_2$ from $\T_k$ removes the square-root
term at every $y_m$. It therefore suffices to consider two
linear combinations of which at least one satisfies \eqref{cancel}.
We first separate the term of index $m$.
Of the remaining Fourier terms, those with $r^2\ne s^2$ contribute
only to the error. The two diagonals $r=\pm s$ give the constant
term, by the same Bessel integral as in \eqref{law}.

Let $U$ satisfy \eqref{cancel} and take for $T$ either another
such combination or $\T_2$. We shall prove
\begin{equation}\label{onecancel}
 \frac{\dd}{\dd y}\Cov(T(y),U(y))
 =\frac{\sum_k t_k\lambda_k}{\pi\sqrt h}\Cov(W_m,U(y_m))
    +\frac{c_{\rm sf}}{12}\sum_k(k-1)t_ku_k
    +O_\epsilon(m^{-1/2+\epsilon}),
\end{equation}
with the better error of \eqref{smoothslope} when both sums
cancel at the endpoint. Constants in the proof may depend on
the finite set of weights. For $\T_2$ alone we take $t_2=1$.

Put $w=\sum_k t_kw_k$, $z=\sum_k u_kw_k$ and $x=2\sqrt y$,
so $m<x<m+1$. By \eqref{cancel}, $z(v)$ is $(1-v^2)_+^{3/2}$
times a polynomial with bounded coefficients. Hence
\begin{equation}\label{decay2}
 |\widehat z^{(j)}(v)|\ll(1+|v|)^{-5/2}\qquad (0\le j\le2).
\end{equation}
Indeed the transform of $(1-v^2)_+^{3/2}$ at $\xi>0$ is
$3J_2(2\pi\xi)/(4\pi\xi^2)$ by \cite[Eq.~10.9.4]{DLMF}.
Polynomial factors and differentiation of the transform require
only finitely many derivatives of this expression. Use the Bessel
recurrences at infinity and the integral near zero. The same
bound holds for $w$ if \eqref{cancel} holds for $T$, and with
exponent $3/2$ for $w_2$ by \eqref{wdecay}.

\smallskip\noindent\textit{The term at the endpoint.}
When $T=\T_2$ remove $2\sqrt h\,W_m/\pi$ as in \eqref{split}.
In the other case leave $T$ unchanged. The two resulting exponential
sums, with the deterministic terms omitted, are
\[
 P(v)=\sum_a xw(a/x)e(va),\qquad Q(v)=\sum_{a\in\Z}xz(a/x)e(va),
\]
where the first sum is over $|a|<m$ for $T=\T_2$ and over
$\Z$ otherwise. Primes on $P,Q$ denote $y$-derivatives. For
$0<|v|\le1/2$ Poisson summation and \eqref{decay2} give
\begin{align}
 Q(v)&=x^2\widehat z(xv)+O(m^{-1/2}),\nonumber\\
 Q'(v)&=2\{2\widehat z(xv)+xv\widehat z'(xv)\}
                                  +O(m^{-3/2}).\label{smoothsum}
\end{align}
In fact the translates with $n\ne0$ are bounded respectively
by $O(m^{-1/2}|n|^{-5/2})$ and $O(m^{-3/2}|n|^{-3/2})$.
This justifies differentiation, since $\dd/\dd y=(2/x)\dd/\dd x$.
In particular $Q'(v)\ll(m|v|)^{-3/2}$. Expansion of the row
$K(\cdot,m)$ by Lemma~\ref{fourierrow} gives
\[
 |\Cov(W_m,U'(y))|
 \ll m^{-3/2}\sum_{d\ge2}\frac{A(d)}{d^{3/2}}
                    \sum_{r\ge1}r^{-3/2}\ll m^{-3/2}.
\]
Integration gives
$\Cov(W_m,U(y))=\Cov(W_m,U(y_m))+O(hm^{-3/2})$.
The derivative of the covariance with the removed term is therefore
$\Cov(W_m,U(y_m))/(\pi\sqrt h)+O(\sqrt h\,m^{-3/2})$,
giving the first term in \eqref{onecancel} with an error
$O(m^{-1})$ since $h\le(2m+1)/4$.

If $T$ also satisfies \eqref{cancel}, then \eqref{smoothsum}
holds for $P$ with $w$ in place of $z$. For $T=\T_2$ we have instead
\begin{align}
 P(v)&=x^2\widehat w(xv)+O(\sqrt m),\nonumber\\
 P'(v)&=2\{2\widehat w(xv)+xv\widehat w'(xv)\}
                                     +O(m^{-1/2}).\label{roughsum}
\end{align}
Poisson summation for the full semicircle costs $O(\sqrt m)$
for the nonzero translates. The two omitted endpoints cost
$O(\sqrt h)$. For the derivative compare the sum over $|a|<m$
directly with the integral of $2e(vt)/\sqrt{x^2-t^2}$ on
$(-x,x)$. On $|t|\le m-1$ the amplitude has supremum and
variation $O(m^{-1/2})$. The discrepancy between the exponential
sum and integral on any subinterval is $O(1)$ as in the proof
of Proposition~\ref{leftprop}. The two remaining integrals have
length at most two and are $O(m^{-1/2})$. The full integral is
the derivative of $x^2\widehat w(xv)$, proving \eqref{roughsum}.

\smallskip\noindent\textit{The remaining Fourier terms.}
In the range of summation in \eqref{old} we have to estimate
\begin{equation}\label{mixedold}
 \frac1{4\pi^2}\sum_{d,r,s}\widehat K(r/d,s/d)
     \{P'(r/d)Q(s/d)+P(r/d)Q'(s/d)\}.
\end{equation}
We may differentiate the finite sums over indices first.
Let $0<\epsilon<1/4$. For $0<v\le1/2$ the sum $Q$ and
the corresponding main terms satisfy
\[
 |Q(v)|\ll\min(m^{1/2}v^{-3/2},m^\epsilon v^{-2+\epsilon}),
 \qquad |Q'(v)|\ll\min(1,(mv)^{-3/2})
\]
by \eqref{smoothsum}, distinguishing $mv\le1$ and $mv>1$.
The same holds for $P$ unless $w=w_2$, when \eqref{roughsum}
gives $P(v)\ll m^{1/2}v^{-3/2}$ and $P'(v)\ll(mv)^{-1/2}$.

For $r^2\ne s^2$ use \eqref{sumtrick} with exponents
$3/2-\epsilon,3/2$ on the differentiated and undifferentiated
factors, respectively. This costs $O_\epsilon(m^{-1+\epsilon})$.
The sole exception is $P'Q$ for $w=w_2$, where the exponents
$1/2,2-\epsilon$ give $O_\epsilon(m^{-1/2+\epsilon})$.

For $r^2=s^2$ put $v=|r|/d$ and replace the factors by their
main terms one at a time. Before multiplication by $\widehat K$, every replacement
costs $O(m^{-1}v^{-3/2})$, except that of $P'$ for $w=w_2$,
which costs $O_\epsilon(m^{-1/2+\epsilon}v^{-2+\epsilon})$.
Indeed the latter error is $O(m^{-1/2})$ times the bound for $Q$.
Both exponents of $1/v$ are strictly below two, so the diagonal
bound following \eqref{sumtrick} applies.

\smallskip\noindent\textit{The two diagonals.}
For the main terms put $F(v)=v^3\widehat w(v)\widehat z(v)$
and $G(v)=F(v)+vF'(v)$ for $v>0$. The expression in braces
in \eqref{mixedold} becomes $2x^2G(xv)/(xv)^3$.
Here $G$ is bounded by \eqref{decay2} and \eqref{wdecay}.
The subtracted term in \eqref{diag} therefore costs
$O(x^{-1}\sum_{d,r\ge1}d^{-3}r^{-3})$. With the four choices of
signs, the remaining sum is
\begin{equation}\label{derdiag}
 \frac{2}{\pi^2x}\sum_{r\ge1}\frac1{r^3}
                  \sum_{(d,r)=1}f(d)G(xr/d)
\end{equation}
up to $O(x^{-1})$. Indeed we have extended the sum to $d\le2r$,
correcting also the multiplicity at $d=2$, at cost
$O(x^{-1}\sum_r r^{-2})$.

As $v\downarrow0$ we have $G(v)\ll v^3$ and $G'(v)\ll v^2$.
For $v\ge1$ both are $O(1)$, or $O(1/v)$ when both combinations satisfy
\eqref{cancel}. It follows that
\[
 \sum_{n\ge1}G(L/n)
  =L\int_0^\infty G(v)\frac{\dd v}{v^2}+O_\beta(L^\beta),
\]
with $\beta=1/2$ in the first case and any $0<\beta<1/2$ in
the second. For $L\ge1$ bound both sum and integral up to
$\sqrt L$ by $O(\sqrt L)$ and the discrepancy beyond by
$O(1+\int_0^{\sqrt L}|G'(v)|\,\dd v)=O(\sqrt L)$. For
the second, comparison with the integral on $t\ge1$ costs
$O(1+\int_0^L|G'(v)|\,\dd v)=O(\log(2L))$, and the integral
on $0<t<1$ is bounded. For $L<1$ the sum is $O(L^3)$ and
the integral term is $O(L)$.

Apply \eqref{grsum} as in \eqref{sumdiag}. The interchange is
absolute since $\sum_n|G(L/n)|\ll L$. The error in \eqref{derdiag}
is $O_\beta(x^{-1+\beta}\sum_r\tau(r)r^{-3+\beta})$. The main term
is $2\zeta(2)c_{\rm sf}/\pi^2$ times
\[
 \int_0^\infty\frac{G(v)}{v^2}\,\dd v
 =2\int_0^\infty v\widehat w(v)\widehat z(v)\,\dd v
 =\frac14\sum_k(k-1)t_ku_k .
\]
Indeed $G(v)/v^2=(F(v)/v)'+2F(v)/v^2$ and $F(v)/v$ vanishes
at both ends. The last equality is the Bessel integral used in
\eqref{law}. Since $\zeta(2)=\pi^2/6$, the resulting constant
is $c_{\rm sf}/12$ times the indicated sum. This proves
\eqref{onecancel} with $\beta=1/2$. When both combinations
satisfy \eqref{cancel} take $\beta=\epsilon$ instead.
At either endpoint the term of the corresponding index and its
derivative vanish, so \eqref{smoothslope} holds there as well.

Finally write $\T_k=\lambda_k\T_2+(\T_k-\lambda_k\T_2)$ and do
the same for $k'$. Each parenthesis satisfies \eqref{cancel}.
Use \eqref{onecancel} on the two mixed terms and
\eqref{smoothslope} on the product of the parentheses, rescaling
the fixed coefficients if necessary. By \eqref{weightedV} the
extra singular terms add to
$(V_{k,k';m}-\lambda_k\lambda_{k'}V_m)/(2\sqrt h)$.
The constant terms give
$c_{\rm sf}((k-1)\ind_{k=k'}-\lambda_k\lambda_{k'})/12$
by bilinearity. This proves \eqref{slope}.
\end{proof}

For the finite averages take $I=I(y)$ and $\epsilon_0=1-\theta$.
Let $X=X(y_m+h)$. For $0<h\le y_{m+1}-y_m$ and $m\le X^\rho$,
integrate \eqref{slope}, use \eqref{twochanges},
\eqref{weightasy} and \eqref{leftsize}, and apply \eqref{growcov}
at both points. This gives
\begin{align}
 &\frac{\Cov_{I(y_m+h)}(T_{k,p},T_{k',p})
        -\Cov_{I(y_m)}(T_{k,p},T_{k',p})}{\sqrt{mh}}
 \nonumber\\
 &\quad=\lambda_k\lambda_{k'}\mathcal V(m)
 +O_{k,k',\theta}\left(
 \frac{\log^2(2m)}{\sqrt m}+\sqrt{\frac hm}(\log(2m))^{2/3}
 +\frac{X^{-\delta}}{\sqrt{mh}}\right).\label{movinggeneral}
\end{align}
If $m\to\infty$, $m\le X^\rho$ and
$X^{-\delta}\le h=o(m/(\log(2m))^{4/3})$, all three errors tend to zero.
By \eqref{profsign} the sign of the change is eventually $(-1)^{1+(k-k')/2}$.

\subsection{The rank of the matrix of square-root coefficients}

We need a nonvanishing assertion for the sum in \eqref{freeRow}.
The coefficients of the fixed polynomial need not be algebraic.

\begin{lemma}\label{isolatedprime}
For a fixed nonzero even real polynomial $P$ and all large $m$,
\[
 \frac{m}{2}P(0)K(0,m)
 +\sum_{1\le a<m}\sqrt{m^2-a^2}\,P(a/m)K(a,m)\ne0 .
\]
\end{lemma}
\begin{proof}
We first single out some negative covariances in this row.
Choose a reduced class modulo $15$ which differs from $2m$
both modulo $3$ and modulo $5$. For each prime $p_*$ of this
class in $(m,2m)$ put $a=p_*-m$. Then $(a,m)=1$ and the
indices have opposite parity. Their squares are incongruent
both modulo $3$ and modulo $5$.

Consider the ratio $J_q(a,m)/(M_q(a)M_q(m))$. At $2$ and $3$
it is $75/77$ and $2024/2135$, respectively. At $5$ it is less
than one by \eqref{localneg} if $5\mid am$, and by $G_5<B_5^2$
otherwise. At each $q\ge7$
it is less than $1+q^{-2}$. Indeed \eqref{localneg} suffices
if $q\mid am$, and for two units \eqref{oddjoint} gives the
upper bound $(G_q+T_q/q^2)/B_q^2$. We have
\[
 (1+q^{-2})B_q^2-G_q-T_q/q^2
 =\frac{2q^6-5q^5+3q^4+3q^3-3q+1}{q^2(q-1)^4(q+1)^3}>0 .
\]
Since
\[
 \frac{75}{77}\frac{2024}{2135}
 \frac{\zeta(2)/\zeta(4)}{(1+2^{-2})(1+3^{-2})(1+5^{-2})}<1 ,
\]
we have $K(p_*-m,m)<0$. There are $\gg m/\log m$ such primes
by the prime number theorem in progressions, uniformly since
the modulus is fixed.

Write $P(z)=\sum_j p_jz^j$ and let $E$ be the field obtained by
adjoining the square roots of all primes to $\mathbb Q$. By
\eqref{paircomparison} the sum in the lemma is the product of
a row over $E$ and a fixed real column with entries
$p_j C,p_j\mu_0\mu_1,p_jG,p_j\mu_1^2$ for all $j$. Here $C,G$
are as in Section~\ref{sec:third}. For each $a$ the only radical
in its contribution to the row is $\sqrt{m^2-a^2}$.

Suppose that infinitely many of the rows annihilate this column.
Choose from them a basis of their span over $E$. Only finitely
many primes occur under radicals in these finitely many rows.
Take a vanishing index $m$ larger than all these primes.
Since at most $\deg P$ of the available $p_*$ give a zero of
$P((p_*-m)/m)$, for large enough $m$ we can avoid them.

There is an automorphism of $E$ negating $\sqrt{p_*}$ and fixing
the other prime square roots. Indeed, in a finite list of primes
one may change signs independently, by induction. If the next
square root belonged to the preceding field, it would be a
simultaneous eigenvector of all sign changes, hence a rational
multiple of a product of distinct preceding square roots. This
contradicts unique factorization. Thus the degree doubles, with the squarefree monomials
as an eigenbasis, and the sign changes extend compatibly to $E$.

The chosen automorphism fixes the basis rows. Applying it to
the linear expression for the row at $m$ gives another row in
their $E$-span. This row also annihilates the original real
column, to which no automorphism has been applied.

Among $1\le a<m$ only $a=p_*-m$ has $p_*\mid(m-a)(m+a)$,
and there the valuation is one. Subtracting the two relations
gives
$2\sqrt{p_*(2m-p_*)}\,P((p_*-m)/m)K(p_*-m,m)=0$,
contrary to the choice of $p_*$.
\end{proof}

\section{Verification of the numerical inequalities}\label{sec:num}

\subsection{Enclosures for the Euler products}\label{prodcheck}

Write $x=1/q$ and $R=(1-x^2)^{-1}$ as in Theorem~\ref{pairformula}.
To accelerate the five products, put
\[
 (P_{1,q},\ldots,P_{5,q})=(A_q,B_q,C_q,D_q,E_q),\qquad
 (e_1,\ldots,e_5)=(1,0,1,3,1).
\]
For odd $q$, elementary simplification gives $P_{i,q}=R^{e_i}(1-x^3r_i(x))$, where
\begin{align*}
 r_1&=(1+x)^{-1},\qquad r_2=(1-x^2)^{-2},\qquad
 r_3=\frac{3-x-x^2+x^3}{(1-x^2)^2},\\
 r_4&=3-2x-x^2+x^3,\qquad
 r_5=\frac{4+2x-2x^2+x^4}{(1-x^2)^2(1+x)}.
\end{align*}
Each $r_i$ lies between $0$ and $8$ for $0\le x\le1/3$. For an integer $M\ge3$ set
\[
 P_i(M)=P_{i,2}\left(\frac{\pi^2}{8}\right)^{e_i}
   \prod_{2<q\le M}\left(1-\frac{r_i(1/q)}{q^3}\right),
\]
with $q$ restricted to primes. Since $\sum_{n>M}n^{-3}\le1/(2M^2)$,
\begin{equation}\label{tails}
 (1-4/M^2)P_i(M)\le\prod_\ell P_{i,\ell}\le P_i(M).
\end{equation}
The table gives outward-rounded intervals using $M=10^6$.
\begin{center}
\renewcommand{\arraystretch}{1.11}
\begin{tabular*}{.82\linewidth}{@{\extracolsep{\fill}}lrr@{}}
\toprule
Quantity & Lower bound & Upper bound\\
\midrule
$\E W_0$ & 1.45003214535 & 1.45003214537\\
$\E W_1$ & 0.73131111844 & 0.73131111846\\
$\E W_0W_1$ & 0.96574632913 & 0.96574632915\\
$\Var W_0$ & 0.60810988535 & 0.60810988539\\
$\Var W_1$ & 0.08819298281 & 0.08819298283\\
$\Cov(W_0,W_1)$ & $-0.09467830088$ & $-0.09467830086$\\
\bottomrule
\end{tabular*}
\end{center}
For reproducibility, start each scaled product at $l=u=10^{30}$. For every rational factor $a/b=1-q^{-3}r_i(1/q)$ replace $l$ by $\lfloor la/b\rfloor$ and $u$ by $\lceil ua/b\rceil$. Divide by $10^{30}$, then include the prefactors and \eqref{tails} by rational interval arithmetic. Bounds for $\pi$ follow from $16\arctan(1/5)-4\arctan(1/239)$ with 80 and 81 terms of each alternating series. All subtractions use the unrounded intervals. This finishes the numerical assertion of Proposition~\ref{thm:cov}.

\subsection{Proof of the finite inequalities}\label{sec:cert}

For Lemma~\ref{certprop} we bound $S_m/\sqrt m$ for $m<2^{15}$
and $S_m/(\mu_m\Pi\sqrt{2m})$ thereafter. The primary calculation
is in \texttt{verify\_thresholds\_revised.cpp}. Both calculations
use rational bounds and integer arithmetic.

\smallskip\noindent\textit{Direct sums.}
Add to the preceding products the factors
\[
 1-G_q=\frac{q(4q^2+q-1)}{(q^2-1)^3}\in(0,8q^{-3})
 \qquad(q>2).
\]
The same tail estimate gives $0.733022792903<G<0.733022792907$.
For the first $2^{15}-1$ indices use the upper bounds for $C,G$
and the lower bounds for $\mu_0,\mu_1$ in \eqref{finiteS}.
For $a<m$ bound $\sqrt{m^2-a^2}$ between consecutive multiples
of $2^{-26}$ by an integer square root, taking the upper end for
a positive upper bound on $K(a,m)$ and the lower end otherwise.
Dividing the negative result by an upper bound for $\sqrt m$
gives an upper bound for $S_m/\sqrt m$. Its largest value, in
units of $2^{-44}$, is $-588869700482$ at $m=10253$. This is
less than $-1/40$ after rescaling.

Here is a convenient way of forming one row. For $a>0$ start the
odd part of the mixed moment at $G$. If $q\mid m$, multiply the
entire row by $C_q/G_q$ and the multiples of $q$ further by
$D_q/C_q$. Otherwise multiply the multiples of $q$ by $C_q/G_q$.
For $q\nmid m$ and $v=q^j<2m$, multiply the two classes
$a\equiv\pm m\bmod v$ by
\[
 \frac{G_q+T_q(q^{-2}-(vq)^{-2})}
      {G_q+T_q(q^{-2}-v^{-2})}.
\]
These classes are disjoint. The factors telescope to
\eqref{oddjoint}, since every required power divides $m-a$ or $m+a$. For $a\equiv m\equiv2\bmod4$,
the larger of the two dyadic powers dividing $m-a,m+a$ is
$2^{v_2(m^2-a^2)-2}<2m$, including the first possibility $8$.
The entry at $a=0$
is taken separately from \eqref{paircomparison}. The program also checks the four one-sided bounds used here
with mesh $2^{-60}$ and $M=10^6$. For $\mu_0,\mu_1$ it uses the
lower estimate in \eqref{tails}. For $C,G$ it omits factors less
than one beyond $M$. The bounds for $\pi$ above give
$1.2337005501361698<\pi^2/8<1.2337005501361699$.

\smallskip\noindent\textit{The function on a progression.}
For $0\le t\le1$ and $x=12+t$, Euler--Maclaurin summation gives
\begin{align*}
 Z(t)&=\sum_{j=0}^{11}\sqrt{j+t}
  +\left(\frac12-\frac{2x}{3}\right)\sqrt x
  -\frac1{24\sqrt x}+\frac1{1920x^{5/2}}+\epsilon(t),\\
 |\epsilon(t)|&\le\frac{2}{9216 x^{9/2}}<200000\cdot2^{-44}.
\end{align*}
The bound includes the next term and its remainder, using
$|B_6(\{u\})|\le |B_6|$ for the Bernoulli polynomial.
Since $Z''(t)=-\zeta(3/2,t)/4$ on $(0,1)$, the minimum occurs
at the endpoints and the tangent at $0.3027$ gives an upper bound.
The above formula gives $Z(0)>-0.208$ and $Z(0.3027)<0.09337$.
At this last point $0<Z'(t)=\zeta(1/2,t)/2<0.00005$, so the upper
bound $0.0935$ suffices. For $s=1/2,3/2,5/2$ and $0<t\le1$ the
error on replacing $\zeta(s,t)$ by
\[
 \sum_{j=0}^{11}(j+t)^{-s}
 +\frac{x^{1-s}}{s-1}+\frac{x^{-s}}2+\frac{s x^{-s-1}}{12}
 -\frac{s(s+1)(s+2)x^{-s-3}}{720}
\]
is at most $2s(s+1)\cdots(s+4)/(30240 x^{s+5})$. This gives
the stated bound for the derivative. Taking $t=1$ gives
$\zeta(3/2)<2.612376$ and $\zeta(5/2)<1.342$. In particular
\[
 \frac{\Gamma(5/2)\zeta(5/2)}{(2\pi)^{5/2}}
 =\frac{3\zeta(5/2)}{16\sqrt2\,\pi^2}
 <\frac{3\cdot1.342}{16\sqrt2\,(3.14)^2}<0.0181 .
\]
The routine \texttt{analytic} checks the bounds on $Z$, its
derivative at $0.3027$ and the two zeta values.

\smallskip\noindent\textit{Interpolation.}
In \eqref{Ztable} replace $ns/d$ by a real argument. On each unit
interval write the argument as $i+v^2$, $0\le v\le1$.
Each summand, apart from its weight, is
\[
 Z((j+v^2)/h)=\sqrt{(j+v^2)/h}+
                 \zeta(-1/2,1+(j+v^2)/h),\qquad 0\le j<h,
\]
where $j$ is integral. The absolute value of the second derivative
in $v$ is at most $6/\sqrt h$. Indeed the first term is linear
when $j=0$ and otherwise has second derivative between $0$ and
$1/\sqrt h$. Putting $x=1+(j+v^2)/h$, the second derivative of the second term is
\[
 \frac{\zeta(1/2,x)}{h}-\frac{v^2}{h^2}\zeta(3/2,x).
\]
This lies between $-2\sqrt2/h-3/h^2$ and zero, by the integral
bounds $-2\sqrt x\le\zeta(1/2,x)\le-2\sqrt x+x^{-1/2}$ for
$1\le x\le2$ and $\zeta(3/2)<3$. The two second derivatives have
opposite signs. The estimate holds up to the endpoints by one-sided
limits, using $Z(0)=Z(1)$ there.

Tabulate the sum at $v=0,1/128,\ldots,1$. Increase each
entry by
\[
 \frac{6}{8\cdot128^2}\sum_{(h,r,w)}\frac w{\sqrt h}.
\]
Indeed the error in linear interpolation on a subinterval of
length $1/128$ is at most $1/(8\cdot128^2)$ times the supremum of
the absolute second derivative. Hence the chords of the increased
values are upper bounds. At $v=1$ we use the value at $v=0$
in the next interval, with the same allowance. For $Q$ apply
this rule to the negative of the sum. For $L=630$, $n$ runs through the even divisors of $630$ and
$b$ through the odd residues modulo $n$. The largest computed upper entry for $P$ is $2723626$ in units
of $2^{-24}$.
Since $1000\cdot2723626<163\cdot2^{24}$, we obtain
\begin{equation}\label{gridbound}
 \sup_{x\in\R}\sum_{(h,r,w)} w Z((b-r+x)/h)<0.163
 \qquad (L=630).
\end{equation}
The tables at $b$ and at an index obtained by changing its sign
at any subset of the prime powers differ by a translation of the
argument. Indeed the list of residues $r$ and their weights is unaltered.
If the new index is $b'$, add $b-b'$ to the argument of the table
at $b'$ to obtain the table at $b$. This is an integer translation
and preserves the interpolation intervals. The table for $Q$
can always be taken at $0$, adding $b$ to its argument.

\smallskip\noindent\textit{Bounds for the tails.}
Let $m\ge M$, where $M$ is a power of two from $2^{15}$ to
$2^{23}$. Use the normalized lists of Section~\ref{sec:only}.
For a given $d$ define $w_d(P),w'_d(P)$ by the following
majorants for the sum of the weights and the sum with the extra
factor $h=D/d$, respectively. Define $w_d(Q),w'_d(Q)$ in the
same way, including the factor $1.004$ once in each.

The bounds are products of local sums. At $q^i\parallel L$ with
$q\nmid d$, use the list truncated at $q^i$. Take the larger of
the sums for $q\mid m$ and $q\nmid m$ at odd primes, separately for
the two weights, and at $2$ use the case prescribed by $L$.
At $q\mid d$ the local factor is the same for both weights. If
$q^i\parallel L$ with $i\ge1$ and $q^j\parallel d$, we must have $j>i$.
Only the two signs in \eqref{listodd} or \eqref{listtwo} can
occur. Use their sum, or zero if the power is inadmissible.
Here the bound for $Q$ is zero.
For $q>7$ let $x=1/q$, $R=(1-x^2)^{-1}$. At $q^j\parallel d$
use the two factors
\begin{align}
 P:\quad &q^{-3j/2}
 \left(\ind_{j=1}\frac{R^2}{(1-x)G_q}
               +\frac{2R^3(1-x^3)}{G_q}\right),\nonumber\\
 Q:\quad &q^{-3j/2}\ind_{j=1}\frac{R^2}{B_q}.
 \label{majorweights}
\end{align}
For $j=1$ the first bound covers $q\mid m$ as well, since
$2R^3/C_q$ is smaller than the expression in parentheses.
This also follows from $G_q<C_q$ and $2x^3R<1$.
At $q>7$ with $q\nmid d$ both factors are one.
When $L=630$ we also need the product for $P$ over $q\mid d$
alone. Denote it by $w_d$ without an argument.

For $d\le D_0$ the error charged to \eqref{Ztable} is
\begin{equation}\label{retain}
 \frac{0.0091\,d}{M}(w'_d(P)+w'_d(Q)).
\end{equation}
For $D_0<d\le2^{20}$ the upper bound for the entire contribution is
\begin{equation}\label{discard}
 0.227\,w_d(Q)+
 \min\left(0.112\, w_d(P),\quad 0.163\,w_d+
                 \frac{0.0091\,d}{M}w'_d(P)\right),
\end{equation}
where the second alternative is used only for $L=630$.
For the second alternative pair the two ends in the complete
sum at $d$ as in Section~\ref{sec:only}. Now for each
outer choice \eqref{gridbound} bounds the whole inner sum by
$0.163$. Only the outer weights remain to be summed, giving
$0.163\,w_d$. The error in \eqref{fineArc} contains $dh$ and
therefore still requires $w'_d(P)$. For the first alternative and for $Q$ we use
\eqref{crudeArc} directly. The sign in front of $Q$ is negative,
so its allowance is $0.227\,w_d(Q)$.
For $d>2^{20}$ use $0.112\,w_d(P)+0.227\,w_d(Q)$. To bound either tail, form the complete product of the majorants
and subtract their sum through $2^{20}$. We use an upper bound
for the product and a lower bound for the partial sum. The latter
must refer to the very same majorants, even if different primes
or powers require different choices of $m$ for equality.

For the latter products the four small primes are summed directly,
using geometric series for the powers above those in $L$. At
$q>7$ put $y=q^{-3/2}$. The two factors, before the single
multiplier $1.004$ for $Q$, are
\[
 1+y\left(\frac{R^2}{(1-x)G_q}
       +\frac{2R^3(1-x^3)}{(1-y)G_q}\right),
 \qquad 1+\frac{yR^2}{B_q}.
\]
Remove $(1-y)^{-3}$ and $(1-y)^{-1}$, respectively, from them
and bound the removed products from above by using
$\zeta(3/2)<2.612376$ with the four small Euler factors removed.
Evaluate the corrected products through $2^{16}$.
For $q>2^{16}$ one has $R\le1+2x^2$ and
$1/B_q,1/G_q\le1+6x^3$. Since $x^2\le y/256$,
\[
 \frac{R^2}{(1-x)G_q}\le1+2x,\qquad
 \frac{R^3(1-x^3)}{(1-y)G_q}\le1+2y,\qquad
 \frac{R^2}{B_q}\le1+6x^2 .
\]
Thus the first corrected factor is at most
$(1+(3+2x+4y)y)/(1+3y)$, using $(1-y)^{-3}\ge1+3y$.
This factor, the second corrected factor and $B_q^2/G_q$ are each
at most $1+10q^{-5/2}$. The logarithm of each remaining product is
at most
\[
 10\int_{2^{16}}^\infty t^{-5/2}\,\dd t
  =\frac{20}{3\cdot2^{24}}<4\cdot10^{-7}.
\]
Each product is therefore less than $1.000001$. The same computation gives
$\prod_{q>7} B_q^2/G_q<1.004$ as used in \eqref{boundsPi}.

\smallskip\noindent\textit{The retained sums.}
For $d\le D_0$ tabulate \eqref{Ztable} on $k\bmod d$, initially
with $s=k$. For each $v=q^j\parallel d$ in turn let $e$ be
$1\bmod v$ and $0\bmod d/v$. Replace the entry at $k$ by the
weighted sum of the old entries at $k,(1-e)k,(1+e)k\bmod d$.
Use the weights of $0,m,-m$ in the normalized list at $q^j$.
For $q>7$ and $q\mid k$ take the nonunit list, which has no
term at $q^j$ for $j>1$. At odd $q\mid L$ only the signs occur,
and then only if $q\nmid m$. If $2\mid d$ use both signs in
\eqref{listtwo}. The operations commute since each changes the residue at
only one prime power. At $q>7$, $q\mid k$ is equivalent to
$q\mid m$ since $nk\equiv m\bmod d$. Changes at the other primes
leave this test unchanged. The weights are read at $k$ before
changing its coordinate. Neither $k\mapsto0$ nor $k\mapsto2k$
need be invertible.

For $Q$ a scalar multiplication suffices. If $u$ bounds the
contribution of $-Q$ from above before the common multiplier in
\eqref{boundsPi}, use $\max(u,1.004u)$ and only then add the
bound for $P$. This is valid for either sign of $u$, since the
multiplier is positive. Allowing a separate choice for each $d$
can only increase the upper bound.

Take $D_0=2^j$ in order for $8\le j\le15$. In units of $2^{-44}$
accept an integer upper bound, including all allowances, only
if it is strictly below $-\lceil21\cdot2^{44}/20000\rceil$.
In the second calculation replace $44$ by $46$.
For each integer, and separately for each class in the unbounded
range, we stop at the first $D_0$ which gives this inequality.
We use no monotonicity in $D_0$.
\begin{enumerate}
\item For $2^{15}\le m<2^{23}$ use the largest power of two $M\le m$
and the actual residues $k$.
\item For $m\ge2^{23}$ take $M=2^{23}$. Fix $m\bmod L$. Maximize
each entry over the $k$ consistent with $nk\equiv m\bmod L/n$,
subject to the following refinement. Assign $d$ to its least
prime divisor in $[11,181]$, if there is one. For all $d$ assigned
to $q$, impose also $nk\equiv u\bmod q$, add the maxima for the
same $u$ and then take the largest sum over $u\bmod q$. Add the
bounds for the different groups and the unassigned $d$.
\end{enumerate}
To justify the second rule, fix an integer in the given class.
For each $d$ its $k$ satisfies the first congruence because
$L/n\mid d$. In a group assigned to $q$, the same $u=m\bmod q$
works for every $d$ in that group. If $f_d(k)$ denotes the upper
bound after multiplying by the outer weights, then for this group
\[
 \sum_d f_d(k_d)\ \le\
 \max_{u\bmod q}\sum_d
 \max_{\substack{k\bmod d\\ nk\equiv m\bmod L/n\\nk\equiv u\bmod q}}
 f_d(k),\qquad nk_d\equiv m\pmod d ,
\]
where $n$ is taken separately for each $d$. Since $(n,d)=1$, $q\nmid L$ and $qL/n\mid d$, every $u$
gives one class of $k$ modulo $qL/n$. The $d/(qL/n)$ lifts are obtained by adding $qL$ successively
to one such $m$. For unassigned $d$ omit the condition at $q$
and take all $d/(L/n)$ lifts. Both programs count the lifts
for every group residue and check these numbers. The maximizing residues for
different $d$ need not come from a common integer. The actual
residues are among those considered, and the allowances require
only $m\ge2^{23}$. This proves the reduction for the whole class.

The first program groups by $k\bmod q$ and adds at $nk\bmod q$.
The second groups directly by $nk\bmod q$. The first also checks
the list of $d$ at every cutoff by separate divisibility tests.
For instance, $3\mid d$ requires $27\mid d$ for $L=630$ and
$9\mid d$ otherwise. A common odd prime of $d,L,m$ makes the
whole contribution zero.

All $2^{23}-2^{15}=8355840$ finite indices and all $945$ classes
pass. Of the $9797$ records in \texttt{detail.csv}, $8852$ group the finite
indices by class, dyadic interval and first successful cutoff. The
other $945$ give the uniform bounds. The largest accepted bounds
in units of $2^{-44}$ are as follows.
\begin{center}
\begin{tabular}{@{}rrrr@{}}
\toprule
 $L$ & Classes & $2^{15}\le m<2^{23}$ & $m\ge2^{23}$\\
\midrule
630  & 315 & $-18472025519$  & $-19214227388$\\
840  & 210 & $-699946854121$ & $-465869978613$\\
1680 & 420 & $-187121916316$ & $-23013741354$\\
\bottomrule
\end{tabular}
\end{center}
The largest accepted upper bound occurs at $m=7863101$.
The strict inequality in Lemma~\ref{certprop} follows from
\[
 20000\cdot18472025519-21\cdot2^{44}=4603447264>0.
\]
The two columns below refer respectively to this integer and
to all members of its class above $2^{23}-1$, in the same units.
\begin{center}
\begin{tabular}{@{}lrr@{}}
\toprule
 & $m=7863101$ & $m\equiv71\bmod630,\ m\ge2^{23}$\\
\midrule
Cutoff $D_0$ & $256$ & $8192$\\
Retained sum & $-842551208079$ & $-247681794099$\\
Error in \eqref{retain} & $47081855$ & $231602445$\\
Difference of upper endpoints in \eqref{discard} & $767120115982$ & $170553586948$\\
Width at $D_0$ & $445$ & $11050$\\
Tail beyond $2^{20}$ & $56911984278$ & $56911984278$\\
\midrule
Upper bound & $-18472025519$ & $-19984609378$\\
\bottomrule
\end{tabular}
\end{center}
The margin $4603447264/(20000\cdot2^{44})$ refers only to the first
accepted upper bound. For $m=7863101$ the option \texttt{example}
continues the calculation to $D_0=8192$, lowering the bound from
$-18472025519$ to $-675711072371$ in the same units. Thus the
largest recorded bound need not occur where the quotient in
Lemma~\ref{certprop} is largest.

For \eqref{discard} we first subtract the upper endpoint at
$D_0$ from that at $2^{20}$. Adding the width at $D_0$ gives
the required upper bound, since it is the lower endpoint at
$D_0$ that must be subtracted. The interpolation allowance and the outward rounding in
the retained sum are already included. For example, the interpolation
allowance alone is at most $6990872836$ units in either column,
by multiplying the upper bound for
$\sum_d(w_d(P)+w_d(Q))$ by $6/(8\cdot128^2)$.
The script \texttt{check\_bounds.py} checks the totals, counts and
maxima recorded with \texttt{-DDETAIL}.
The script \texttt{check\_tails.py} recomputes the four allowances
for \eqref{retain}, \eqref{discard} including the width, the tail
and interpolation. It uses a mesh of $10^{-29}$ and sums
separately over divisors supported on $2,3,5,7$.

\smallskip\noindent\textit{Rounding.}
Except where indicated, the calculation uses integer intervals with
mesh $2^{-44}$. It postpones the positive factor $d^{-3/2}$ in the
vector calculation. The remaining local multipliers are rounded
outwards on a mesh of $2^{-26}$ and vector upper bounds upwards
on a mesh of $2^{-24}$. When multiplying an upper bound by an
interval of nonnegative numbers, use the upper endpoint for a
positive bound and the lower endpoint for a negative one. This
rule is valid at every step since every local weight is nonnegative.
For interpolation write $ns=id+r$ with $0\le r<d$.
An integer square root gives
$\lfloor2^{16}\cdot128\sqrt{r/d}\rfloor$ and hence brackets
$128v$ between successive multiples of $2^{-16}$.
Use the end giving the larger interpolated value. At an integer
argument use the initial entry of the new interval.

Integer division is rounded down or up according to the endpoint
needed, also for negative numerators. Each integer square root is
checked by comparing the two consecutive squares with its argument.
On the mesh $2^{-44}$ products of endpoints are formed in signed
$128$-bit arithmetic. In the vector updates the absolute values after each step
are checked to be less than $400$ in real units, and the multipliers
are at most $4$. Thus even the sum of three products before rescaling
has modulus at most $3\cdot400\cdot4\cdot2^{50}<2^{63}$.
The program checks the congruences, the interpolation brackets
and the strict inequalities. Each $m$ in $[2^{15},2^{23})$ must
be accepted exactly once, in its own class. This proves Lemma~\ref{certprop}.

\smallskip\noindent\textit{A second calculation.}
The program \texttt{crosscheck\_thresholds.cpp} uses the same
reduction. In the direct sums it forms the local product from
the prime divisors of $a,m,m^2-a^2$ without the recurrence
above, enclosing square roots on a mesh of $2^{-30}$. Thereafter
it enumerates the multipliers $0,1,2$ by the Chinese remainder
theorem. It uses mesh $2^{-46}$, $160$ subdivisions in $v$,
and mesh $2^{-20}$ for the interpolation fraction. For $Z$ it
sums eight terms and includes $-1/(9216x^{9/2})$ with $x=8+t$.
The error is at most $2(11/163840)x^{-13/2}<14000\cdot2^{-46}$.
It computes the corrected products through $2^{20}$. Endpoints
are signed $64$-bit integers. Scaled products use $128$ bits and
\texttt{checked} tests the range on conversion back to $64$ bits.
Both programs run with assertions and overflow checks enabled.
For the three ranges the largest bounds in units of $2^{-46}$ are
\[
 -2355650169910,\qquad -73887966738,\qquad -75585456323 .
\]
Both sets of class bounds are in \texttt{threshold\_certificates.csv}.

As a check on the common reduction, \texttt{audit\_arcs.py}
forms the local differences directly from Theorem~\ref{pairformula}.
It sums the semicircle in the original classes of $a$ and subtracts
the integral, without using \eqref{fineArc} or \eqref{Ztable}.
For seven indices this gives less than the retained bound
plus \eqref{retain} alone. For example, at $m=7863101$, $D_0=256$,
the upper endpoint in units of $2^{-44}$ is $-846172012441$,
against $-842551208079+47081855=-842504126224$. This check
is supplementary.

\subsection*{Acknowledgements}

This work is supported by the National Natural Science Foundation of China
(Grant Nos.\ 12571002, 12501007 and 12526407), Young Elite Scientists
Sponsorship Program by Henan Association for Science and Technology
(Grant No.\ 2026HYTP001), High-level Talent Research Start-up Project
Funding of Henan Academy of Sciences (Grant Nos.\ 241819033, 252019083 and
242019104) and High-level Achievement Award and Cultivation Project Funding
of Henan Academy of Sciences (Grant Nos.\ 20262319007, 20262319001 and
20262319003).

\ifdefined\PaperOnly\else
\par\bigskip\goodbreak
\setcounter{section}{0}
\renewcommand{\sectionname}{}
\renewcommand{\thesection}{S\arabic{section}}
\renewcommand{\theHsection}{supp.\arabic{section}}
\phantomsection
\pdfbookmark[0]{Supplementary material}{supplement}
\begin{center}
\large\scshape Supplementary material
\end{center}
\small
\setlength{\abovedisplayskip}{7pt plus 2pt minus 2pt}
\setlength{\belowdisplayskip}{7pt plus 2pt minus 2pt}
\setlength{\jot}{2pt}
\setlength{\baselineskip}{11.65pt}
\noindent
We first study the signs of the covariances in \eqref{Sdef}.
In \S\S\ref{sec:density}--\ref{sec:multi} we prove that the coefficient
of $\sqrt h$ at $y_m$ is positive for every fixed interior quantile
of the trace of weight two. We then consider other discriminants,
linear combinations of traces and the distribution of $V_m/\sqrt m$.

\section{The signs of the individual covariances}\label{sec:signs}

\begin{theorem}\label{signthm}
At an odd prime $q$, the covariance of $Y_{a,q}$ and $Y_{b,q}$ is
strictly positive if $a^2\equiv b^2\bmod q$, and strictly negative otherwise.
At $2$ the same assertion holds with modulus $8$.
For each fixed $a$, the sets of $b\ge1$ on which $K(a,b)>0$ and
$K(a,b)<0$ have positive natural densities, and these densities sum to one.
These densities are at least $1/6$ and $2/15$, respectively.
For every modulus $l$ some class modulo $l$ contains positive densities
of both signs in the row $a=0$.
\end{theorem}

Use the factors of Theorem~\ref{pairformula}, with $x=1/q$.
At an odd prime dividing both indices the local covariance is $D_q-A_q^2>0$. If it divides exactly
one index, use \eqref{localneg}. For two units we have
\begin{align*}
 G_q-B_q^2
 &=-\frac{q(2q^4+q^3-q^2-1)}{(q^2-1)^4}<0,\\
 G_q+T_q x^2(1-x^2)-B_q^2
 &=\frac{q(q^5-2q^4-2q^3+2)}{(q^2-1)^4}>0.
\end{align*}
For units with $a^2\equiv b^2\bmod q$ the last expression is the
least possible covariance. At $2$
the products of the means are $49/81$, $77/81$ and $121/81$ according
as there are two, one or no odd indices. Comparison with \eqref{twojoint}
proves the local sign statements in Theorem~\ref{signthm}.

For example, compare $K(0,3)>0$ in \S\ref{sec:third} with $K(0,5)$.
For $b=5$ we have $c_5=7652/7027$ and $\nu(5)=596/571$, whence
$K(0,5)=-0.05521066\ldots$. Each new odd prime divisor $q$ of $b$
multiplies $c_b/\nu(b)$ by $D_qB_q/(C_q A_q)>1$, since
$D_q>A_q^2$ and $C_q<A_qB_q$. Higher powers of $q$ have no effect.

\subsection{Congruence conditions for either sign}
Put $R_q(a,b)=J_q(a,b)/(M_q(a)M_q(b))$. We give useful sufficient
conditions which involve very few primes. For every $q\ge5$ we have
\begin{equation}\label{localrange}
 1-3/q^3<R_q(a,b)<1+1/q^2 .
\end{equation}
Indeed it suffices to bound $G_q/B_q^2$ and $C_q/(A_qB_q)$
from below and $D_q/A_q^2$ and $(G_q+T_q/q^2)/B_q^2$ from above.
On clearing positive denominators in these four inequalities and
putting $q=5+t$, the differences have numerators with positive
coefficients in $t$. For example the first numerator before the
substitution is
\[
 q^8-q^7-11q^6-6q^5+19q^4+12q^3-9q^2-6q+3 .
\]
Consequently
\[
 \prod_{q\ge5}R_q(a,b)>
 1-3\left(5^{-3}+7^{-3}+\frac1{4\cdot7^2}\right)>\frac{19}{20},
\]
by summing over odd integers. At $2$ the least ratio is $117/121$,
and for equal squares modulo $8$ it is at least $51/49$.
At $3$ the ratio is $1336/1225$ when both indices are divisible by
$3$, and at least $3808/3721$ for two units. In particular
\begin{equation}\label{poscrt}
 K(a,b)>0\quad\text{if}\quad
 3\mid\gcd(a,b)\quad\text{or}\quad a^2\equiv b^2\pmod{24}.
\end{equation}
For a condition of the other sign suppose
\begin{equation}\label{negcrt}
 a^2\not\equiv b^2\pmod8,\qquad a^2\not\equiv b^2\pmod3,
 \qquad 5\nmid\gcd(a,b).
\end{equation}
Then the first three ratios are at most $75/77$, $2024/2135$ and
$334796/326041$, respectively. By \eqref{localrange},
\[
 \prod_q R_q(a,b)
 \le \frac{75}{77}\cdot\frac{2024}{2135}\cdot\frac{334796}{326041}\cdot
 \frac{\zeta(2)/\zeta(4)}{(1+2^{-2})(1+3^{-2})(1+5^{-2})}<1 ,
\]
where even $\pi>3.14$ suffices. Thus \eqref{negcrt} gives $K(a,b)<0$.

Fix $a$. If $3\mid a$, the first condition of \eqref{poscrt} alone
gives density $1/3$. Otherwise the second has density at least
$(1/4)(2/3)=1/6$. The density in \eqref{negcrt} is at least
$(1/2)(1/3)(4/5)=2/15$. These are lower bounds for the full sign sets.

\subsection{Both signs in one residue class}
We prove a stronger assertion for the zeroth row. For every $l\ge1$
some residue class modulo $l$ contains positive densities of both
signs, even with $b$ restricted to integers prime to $6$.
For such $b$, the sign is that of the logarithm of
\[
 \frac{C}{\mu_0\mu_1}\prod_{q\mid b} \frac{D_q B_q}{C_q A_q}.
\]
Write $w_q=\log(D_q B_q/(C_q A_q))$ for $q\ge5$ and put
$R(x)=C(\mu_0\mu_1)^{-1}\prod_{5\le q\le x}\exp(w_q)$.
Direct multiplication of the rational factors with the bounds in
Appendix~\ref{sec:num} gives
\[
 0.99875<R(97)<0.99877,\qquad
 1.00002<R(269)<1.00003.
\]
For $q>100$ we have $0.9/q^2<w_q<1.1/q^2$. Indeed
\[
 \exp(w_q)-1=
 \frac{q^2(q^2-1)(q^3+q^2+1)}
 {(q^3+q^2-1)(q^6-2q^4-3q^3+2q^2+q-1)},
\]
and one may use $u/(1+u)\le\log(1+u)\le u$.
By the estimate $\pi(2q)-\pi(q)>3q/(5\log q)$ of
Rosser and Schoenfeld \cite[(3.8)]{RS}, there are at least ten
primes in $(q,2q]$ for $q>100$. In particular
\[
 0<w_q<\sum_{r>q}w_r ,
\]
where $r$ runs over primes.

Require initially that all primes from $5$ through $97$ divide $b$.
The additional logarithm needed to reach zero lies strictly between
zero and the sum of the remaining $w_q$. At the next prime one
can prescribe divisibility or nondivisibility so that the residual
amount still lies strictly between zero and the sum of the new tail.
Indeed if the next weight is $w$ and the new tail is $T$, the open
intervals $(0,T)$ and $(w,w+T)$ cover $(0,w+T)$. Continue past all
prime divisors of $l$. Excluding sufficiently many subsequent primes
forces a negative sign even with the entire remaining tail. Including
sufficiently many forces a positive sign. These two finite prescriptions
agree at every prime dividing $l$. The Chinese remainder theorem
therefore gives progressions of both signs inside a single residue
class modulo $l$, as asserted.

\begin{proof}[Completion of the proof of Theorem~\ref{signthm}]
Fix $a\in\widehat{\Z}$. The explicit progressions
\eqref{poscrt} and \eqref{negcrt} give both signs with the stated
lower bounds. Existence of both signs also follows directly from
continuity, $K(a,a)>0$ and the zero integral in \eqref{rowmean}.

To pass to natural densities it remains to rule out a positive measure
of zeros. For unrestricted Haar $b$, consider the absolutely convergent
sum of independent variables
\[
 \sum_q \log\frac{J_q(a,b)}{M_q(a)M_q(b)} .
\]
For $q\ge5$ the probability $p_q$ of a positive term is $1/q$
or $2/q$, and the other values are negative. Select each such
prime independently with probability $2p_q$. At every prime
$q\ge5$ take two independent variables with the respective
conditional distributions given the two signs, independently
of the selection and of the other primes. At unselected primes
use the negative variable. At selected primes choose between
the two with equal probabilities, independently. This gives
the required distribution. Since $\sum_q p_q=\infty$, almost
surely infinitely many primes are selected. Condition on all
the data except the choices of sign at the first $n$ selected
primes. The sets of positive signs giving any prescribed sum
form an antichain, since each change from negative to positive
strictly increases the sum. The conditional probability of this
sum is at most $2^{-n}\binom n{\lfloor n/2\rfloor}$.
Indeed a uniformly random maximal chain meets an antichain at most
once and contains a given $j$-set with probability $1/\binom nj$.
Letting $n$ tend to infinity excludes every atom, in particular zero.
The boundaries of the two sign sets are therefore Haar null.
Equidistribution of the integers in $\widehat{\Z}$, first on residue
classes and then by approximation, proves the assertion.
\end{proof}

\subsection{A second calculation of the local factors}
For comparison we give a direct check of \eqref{oddjoint} and
\eqref{twojoint}, independent of the inversion in Section~\ref{sec:pairs}.
Use the notation $x=1/q$, $R=(1-x^2)^{-1}$.
The following integral accounts for the coalescence of the roots at
all prime powers. Extend $F_2$ by zero on the two inadmissible classes
as already prescribed by the empty sum in \eqref{F}. Write
\[
 L_q(h)=\int_{\Z_q} F_q(u)F_q(u+h)\,\dd u .
\]
\begin{lemma}\label{autocor}
For odd $q$,
\begin{equation}\label{autodd}
 L_q(h)=R^2(1-x^3)\sum_{j=0}^{v_q(h)}x^{2j}.
\end{equation}
For $q=2$ the answer is $4/9$ for $h$ odd, zero for $v_2(h)=1$,
and
\begin{equation}\label{auttwo}
 L_2(h)=\frac79\sum_{j=0}^{v_2(h)-2}4^{-j}
 \qquad(4\mid h).
\end{equation}
\end{lemma}
\begin{proof}
Let $F^{(j)}$ be the mean of $F_q$ on each residue class modulo $q^j$,
and put $D^{(j)}=F^{(j)}-F^{(j-1)}$ for $j\ge1$. Different
levels are orthogonal even after translation, since the finer
difference has mean zero on each coarser class. The conditional means
converge in $L^2$, so $L_q(h)$ is the square of the mean plus the
sum of the individual autocorrelations of these differences.
Write $I_j(h)=\ind_{q^j\mid h}$.

For $q>2$ the mean is $R$ by \eqref{j1}, and
\[
 D^{(1)}(u)=xR\leg uq,\qquad
 D^{(2)}(u)=xR\big(I_2(u)-xI_1(u)\big).
\]
For $j\ge3$ we have $D^{(j)}(u)=xI_2(u)D^{(j-2)}(u/q^2)$,
with value zero outside $q^2\Z_q$. The usual quadratic character sum
for the first difference, direct multiplication for the second, and
the recurrence thereafter give
\[
 \int D^{(j)}(u)D^{(j)}(u+h)\,\dd u
  =R^2x^{2j}\big(I_j(h)-xI_{j-1}(h)\big).
\]
Indeed the recurrence multiplies the integral of level $j-2$ at
$h/q^2$ by $x^4 I_2(h)$. Summing gives \eqref{autodd}.

At $2$ the recursion $F_2(4u)=1+F_2(u)/2$ and the values on odd
classes give mean $2/3$, also on each parity class. The first
difference is zero. The second takes values $2/3,2/3,-2/3,-2/3$
in order modulo $4$. The third is $2/3$ on $1\bmod8$, $-2/3$ on
$5\bmod8$ and zero elsewhere. For $j\ge4$ use the same recursion
for the differences as above with $x=1/2$. At levels $j\ge2$ the
individual autocorrelations are
\[
 \frac89\,4^{2-j}\big(I_j(h)-I_{j-1}(h)/2\big).
\]
Adding the square of the mean proves the assertions.
\end{proof}

\begin{proof}[Direct calculation of the mixed moments]
The event $v_q(t_q)=1$ has probability $1/(q+1)$ and both factors
are then one, also at $2$. Conditional on a unit put $z=1/t_q$.
After division by the square $t_q^2$, the two arguments become
$a^2-4z$ and $b^2-4z$, with $z$ uniform on the units.

For odd $q$, if $q\mid a$, then $Y_{a,q}=Y_{0,q}$ pointwise.
Indeed the two arguments differ by the factor $1-a^2t_q/4$,
a square in $1+q\Z_q$. For
$q\nmid a$, the substitution $t\mapsto a^2t$ identifies the pair
$(0,a)$ with $(0,1)$ in law. This proves the first two cases and
the marginal statement. If both indices are units, first allow $4z$
to range over all of $\Z_q$. The integral is $L_q(a^2-b^2)$. On
$q\Z_q$ both values are $(1-x)^{-1}$. Thus
\[
 J_q(a,b)=\frac{x}{1+x}
       +R\big(L_q(a^2-b^2)-x(1-x)^{-2}\big).
\]
Insert \eqref{autodd} and simplify.

At $2$ an odd index gives $2/3$ for unit $t_2$. An even index
$a=2c$ gives $1+F_2(c^2-z)/2$. The inner $F_2$ has mean $2/3$ on
either parity class. This proves \eqref{meansall} and the first two
lines of \eqref{twojoint}. For $a=2c,\ b=2d$, let $H$ be the mean of
$F_2(c^2-z)F_2(d^2-z)$ over odd $z$. We have $J_2=13/9+H/6$.
If $c,d$ have opposite parity the two admissibility conditions are
disjoint. For even $c,d$ the arguments are odd and their difference
is $0$ or $4$ modulo $8$, giving $H=10/9$ or $2/3$, respectively.
For odd $c,d$ both arguments are multiples of four on precisely half
the unit classes and both are inadmissible on the rest. Hence
\[
 H=\frac56+\frac18 L_2\big((c^2-d^2)/4\big).
\]
Here $v_2((c^2-d^2)/4)=w-4$. For $w=5$ the last
autocorrelation is zero. For $w\ge6$ it is
$(28/27)(1-4^{5-w})$, also when $w=\infty$. This proves
the last line of \eqref{twojoint}. Finally $A_q/B_q=1+q^2/(q^4-2q^2-q+1)$ at
every prime, including $2$. This proves \eqref{globalk}.
\end{proof}

\subsection{The first covariance at finite levels}
Table~\ref{tab:data} gives the covariance of the pair \eqref{example}
with divisor equal to the number of levels. The entries for $p=1009,4001$
agree with the calculations on p.~2 of the working notes
cited in the introduction. To reproduce them run
\texttt{verify\_hurwitz.py} with \texttt{-{}-samples}. For
$a\le\sqrt{D/3}$ the program takes $|b|\le a$ with
$b^2\equiv-D\bmod 4a$ and $c=(D+b^2)/(4a)\ge a$, requiring $b\ge0$
in either case of equality. The reduced forms $[a,0,a]$ and $[a,a,a]$
have weights $1/2$ and $1/3$.

\begin{table}[htbp]
\caption{Uniform squarefree levels prime to $p$. The first four statistics refer to $p<N<4p$. The final two columns use $2p<N\le2p+(2p)^{0.9}$.}
\label{tab:data}
\centering\small
\begin{tabular}{@{}rrrrrrr@{}}
\toprule
$p$&Count&Mean $U$&Mean $V$&Covariance&Count&Covariance\\
\midrule
503 & 911 &1.446587&0.731732&$-0.093808$&307&$-0.093521$\\
1009&1838&1.451105&0.732144&$-0.094237$&573&$-0.098797$\\
2003&3652&1.449359&0.732387&$-0.094950$&1058&$-0.094276$\\
4001&7294&1.450787&0.731062&$-0.094542$&1977&$-0.091392$\\
\midrule
Limit& &1.450032&0.731311&$-0.094678$&&$-0.094678$\\
\bottomrule
\end{tabular}
\end{table}

The last column estimates the same covariance on a shorter
interval. Its contribution to the trace variance is the last term
of \eqref{vformula} when $y=1/2$.

\section{Joint distributions of class numbers}\label{sec:density}

\subsection{Complex moments}\label{sec:mellin}
We extend the argument of Appendix~\ref{sec:sieve} to complex
powers. Here $L=\log X$, $\A$ is a fixed finite set of nonnegative indices,
$d=|\A|$ and $\zz=(z_a)_{a\in\A}$. For $I\subset[cX,CX]$
of length satisfying \eqref{auxlength}, suppose $cX\le p\le CX$
and $I$ is admissible for each $a\in\A$.

\begin{theorem}[Joint Mellin transform]\label{thm:main}
The products \eqref{model} converge almost surely to positive random variables. Given $0<\epsilon<1$, there exists $\delta>0$ such that, uniformly for
$\Re z_a\ge0$ and $\max_a|z_a|\le(\log X)^{1-\epsilon}$,
\begin{equation}\label{mixed}
 \E_I\prod_{a\in\A}U_a(N)^{z_a}
 =\prod_\ell \E\prod_{a\in\A}Y_{a,\ell}^{z_a}+O(X^{-\delta})
 =\E\prod_{a\in\A}W_a^{z_a}+O(X^{-\delta}).
\end{equation}
The product of expectations converges absolutely for each fixed $\zz$. The constants may depend on $c,C,\A,\epsilon$. Complex powers of positive numbers use the real logarithm.
\end{theorem}

Granville and Soundararajan \cite{GS} compared complex moments of
quadratic $L$-values with those of a random Euler product.
Gekeler \cite{Gek} gave a local description of class numbers in
elliptic curve counts, and Ma \cite[Theorem~1.3]{Ma} studied the
joint distribution of a Frobenius trace and its isogeny class size.
David, Koukoulopoulos and Smith \cite[Theorem~4.1]{DKS} treated
averages of Euler products with several character terms of bounded
amplitude. In \eqref{mixed} the linear coefficients grow with the
complex exponents. We average them before estimating the tail.

Put $B=1+\sum_a|z_a|\ll_d L^{1-\epsilon}$.
For $\mathbf b=(b_a)_{a\in\A}\in\Z_\ell^d$ and $\ell>2$ put
\begin{equation}\label{cz}
 \prod_a G_\ell(b_a,x)^{z_a}
   =\sum_{j\ge0} c_{\ell,j}(\mathbf b)x^j,\qquad
 c_n(\mathbf b)=\prod_{\ell^j\parallel n}c_{\ell,j}(\mathbf b)
 \quad(n\text{ odd}).
\end{equation}
Use the logarithm zero at $x=0$ as in the proof of Lemma~\ref{strip}.
The coefficient of $x^j$ depends only on $\mathbf b\bmod\ell^{2j}$
by \eqref{G}, also after taking the powers. Thus
$c_n((\Delta_a(N))_a)$ has period dividing $n^2$.
Put
\[
 M_n=\sup_{\mathbf b}|c_n(\mathbf b)|,\qquad
 m_n=\E c_n\big((P_a(\mathbf t))_{a\in\A}\big).
\]
Here $m_n$ is multiplicative. The distinction between $M_n$ and $|m_n|$ is essential when we remove the truncation.
\begin{lemma}\label{majorant}
For any fixed $A>0$ and $\rho=\min(\epsilon/4,1/10)$,
\begin{equation}\label{coeffbounds}
 \sum_{\substack{n\le X^A\\2\nmid n}}\frac{M_n}{n}=X^{o(1)},\qquad
 \sum_{2\nmid n}\frac{|m_n|}{n^{1-\rho}}=X^{o(1)}.
\end{equation}
\end{lemma}
\begin{proof}
Cauchy's estimate for the logarithm in the proof of Lemma~\ref{strip} gives the coefficientwise majorant
\[
 \sum_{j\ge0}\sup_{\mathbf b}|c_{\ell,j}(\mathbf b)|\,u^j
 \le \exp\left(C_1B\frac{u}{1-5u/2}\right)
 \quad(0\le u<2/5).
\]
With $u=1/\ell$, multiplication up to $X^A$ gives at most $\exp(O_A(B\log\log X))=X^{o(1)}$.

For the second bound write $\sigma=1-\rho$, so that $3^{-\sigma}<2/5$.
The linear coefficient of the product in \eqref{cz} is
$\sum_a z_a b_{\ell,1}(b_a)$. We average this coefficient before taking
absolute values. At primes $\ell\le (2B)^{1/\sigma}$ the logarithm of the majorant product is $O_\rho(B^{1/\sigma})$ by summing $\ell^{-\sigma}$ even over all integers. At the remaining primes, $|m_\ell|\ll B/\ell$ by \eqref{linear}, and the terms of degree at least two contribute $O(B^2\ell^{-2\sigma})$ in the majorant. Even with $B/\ell$ replaced by $B/\sqrt\ell$, the sum of
$B\ell^{-1/2-\sigma}+B^2\ell^{-2\sigma}$ over this range is $O_\rho(B^{1/\sigma})$. Since $(1-\epsilon)/\sigma<1$, this proves \eqref{coeffbounds}.
\end{proof}

\begin{proof}[Proof of Theorem~\ref{thm:main}]
The factorization for fixed powers was proved after \eqref{linear}.
Use $Z=X^{1/100}$ and $J=\lfloor\log Z/\log 2\rfloor$ as before.
In \eqref{smooth} now take
$D_N(s)=\prod_{a\in\A}\mathcal L_{\Delta_a(N)}(s)^{z_a}$
and $c_n=c_n((\Delta_a(N))_a)$. Outside the union of the
exceptional sets in Lemma~\ref{strip}, we have
$|D_N(s)|\le\exp(O(BL^{\epsilon/2}))=X^{o(1)}$ on the same
rectangle. The powers at $s=1$ agree with the positive real
branches by continuity along the real axis. Since
$\sum_{2\nmid n}M_n/n^2\le\exp(O(B))$, the same contour shift
and truncation apply.

For the truncated factors at $2$ the term $j=0$ is at least
$2/3$ on admissible classes. Taking powers and multiplying
costs $O(Z^{-1}X^{o(1)})$ in the truncation error. Off these
classes assign the value one before taking powers. The periods
are unchanged. By \eqref{rough}, $\Re z_a\ge0$ and the first
bound in \eqref{coeffbounds}, the products being averaged,
both exact and truncated, are $X^{o(1)}$. Restoring excluded
levels and applying Lemma~\ref{period} therefore cost
$O((X^{-1/10}+X^{-\gamma_1})X^{o(1)})$.
Use the second bound in \eqref{coeffbounds} and
$1-e^{-u}\le u^\rho$ to remove the smoothing and cutoff at
cost $O(Z^{-\rho}X^{o(1)})$. As in Appendix~\ref{sec:sieve},
the remaining product gives \eqref{mixed}.
\end{proof}

With $\mathbf L_\ell=(\log Y_{a,\ell})_{a\in\A}$, the bounds
after \eqref{linear} read
\begin{equation}\label{small}
 \norm{\mathbf L_\ell}\ll_d \ell^{-1},\qquad
 \norm{\E\mathbf L_\ell}\ll_d \ell^{-2}.
\end{equation}

\subsection{Other lengths of the interval}
\begin{remark}\label{elementary}
For an elementary alternative truncate $\mu^2(n)=\sum_{d^2\mid n}\mu(d)$ at $D_0=X^{1/3}$. The main term is $Y/\zeta(2)+O(Y/D_0+D_0)$. For the tail write $n=kd^2$ with $k\ll X/D_0^2$. For each $k$ there are $O(1+Y/\sqrt{kX})$ candidate integers $d$, giving $O(X/D_0^2+Y/D_0)$ in total. Thus \eqref{sf} holds for $Y\ge X^{1/3+\epsilon}$ without a deep squarefree estimate. We may then use $X^{1/3+\epsilon/2}$ as the lower bound in
\eqref{auxlength}.\ifdefined\PaperOnly\else\ With this block length
in the proof of Theorem~\ref{trace} the discarded proportion is
$O(X^{-\epsilon/2})$.\fi
\end{remark}

\begin{remark}[An explicit exponent]\label{rem:explicit}
Pandey's explicit version \cite[Theorem 1.1]{PandeyExp} also allows the choice $\eta=1/400000$ in \eqref{window}, using \eqref{sf} directly in the range
\eqref{auxlength}. Indeed, with his parameter $1/90935$, that theorem counts squarefree integers with a power saving on intervals $[x,x+x^\alpha]$, $\alpha=1/5-1/90935$. Partition $I$ successively into such intervals, starting each at the endpoint of the preceding one. The last piece has length $O(X^\alpha)$, and the errors from endpoints total $O(YX^{-\alpha}+1)$. Both are power savings relative to $Y$ in \eqref{auxlength}, since $\alpha<1/5-2\eta$. This gives \eqref{sf} directly. More generally, every conclusion with the lower limit
\eqref{window} holds for
\[
 Y\ge X^{1/5-2/90935+\xi},\qquad 0<\xi\le 1/90935
\]
with $\xi$ fixed. Use the explicit squarefree estimate with parameter
$\xi/4$, and replace $1/5-2\eta$ by $1/5-2/90935+\xi/2$ in
\eqref{auxlength} and the subdivision argument. Both gaps between
successive exponents are positive. The qualitative assertion in
Theorem~\ref{thm:main} uses only \cite{Pandey}.
\end{remark}

\subsection{A density theorem and estimates for boxes}
In Theorem~\ref{thm:main} take purely imaginary exponents. The
resulting comparison of characteristic functions gives the following
estimates.

\begin{theorem}[Smooth density and discrepancy]\label{thm:density}
Under the hypotheses of Theorem~\ref{thm:main}, the law of $\W$ has a Schwartz density $g$ on $\R^d$, strictly positive on $(0,\infty)^d$ and zero off this orthant. Write $\U=(U_a(N))_{a\in\A}$. For $0<\epsilon<1$ and any fixed integer $b\ge1$,
\begin{equation}\label{poly}
 \sup_D\left|\Prob_I(\U\in D)-\Prob(\W\in D)\right|
 \ll_{\epsilon,b}(\log X)^{-1+\epsilon},
\end{equation}
where $D$ ranges over intersections of at most $b$ affine half-spaces. For axis-parallel boxes $B$ contained in a fixed compact subset of $(0,\infty)^d$, with shortest side at least $(\log X)^{-1+\epsilon}$, we have uniformly
\begin{equation}\label{local}
 \Prob_I(\U\in B)=(1+o(1))\int_B g(\mathbf x)\,\dd\mathbf x.
\end{equation}
\end{theorem}

The side-length condition in \eqref{local} applies to each coordinate. The volume can be much smaller than the error in \eqref{poly}.

\subsection{Smoothness and positivity}

We work first in logarithmic coordinates. For the family \eqref{def:Da} the only character sums needed
for regularity have degree at most two after removal of a square.

\begin{lemma}\label{isotropy}
For the family \eqref{def:Da} and all sufficiently large primes $\ell$,
\[
 \Cov(\ell\mathbf L_\ell)=I_d+O_\A(1/\ell)
\]
entrywise, with $I_d$ the identity matrix.
\end{lemma}
\begin{proof}
Let $\chi$ be the Legendre symbol at $\ell$. By \eqref{G} and \eqref{linear}, the $a$th coordinate of $\ell\mathbf L_\ell$ equals $\chi(P_a(t_\ell))+O(\ell^{-1})$ except on the event $\ell^2\mid P_a(t_\ell)$ of probability $O(\ell^{-2})$, and it is always bounded. A coordinate square has expectation $1+O(1/\ell)$. If $a\ne b$, at $t\ne0\bmod\ell$ the product of the two characters is
\[
 \chi\big((a^2t-4)(b^2t-4)\big).
\]
For $\ell$ large the complete sum over $t$ is $-1$ if $a,b>0$ and zero if one is zero. Indeed the two roots in the quadratic case are distinct and the leading coefficient is a square. The omitted residue and the conditioning on $\ell^2\nmid t_\ell$ change the normalized sum by $O(1/\ell)$. Now use \eqref{small}.
\end{proof}

\begin{prop}\label{schwartz}
The random vector $\mathbf S=\log\W$ has a strictly positive smooth density $f$ on $\R^d$. For every multi-index $\nu$ and every $A>0$,
\begin{equation}\label{fdecay}
 |\partial^\nu f(x)|\ll_{\nu,A,\A}\exp(-A\norm x_1).
\end{equation}
\end{prop}
\begin{proof}
For $\mathbf v\in\R^d$ tilt the probability measure by the density
$e^{\mathbf v\cdot\mathbf S}/\E e^{\mathbf v\cdot\mathbf S}$. The local vectors remain independent, with each law tilted by the corresponding local factor. This follows first for cylinder events and then by integrability of the product. For a large prime the local density ratio is $1+O_{\mathbf v,\A}(1/\ell)$. By Lemma~\ref{isotropy} the covariance of $\ell\mathbf L_\ell$ under the tilt thus has least eigenvalue at least $1/2$.

Let $R=\norm u_2$ be large. Choose $K$ so large that
$|u\cdot(\mathbf L_\ell-\mathbf L'_\ell)|\le1$ whenever $KR\le\ell\le2KR$, where the prime denotes an independent copy. For the tilted local characteristic function $\phi_{\ell,\mathbf v}$ this gives
\[
 1-|\phi_{\ell,\mathbf v}(u)|^2
 =\E_{\mathbf v}\big[1-\cos(u\cdot(\mathbf L_\ell-\mathbf L'_\ell))\big]
 \gg_{\A,\mathbf v} R^2/\ell^2 .
\]
Multiplying over the indicated primes and using the prime number theorem bounds the tilted characteristic function by
$\exp(-c_{\A,\mathbf v} R/\log R)$. Fourier inversion gives a smooth density with all derivatives bounded. In particular $e^{\mathbf v\cdot x}f(x)$ has this property for every fixed $\mathbf v$. Applying the product rule to recover $f$ and choosing the signs of $v_i=\pm A$ according to the orthant proves \eqref{fdecay}.

To prove positivity, partition the primes into two sets by the parity of their index in increasing order. Each set has divergent sum of reciprocals and satisfies the same lower bound, up to a constant, for the count in $[KR,2KR]$. Each partial random sum over one of the sets has a smooth density. We show it has full support. For a unit vector $u$ the variable $D=u\cdot(\ell\mathbf L_\ell)$ satisfies $|D|\le C_3$, $\E D=O(\ell^{-1/2})$ and $\E D^2\ge1/2$ for large $\ell$. Hence $\E D_+\ge(\E D^2/C_3+\E D)/2$ is bounded below. Some point $z$ in the support of $\ell\mathbf L_\ell$ satisfies $u\cdot z\ge c_3>0$ uniformly in $u$.

Fix a target and a radius $r>0$. Start sufficiently far out that every remaining random tail has second moment less than $r^2/16$, choosing arbitrary support points for the preceding finite sum. If the current residual $w$ has norm at least $r/2$, choose the next point using $u=w/\norm w_2$. Its subtraction gives
\[
 \norm{w-z/\ell}_2^2\le \norm w_2^2-c_3 r/\ell+C_3^2/\ell^2 .
\]
The residual must enter the ball of radius $r/2$ in finitely many steps. Small neighborhoods of the finitely many choices occur with positive probability. The independent remaining sum has positive probability of norm less than $r/3$. Thus every open ball has positive mass. Finally one half has a density positive on some open ball, while the other has full support. Their convolution is strictly positive at every point.
\end{proof}

On the positive orthant the density of $\W$ is $g(w)=f(\log w)/\prod_i w_i$. Equation \eqref{fdecay} applied after differentiation proves that extending by zero gives a Schwartz function. In particular, projections on unit vectors have uniformly bounded densities. This follows by integrating a fixed bound $C(1+\norm w_2)^{-d-1}$ over affine hyperplanes.

\subsection{Smoothing the empirical measure}
We prove the remaining assertions of Theorem~\ref{thm:density}. It suffices to consider $0<\epsilon<1$. Write $\mu_X$ for the law of $\log\U$ and $\nu$ for that of $\mathbf S$. Put $T=L^{1-\epsilon/4}$. We use \eqref{mixed} with $\epsilon/4$ throughout \eqref{auxlength}. The characteristic functions of $\mu_X$ and $\nu$ differ by $O(X^{-\delta})$ on $[-T,T]^d$. Take a nonnegative Schwartz probability density $K$ with Fourier transform supported in $[-1,1]^d$, obtained by squaring the absolute value of the inverse Fourier transform of a nonzero smooth function supported in $[-1/2,1/2]^d$ and normalizing. We use the Fourier kernel $e^{iu\cdot x}$. Put $K_T(x)=T^dK(Tx)$. Fourier inversion gives
\[
 \norm{(\mu_X-\nu)*K_T}_\infty\ll T^d X^{-\delta}.
\]
On the cube $[-L^2,L^2]^d$ we integrate this bound. Outside it we use $\|\log\U\|_\infty\ll L$ from
\eqref{rough}, the estimate
\eqref{fdecay} and the rapid decay of $K$. Thus the two smoothed laws have total variation distance $O_A(L^{-A})$ for every fixed $A>0$.

We may therefore couple $\U$ and $\W$ so that, with probability $1-O_A(L^{-A})$,
\begin{equation}\label{couple}
 \norm{\log\U-\log\W}_\infty\le 2L^{-1+\epsilon/2}.
\end{equation}
Indeed, couple the smoothed variables by the common part of their densities
and use the conditional distributions of the original variables given
their smoothed values. Each smoothing error has density $K_T$. By rapid
decay the probability that its norm exceeds $L^{-1+\epsilon/2}$ is
$O_A(L^{-A})$ for every fixed $A>0$.

By the finite moments of $\W$ we can also impose $\norm\W_\infty\le L^{\epsilon/4}$ with the same exceptional probability. Exponentiating \eqref{couple} now changes every linear functional with unit normal by $O_d(L^{-1+3\epsilon/4})$. The uniform projection bound and a union bound over the faces give \eqref{poly}.

For \eqref{local} use \eqref{couple} directly in logarithmic coordinates. Enlarge and shrink $\log B$ by $2L^{-1+\epsilon/2}$ at each face. In the fixed compact region the density $f$ is bounded above and bounded away from zero. The shortest side of $\log B$ is $\gg L^{-1+\epsilon}$, so the relative change of mass is $O(L^{-\epsilon/2})$. Taking $A>d+1$ makes the exceptional probability negligible relative to the mass of $B$. This proves Theorem~\ref{thm:density}.

\section{Trace distributions and the newform average}\label{sec:traces}
For the first result take $p\in[cX,CX]$ and $I\subset[cX,CX]$
as in Section~\ref{sec:reduction}. In \eqref{generaltrace} and
\eqref{Tmodel} the range of indices may vary with $N\in I$.

\begin{theorem}[Joint distribution of the traces]\label{trace}
Let $\K$ be a fixed finite set of positive even weights. Set
$\mathbf T_p(N)=(T_{k,p}(N))_{k\in\K}$ and
$\boldsymbol{\T}(y)=(\T_k(y))_{k\in\K}$, using the same local variables for all weights. Assume \eqref{window} with no sign condition on the discriminants. For every fixed polynomial $P$ in $|\K|$ variables, there is a $\delta_P>0$ such that
\begin{equation}\label{traceM}
 \E_I P(\mathbf T_p(N))=
   \frac1Y\int_I \E P(\boldsymbol{\T}(p/t))\,\dd t+O_P(X^{-\delta_P}).
\end{equation}
Uniformly over axis-parallel boxes $B\subset\R^{|\K|}$, including unbounded ones,
\begin{equation}\label{traceD}
 \Prob_I(\mathbf T_p(N)\in B)=
   \frac1Y\int_I \Prob(\boldsymbol{\T}(p/t)\in B)\,\dd t
    +O_\epsilon((\log X)^{-1+\epsilon}).
\end{equation}
\end{theorem}
\begin{proof}
Only $O_{c,C}(1)$ indices occur. We use the same $W_a$ for all
weights and put $b_{k,a}(y)=0$ for $a^2\ge4y$. On $[c/C,C/c]$ each
coefficient is bounded and H\"older continuous of exponent $1/2$.
Since $b_{k,0}(y)$ is bounded away from zero, the density of each
$\T_k(y)$ is uniformly bounded by Proposition~\ref{schwartz}
and the subsequent estimate for projections.

Divide $I$ at the points $4p/a^2$ it contains. None belongs to
$\mathcal S_p(I)$, since $a^2N=4p$ is impossible for odd $p\nmid N$.
Subdivide each resulting interval into intervals of length
$H=X^{1/5-2\eta}$, omitting a remainder of length less than $H$.
The omitted intervals have total length $O(H)$ and contribute
$O(X^{-\eta+o(1)})$ to the mean by \eqref{rough} and the finite
moments of $\W$. By \eqref{sf} we may give each complete interval
weight $H/Y$ with a power saving, since any fixed polynomial in
the traces is $O((\log X)^{O_P(1)})$ by \eqref{rough}.

On each complete interval $J$ with midpoint $t_J$ take
$\A=\{a\ge0:a^2<4p/t_J\}$. Replace $p/N$ in the coefficients and
the constant term by $y_J=p/t_J$. By \eqref{rough} the error in each
trace is
\[
 O\big((H/X)^{1/2}(\log X)^2+X^{-1}\big),
\]
including the omission of the term in $1/N$. For $\T_k$ the error
is $O((H/X)^{1/2})$ in each fixed $L^r$ norm, $1\le r<\infty$.
Expand the polynomial at $y_J$ and apply \eqref{mixed} on $J$.
There are only finitely many possible $\A$ and the coefficients
are bounded. The preceding estimates now give \eqref{traceM}.

The inverse image of a box under the affine map at $y_J$ is an
intersection of at most $2|\K|$ half-spaces. Apply \eqref{poly}
on $J$, moving each face inwards and outwards by the error just
estimated for $T_{k,p}$. The bounded densities of the $\T_k(y_J)$
bound the change in measure. For $t\in J$ the probability that
$|\T_k(p/t)-\T_k(y_J)|>(H/X)^{1/4}$ is $O((H/X)^{1/4})$ by the
first moment estimate. Applying the density bound once more and
averaging over the intervals $J$ gives \eqref{traceD}.
\end{proof}

For $I=(X,X+Y]$ with $Y=o(X)$ and $p/X\to y>0$, the limiting
distribution is that of $\boldsymbol{\T}(y)$ by continuity.
For $I=(p,4p)$ it is that of $\boldsymbol{\T}(1/S)$ with $S$
independent and uniform on $(1,4)$. The ratio must therefore
remain variable on this interval. If $Y\le X^{1-\epsilon_0}$
for fixed $\epsilon_0>0$, we may replace the integral means in
both estimates by the values at $p/X$, decreasing $\delta_P$ if
necessary. The preceding estimates apply with $Y$ in place of $H$.

\begin{cor}[The joint density in the first $r$ even weights]\label{rank}
Fix $y>0$ and let $r=\#\{a\in\Z_{\ge0}:a^2<4y\}$. The vector
$(\T_2(y),\T_4(y),\ldots,\T_{2r}(y))$ has a smooth density, strictly positive on the image of the open positive orthant under the affine map \eqref{Tmodel}. Every higher even-weight trace in the limit is an affine function of these $r$ coordinates.
\end{cor}
\begin{proof}
After nonzero row and column scalings the linear part is the matrix of values of $\mathscr U_{2j}(\sqrt x)$, $0\le j<r$, at the distinct points $x=a^2/(4y)$. For the column $a=0$ one uses the value of the polynomial at zero. The polynomials have degrees $j$ and nonzero leading coefficients. Invertibility follows from the Vandermonde determinant. Apply Theorem~\ref{thm:density} and then solve for the $W_a$.
\end{proof}

\subsection{Changing from levels to newforms}

For fixed even $k\ge2$ put
\begin{equation}\label{mk}
 \mathcal M_k(y)=\frac{12}{(k-1)c_{\rm sf}}\E\T_k(y).
\end{equation}
The expectation is explicit since $\mu_a=\mu_1\nu(a)$ for $a\ge1$
by \eqref{nu} and \eqref{globalk}.

\begin{theorem}[Newform counting measure]\label{newformmean}
Suppose $p\asymp X$, $I=(X,X+Y]$ and
$X^{1/5-\eta}\le Y\le X^{1-\epsilon_0}$ for fixed $\epsilon_0>0$.
With the outer sums taken over squarefree levels in $I$,
\begin{equation}\label{newformlimit}
 \frac{\displaystyle\sum_N\sum_{f\in\mathcal B_k^\new(N)}
    \ee(f)p^{1-k/2}a_p(f)}
      {\displaystyle\sum_N|\mathcal B_k^\new(N)|}
 =\mathcal M_k(p/X)+O(X^{-\delta})
\end{equation}
for some $\delta>0$. One may omit the levels divisible by $p$ in
both sums. The estimate is uniform also when $p/X$ is near a point $y_m$.
The same estimate holds for $1/8\le p/X\le X^{2\rho}$ with
$\rho,\delta>0$ as in Proposition~\ref{growing}, decreasing them
if necessary while keeping $4\rho<\delta$.
\end{theorem}

\begin{proof}[Proof of Theorem~\ref{newformmean}]
By \eqref{meanlevel} and $N/X=1+O(X^{-\epsilon_0})$,
the denominator of \eqref{newformlimit} with $p\nmid N$,
divided by $X|\mathcal S_p(I)|$, is
$(k-1)c_{\rm sf}/12+O(X^{-\delta})$. The numerator with the same
division is $\E_I((N/X)T_{k,p}(N))$. By \eqref{rough} and
Theorem~\ref{trace} this is $\E\T_k(p/X)+O(X^{-\delta})$ after
decreasing $\delta$. For the omitted $O(1)$ levels we have $p\parallel N$,
so $|a_p(f)|=p^{k/2-1}$ by newform theory \cite{AL}. Their total
cost in either normalized sum is $O(1/Y)$. This proves the assertion for $p\asymp X$.

For the larger range use \eqref{growcov} for the first moment.
The factor $N/X$ costs
$O_k((1+p/X)X^{-\epsilon_0}\log^2 X)$. The denominator retains its
power saving $O_k(X^{-\delta_1})$ since $p\ge X/8$. Its contribution
to the error in the quotient is $O_k((1+p/X)X^{-\delta_1})$.
The omitted levels still cost $O_k(1/Y)$. These estimates and
the proof of Proposition~\ref{growing} allow a common choice of
$\rho,\delta$ with $4\rho<\delta$.
\end{proof}

For $p\asymp X$ the inequalities in \cite[Theorem~1]{Zub} and
\cite[Theorem~1.1]{NRWX} allow lengths $Y\sim X^\theta$ for fixed
$9/13<\theta<1$. Theorem~\ref{newformmean} gives the same first moment
on shorter intervals in this range of $p$. The theorem of Zubrilina
also treats growing $p/X$.

To make the comparison with \cite[Theorem~1]{Zub} explicit, the three
constants multiplying, respectively, the positive-index sum with
$\nu(a)$, the zero-index term, and the weight-two subtraction, after
removal of the common factor $1/(k-1)$ and the indicated signs, are
\begin{align*}
 \frac{12\mu_1}{\pi c_{\rm sf}}
 &=2\pi\prod_q\frac{q^4-2q^2-q+1}{q^4-2q^2+q},\\
 \frac{12\mu_0}{\pi c_{\rm sf}}
 &=2\pi\prod_q\frac{q^3+q^2-1}{q(q^2+q-1)},&
 \frac{12}{c_{\rm sf}}&=12\prod_q\frac{q(q+1)}{q^2+q-1}.
\end{align*}
These identities follow directly from \eqref{AB} and the values at
$2$ on extracting $\zeta(2)$. The factor $\mathscr U_{k-2}$ remains
in each positive-index summand for all weights.

\section{Quantiles of the limiting trace}\label{sec:multi}
\subsection{Weight two}\label{sec:threshold}
At every $y_m$ the square-root coefficients of the variance and
of each fixed interior quantile of \eqref{Tdef} have opposite signs.

\begin{theorem}[Limiting distribution and quantiles]\label{thm:introtrace}
Suppose $I=(X,X+Y]$ satisfies \eqref{window}, $Y=o(X)$ and $p/X\to y>0$. Then $T_{2,p}(N)$ converges in law and in every nonnegative integral moment to $\T_2(y)$. This law has a smooth density, positive on $(-y,\infty)$. Write $Q_\tau(y)$ for its $\tau$-quantile, $0<\tau<1$. At each $y_m=m^2/4$, $m\ge1$, as $h\downarrow0$,
\begin{align}
 Q_\tau(y_m+h)-Q_\tau(y_m)
 &=\frac{2}{\pi}\E\big[W_m\mid \T_2(y_m)=Q_\tau(y_m)\big]\sqrt h+O_{m,\tau}(h).
 \label{quantintro}
\end{align}
The conditional mean is defined by the continuous densities and is strictly positive.

\end{theorem}

The convergence assertion follows from Theorem~\ref{trace}.
Fix $m\ge1$, write $y_m=m^2/4$ and put $T_*=\T_2(y_m)$. Let $g_m(x,w)$ denote the joint density of $(T_*,W_m)$. This is a Schwartz function by linear projection of the density for $W_0,\ldots,W_m$, and is strictly positive for $x>-y_m$ and $w>0$. Indeed, at every such point the fiber meets the open positive orthant. The same reasoning gives the asserted positivity of the one-dimensional density of $\T_2(y)$ for every $y>0$.

\subsection{The square-root term in the quantile}
Let $F(y,x)=\Prob(\T_2(y)\le x)$ and $f_*(x)=\int g_m(x,w)\,\dd w$. Put $s=\sqrt{y-y_m}$. For small $s\ge0$,
\[
 \T_2(y_m+s^2)=
 \sum_{a=0}^{m-1} b_{2,a}(y_m+s^2)W_a-y_m-s^2+\frac{2s}{\pi}W_m .
\]
The right-hand side defines a smooth family of affine maps also for negative $s$. To differentiate its distribution function, solve the defining inequality for $W_0$, whose coefficient stays positive. Integrate the joint density first in $W_0$ up to this moving bound. Each derivative is dominated on compact parameter sets by rapid decay in the remaining coordinates, since the derivatives of the bound have at most linear growth in them. At $s=0$ only the coefficient of $W_m$ has a nonzero first derivative. Changing from $W_0$ to $T_*$ yields
\begin{equation}\label{Fshift}
 F(y_m+s^2,x)= F(y_m,x)-\frac{2s}{\pi}\int_0^\infty w g_m(x,w)\,\dd w+O(s^2),
\end{equation}
locally uniformly in $x$. For $q=Q_\tau(y_m)$ the implicit function theorem applies because $f_*(q)>0$. It gives \eqref{quantintro}, with
\[
 \E[W_m\mid T_*=q]=\frac{\int_0^\infty w g_m(q,w)\,\dd w}{f_*(q)}>0.
\]
Denote the coefficient of $\sqrt h$ in \eqref{quantintro} by
$v_{m,\tau}$. Integration over the quantiles gives
\begin{equation}\label{velocity}
 2\int_0^1\big(Q_\tau(y_m)-\E T_*\big)v_{m,\tau}\,\dd\tau
   =\frac4\pi\Cov(T_*,W_m)=V_m<0 .
\end{equation}
Indeed $Q_\tau(y_m)$ has the law of $T_*$ for uniform $\tau$.
Conditioning on $T_*$ gives the first equality, with absolute
convergence by Cauchy--Schwarz. The second equality is
\eqref{enters}, and the sign follows from \eqref{allvar}.
Thus all the quantiles rise, but their coefficients $v_{m,\tau}$
cannot be nondecreasing in $\tau$. Otherwise their covariance with
the increasing function $Q_\tau(y_m)$ would be nonnegative.

On the left the term in $W_m$ is absent and the same argument gives
a change of $O(|y-y_m|)$. Each interior quantile is smooth in $y$
between consecutive points $y_m$ and also for $0<y<1/4$.

For $Y$ satisfying \eqref{window} and $Y\le X^{1-\epsilon_0}$, let
$\widehat Q_\tau$ be the lower $\tau$-quantile over the levels in
$(X,X+Y]$. Near a fixed $y_m$ the limiting density at the quantile
is bounded away from zero uniformly for $\tau$ in compact subsets
of $(0,1)$. Applying \eqref{traceD} with $y=p/X$ gives
\[
 \widehat Q_\tau=Q_\tau(p/X)+O_\epsilon((\log X)^{-1+\epsilon}).
\]
Thus if $h=p/X-y_m\downarrow0$ and $h\ge(\log X)^{-2+\epsilon_1}$ for a fixed $\epsilon_1>0$, choosing $\epsilon<\epsilon_1/2$ gives \eqref{quantintro} with $\widehat Q_\tau$ in place of $Q_\tau(y_m+h)$ and remainder $o(\sqrt h)$.

\subsection{Other weights}
Let $Q_{k,\tau}$ denote the $\tau$-quantile of $\T_k$. For $0<\tau<1$,
\[
 Q_{k,\tau}(y_m+h)-Q_{k,\tau}(y_m)
 =\frac{2\lambda_k}{\pi}
 \E[W_m\mid\T_k(y_m)=Q_{k,\tau}(y_m)]\sqrt h+O_{k,m,\tau}(h).
\]
The affine map for $\T_k(y_m)$ takes the open positive orthant
onto an open interval, possibly the whole line. The density of
$\T_k(y_m)$ is positive there, and the joint density with $W_m$ is positive on the product
of that interval with $(0,\infty)$. Since $b_{k,0}(y)>0$ the proof
of \eqref{Fshift} applies, with the derivative multiplied by $\lambda_k$.
Thus the coefficient of $\sqrt h$ is positive for $k\equiv2\bmod4$
and negative for $4\mid k$.

\section{A comparison theorem for polynomial families}\label{sec:poly}
We isolate the hypotheses on the discriminants. In this section and in
the proof of the comparison, let $0<\vartheta<1$, $X^\vartheta\le Y\ll X$
and assume \eqref{sf} for the intervals $I\subset[cX,CX]$ considered.
We average over squarefree $N\in I$, allowing $O(1)$ omissions.
Write $D_{i,X}\in\Z[t]$, $1\le i\le d$, for polynomials which may
depend on other parameters. Let $P_i\in\Z[t]$ be fixed. We impose
the following conditions, with fixed $A_0,\lambda_0>0$.
\begin{enumerate}
\item For each such $N$, every $D_{i,X}(N)$ is a negative discriminant of
absolute value at most $X^{A_0}$. For each $i$, the fundamental part of
$D_{i,X}(N)$ takes any given value at most $O(YX^{-\lambda_0})$ times.
\item For every prime $q\le X^{\vartheta/2}$ there are units
$u_q,v_{i,q}\in\Z_q^\times$ such that
\begin{equation}\label{compat}
 D_{i,X}(u_q t)=v_{i,q}^2P_i(t)\qquad(t\in\Z_q).
\end{equation}
The same $u_q$ works for all $i$. Also $P_i(t)\equiv0,1\bmod4$
for $t\in\Z_2\setminus4\Z_2$.
\item Each $P_i$ has a root of odd multiplicity over $\overline{\mathbb Q}$.
\end{enumerate}

\begin{theorem}[Polynomial families]\label{polytheorem}
Under these conditions, Theorem~\ref{thm:main}, with the length
hypothesis replaced by the one above, holds for
\[
 U_i(N)=\Hh(D_{i,X}(N)),\qquad
 W_i=\prod_q F_q(P_i(t_q)).
\]
If, in addition, $P_iP_j$ has a root of odd multiplicity for $i\ne j$,
then all the density and discrepancy assertions of
Theorem~\ref{thm:density} hold. The constants may depend on the fixed
polynomials, the exponents in the hypotheses and the constants in the
counting and multiplicity bounds.
\end{theorem}

Here are two observations used in the proof.
First, the proof of Lemma~\ref{period} works with period at most
$X^{\vartheta/2}$ and $D=X^{\vartheta/10}$, since the completion error is then
$O(X^{-3\vartheta/10})$. Second, for large odd $q$, with $\chi$ the
quadratic character modulo $q$,
\begin{align}
 \E b_{q,1}(P_i(t_q))&\ll q^{-1/2},\label{polyfirst}\\
 \E\chi(P_i(t_q)P_j(t_q))&\ll q^{-1/2}\quad(i\ne j)
       \label{polysecond}
\end{align}
under the respective nonsquare assumptions. Indeed, the squarefree
part of each relevant polynomial remains nonconstant and squarefree
outside finitely many primes, by factoring over $\mathbb Q$ and
excluding the primes dividing the leading coefficients, discriminants
and resultants of the distinct factors. The Weil bound for a quadratic
character sum \cite[Theorem~5.41]{LN} now applies. Conditioning away
from $q^2\Z_q$ changes the normalized sum by $O(q^{-2})$ and the
event $q^2\mid P_i(t_q)$ has probability $O(1/q)$ by reduction
modulo $q$. This also gives $\E\chi(P_i(t_q))^2=1+O(1/q)$.
Thus \eqref{small} holds with $O(q^{-3/2})$ for the mean, which
suffices for the convergence argument in Appendix~\ref{sec:sieve}.

\begin{proof}[Moment assertion of Theorem~\ref{polytheorem}]
In the proof of Theorem~\ref{thm:main} replace $\Delta_a$ by
$D_{i,X}$ and take $Z=X^{\vartheta/20}$. The bounds in
\eqref{rough} now hold with $X^{-A_0/2}$ on the left and a
constant depending on $A_0$ on the right. In the proof of
Lemma~\ref{strip} take $Q=X^{A_0+1}$ and
$12(A_0+1)\xi<\lambda_0/2$. By (i) the exceptional set has size
$\ll YX^{-\lambda_0+12(A_0+1)\xi}(\log X)^{O(1)}
\ll YX^{-\lambda_0/2}$. In Lemma~\ref{majorant} use
\eqref{polyfirst} for the linear coefficient, giving exactly
$|m_q|\ll B/\sqrt q$. All remaining coefficient bounds apply to
arbitrary local arguments. The truncated series still has period
dividing $2^{2J+3}n^2\le X^{\vartheta/2}$. Use the periodic estimate
above with the units $u_q$ at these primes. By \eqref{compat}
the factors $v_{i,q}^2$ leave the coefficients unchanged. The
condition at $2$ ensures that the logarithms of the truncated
positive factors are defined both for these integers $N$ and on
the support of the local measure. All errors in the proof of \eqref{mixed} are therefore
power savings under the present hypotheses.
\end{proof}

\begin{proof}[Density and discrepancy in Theorem~\ref{polytheorem}]
For the pairwise hypothesis use \eqref{polyfirst} and \eqref{polysecond}
in the calculation of Lemma~\ref{isotropy}. The exceptional event
$q^2\mid P_i(t_q)$ has probability $O(1/q)$, and $q\log F_q$ is bounded
for large $q$. Thus the covariance matrix is $I_d+O(q^{-1/2})$,
and the mean of $q\mathbf L_q$ is $O(q^{-1/2})$.
These are the estimates needed for the lower bound on the least
eigenvalue and for the support argument in Proposition~\ref{schwartz}.
The proof of that proposition and the smoothing argument of
\S\ref{sec:density} now apply, with $X^{A_0}$ as height
bound and the moment estimate just proved.
\end{proof}

\begin{cor}[A family of arbitrary even degree]\label{higherdegree}
Let $r\ge1$ be fixed and let $c_1,\ldots,c_d$ be distinct positive
integers. Suppose $p\asymp X$ and $I$ satisfies \eqref{window}. For
$N\in\mathcal S_p(I)$ the conclusions of
Theorems~\ref{thm:main} and \ref{thm:density} hold with
\[
 D_{i,X}(N)=-4N(N^{2r-1}+c_i p^{2r-1}),
 \qquad P_i(t)=-4t(t^{2r-1}+c_i).
\]
\end{cor}
\begin{proof}
Take $u_q=p$ and $v_{i,q}=p^r$ for the primes in \eqref{compat}.
Every prime dividing $N$ outside $2c_i$ divides $D_{i,X}(N)$ exactly
once. For a given fundamental part $D$ there are at most
$\tau(2c_i)\tau(|D|)$ choices of $N$. The nonzero roots of the $P_i$
are simple and disjoint between different indices.
\end{proof}

\section{Differentiability at \texorpdfstring{$y_m$}{ym}}
For a linear combination of traces we relate differentiability of
the variance to the order of vanishing of $\sum_k t_kR_k$ at $1$.

\begin{cor}\label{orders}
Let $T(y)=\sum_k t_k\T_k(y)$ be a nontrivial finite real linear
combination of traces of distinct even weights. Let $r$ be the multiplicity
of $1$ as a root of $P(z)=\sum_k t_k R_k(z)$, taking $r=0$ if
$P(1)\ne0$. At every $y_m$ the variance of $T$ is $C^r$ and fails
to be $C^{2r+1}$. Except at finitely many $y_m$ it fails to be
$C^{r+1}$.
\end{cor}
\begin{proof}
The polynomials have distinct degrees, so $P\ne0$. Let $T_0(h)$
denote the sum over indices less than $m$, including the nonrandom
term, continued analytically from the left. For $h>0$ small,
\[
 T(y_m+h)=T_0(h)+h^{r+1/2}A_m(h) W_m,\qquad
 A_m(h)=\frac{2}{\pi h^r}P\left(\frac{m}{\sqrt{m^2+4h}}\right).
\]
The function $A_m$ is analytic at zero, with
$A_m(0)=(2/\pi)(-2/m^2)^r P^{(r)}(1)/r!\ne0$. Consequently the
difference from the left analytic continuation of the variance is
\begin{equation}\label{fullcusp}
 2h^{r+1/2}A_m(h)\Cov(T_0(h),W_m)
      +h^{2r+1}A_m(h)^2K(m,m).
\end{equation}
The first series has only half-integral powers and the second has a
strictly positive coefficient at $h^{2r+1}$. This gives the first
assertion for every $m$.

For the second assertion, $\pi\Cov(T_0(0),W_m)$ is the sum
in Lemma~\ref{isolatedprime} by \eqref{freeRow}. Hence the
coefficient of $h^{r+1/2}$ in \eqref{fullcusp} is nonzero for
all sufficiently large $m$.
\end{proof}

\section{The distribution of the coefficients}\label{sec:means}

The uniform sign and size estimates leave room for variation with
the prime divisors of $m$. We give the distribution of $V_m/\sqrt m$
and describe the change in its mean on imposing divisibility
conditions. We use \eqref{vasy} and the series \eqref{profile}.

\begin{theorem}[Distribution of the coefficients]\label{introlaw}
The numbers $V_m/\sqrt m$ have a limiting distribution with a smooth
density of compact support in $(-\infty,0)$. The same holds under
any fixed condition $\gcd(m,l)=g$, $g\mid l$. With the conditions
at other primes held fixed, the mean decreases strictly on passing
from $q\nmid m$ to $q\mid m$ at any prime $q$, and again from
$2\parallel m$ to $4\mid m$. No other increase of a positive
valuation changes the mean.
\end{theorem}

\subsection{The mean under a divisibility condition}
Equip $\widehat{\Z}=\prod_q\Z_q$ with Haar probability measure.
For $g\mid l$ let $\Omega_{l,g}$ be the clopen subset given by
$\gcd(m,l)=g$ and let $\E_{l,g}$ denote normalized integration on this set.
Here the greatest common divisor depends only on the residue modulo $l$.

\begin{theorem}[Mean of the variance coefficients]\label{thm:variance}
As $m$ runs through the positive integers with $\gcd(m,l)=g$,
$V_m/\sqrt m$ has the limiting law of $\mathcal V$ on $\Omega_{l,g}$,
with convergence of all moments. Uniformly in $l$ and $g$,
\begin{equation}\label{meanv}
 \E_{l,g}\mathcal V\le -\frac{1}{250\pi^2} \qquad(g\mid l).
\end{equation}
More precisely, let $\mathcal I$ be any interval of $H\ge l$
consecutive positive integers and $\mathcal I_{l,g}=\{m\in\mathcal I:
\gcd(m,l)=g\}$. Uniformly in these parameters,
\begin{equation}\label{blockmean}
 \frac1{|\mathcal I_{l,g}|}\sum_{m\in\mathcal I_{l,g}}\frac{V_m}{\sqrt m}
 =\E_{l,g}\mathcal V+O\left(\sqrt{l/H}\,\log^2(2H/l)\right).
\end{equation}
\end{theorem}

The bound \eqref{meanv} follows from \eqref{profsign}. We give a
product formula which proves strict negativity independently and
permits comparison of the means. The local condition on $b$ at a prime $q$
in $\Omega_{l,g}$ is unrestricted, a fixed valuation, or a lower
bound on the valuation. It is invariant under multiplication by units.
Use $\langle\cdot\rangle_q$ for its conditional average.
All such local conditions remain independent, since only finitely
many coordinates have been restricted. Set
\begin{align*}
 L_{q,0}=L^0_{q,0}&=\langle M_q(b)\rangle_q,\\
 L_{q,j}&=\langle e(ub/q^j)H_{q,j}(u,b)\rangle_q,\qquad
 L^0_{q,j}=\langle e(ub/q^j)H^0_{q,j}(u,b)\rangle_q
 \qquad(j\ge1).
\end{align*}
These numbers are real and independent of the unit $u$.
Define
\begin{equation}\label{localenergy}
 B_q^*=L_{q,0}+(1-q^{-3/2})\sum_{j\ge1}q^{3j/2} L_{q,j},
 \qquad B_q^0=L^0_{q,0}+(1-q^{-3/2})\sum_{j\ge1}q^{3j/2} L^0_{q,j}.
\end{equation}
We claim the exact identity
\begin{equation}\label{meanprod}
 \E_{l,g}\mathcal V=-\frac{\sqrt2\,\zeta(3/2)}{\pi^3}
                 \left(\prod_q B_q^*-\prod_q B_q^0\right).
\end{equation}
To see this, condition separately on each prime in \eqref{profile}.
For $q^j\parallel d$ the local numerator of the character $n/d$
is $n(d/q^j)^{-1}\bmod q^j$. The conditional integral removes this
dependence. Summing $n^{-3/2}$ with $(n,d)=1$ gives
$\zeta(3/2)\prod_{q\mid d}(1-q^{-3/2})$. The $d=1$ terms cancel
because the two constant terms coincide prime by prime. Taking the real
part contributes $\cos(3\pi/4)$. All products and rearrangements converge
absolutely by the bounds of Lemma~\ref{fourierrow}.

Here is the local comparison which determines the sign. We may further
condition on a fixed valuation, then average. For odd $q$ and $q\mid b$,
\[
 L_{q,1}-L^0_{q,1}
    =\frac{D_q-C_q-A_q(A_q-B_q)}{q}>0 ,
\]
by the two local signs. All higher terms vanish. For $q\nmid b$
the average of $e(ub/q^j)$ is $-1/(q-1)$ for $j=1$ and zero
thereafter. Thus
\begin{align*}
 L_{q,1}-L^0_{q,1}
 &=\frac{1}{q-1}\left(
 \frac{(q-2)R^3}{q^3}
 -\frac{C_q-G_q-B_q(A_q-B_q)}{q}\right),\\
 L_{q,j}-L^0_{q,j}&=R^3q^{-3j}\qquad(j\ge2).
\end{align*}
The first difference is positive. Indeed
$C_q-G_q-B_q(A_q-B_q)=q^2(q^3+q^2-1)/(q^2-1)^4$.
Thus after clearing denominators the
required inequality is
\[
 (q-2)q^2(q^2-1)>q^3+q^2-1,
\]
which holds already for $q=3$.

At $2$ the difference for $j=1$ is $2/81$ for either parity.
For $j=2$ it is $1/27$ for even $b$ and zero for odd $b$.
For $j\ge3$ all differences are nonnegative, since
for $4\mid b$ the only possible phase cancels, and for $v_2(b)=1$
the factor obtained by multiplying the cosine in \eqref{twohat} by
the character has real part $\cos^2(2\pi ub/2^j)$.
Consequently $B_q^*>B_q^0$ for every prime.
For positivity of the latter, the least possible value is bounded below by
\[
 B_q^0\ \ge\ \min(A_q,B_q)
 \left(1-\frac{(q^{3/2}-1)(A_q-B_q)}{q(q-1)}\right)>0 .
\]
The bracket uses the unit case, and the nonunit case contributes
a positive correction. The bounds $B_q^0=1+O(q^{-3/2})$ and
$B_q^*=1+O(q^{-3/2})$ are uniform in the conditioning.
Hence $\prod_{q>2}B_q^0$ is bounded below by an absolute positive
constant. The gap at $2$ alone thus bounds the mean away from zero
on the negative side, without the verification in Appendix~\ref{sec:num}.

\subsection{Dependence of the mean on the prime divisors}
The comparison in \eqref{meanprod} also determines which local
conditions make the mean more negative. The following statement
refers to the means of $V_m/\sqrt m$.
\begin{cor}\label{meanorder}
Prescribe any finite collection of conditions on valuations at other
primes, each fixing a valuation or giving a lower bound for it.
At an odd prime $q$ the limiting mean is strictly smaller on
$q\mid m$ than on $q\nmid m$, and is unchanged by specifying the
positive valuation further. At $2$ the means strictly increase in
the order
\[
 4\mid m,\qquad m\equiv2\pmod4,\qquad m\ \text{odd}.
\]
All valuations at least two give the same mean at this prime.
In particular, for fixed $l$ and $g_1\mid g_2\mid l$,
\[
 \E_{l,g_2}\mathcal V\le \E_{l,g_1}\mathcal V,
\]
with equality precisely when $\gcd(g_1,4)=\gcd(g_2,4)$ and the
odd prime divisors of $g_1$ and $g_2$ are the same.
\end{cor}
\begin{proof}
Write $\Delta_q=B_q^*-B_q^0$. In the difference of products in
\eqref{meanprod}, the dependence on the condition at $q$ is
\[
 \Delta_q\prod_{r\ne q}B_r^*
   + B_q^0\left(\prod_{r\ne q}B_r^*-\prod_{r\ne q}B_r^0\right).
\]
Both multipliers are positive. The unit and nonunit formulas for
$L^0_{q,1}$ show that $B_q^0$ increases strictly on passing from
units to nonunits. It depends only on that distinction.

For odd $q$ set $s=q^{-3/2}$. On nonunits the gap equals
\[
 (1-s)sR^3(2-A_q/R)>(1-s)sR^3 ,
\]
since $A_q<R$. On units the formulas above give a strict upper bound
\[
 (1-s)sR^3\frac{q-2}{q-1}+s^2R^3 <(1-s)sR^3 ,
\]
the last inequality being equivalent to $qs<1$. The nonunit
factors have no dependence on a higher valuation.

At $2$ put $s=2^{-3/2}$. The first contribution to $\Delta_2$
is $(1-s)2^{3/2}(2/81)$ for both parities. Only even $b$ have
the additional contribution $(1-s)8/27$ at level two. For
$4\mid b$ the sum at higher levels is $(1-s)2^{9/2}/108$.
For $v_2(b)=1$, the cosine in \eqref{twohat} vanishes at level
three and its square has average $1/2$ at each higher level.
The remaining sum in this case is
\[
 (1-s)\sum_{j\ge4} 2^{3j/2}\,8^{4-j}/864
 =64/864 < (1-s)2^{9/2}/108 .
\]
This proves the ordering and the equality criterion, including
lower bounds on valuations by averaging.
\end{proof}

\subsection{Averages over intervals of indices}
Equidistribution on $\Omega_{l,g}$ and \eqref{vasy} prove the
assertion on limiting laws and moments, since the normalized
coefficients are bounded. For the first moment we give a quantitative
argument uniform in the initial point and the modulus.

Consider $J$ consecutive positive terms in one arithmetic progression
of common difference $l$. Compare their average with conditional Haar
measure in that residue class. For either product contributing to
$\widehat K_m(n/d)$ the factors at primes dividing $d$ depend only
on $m\bmod d$ by \eqref{localhat} and \eqref{twohat}. Their product
has modulus at most $A(d)d^{-3}$. The factor $e(nm/d)$ has the same period. The product of the remaining constant terms is
\[
 \prod_{q\nmid d}M_q(m)=\Big(\prod_{q\nmid d}B_q\Big)
   \sum_{\substack{r\mid m\\(r,d)=1}}\rho(r),\qquad
 \rho(r)=\mu^2(r)\prod_{q\mid r}(\nu(q)-1),
 \qquad\sum_{r\ge1}\rho(r)<\infty .
\]
For any fixed residue of $m$ modulo $d$ and the condition $r\mid m$,
the progression parameter belongs to at most one residue class
modulo $[r,d]/\gcd(l,[r,d])$. Its empirical frequency differs from the conditional Haar probability
by at most $1/J$. Sum over the $d$ residues and $r$, or use
the trivial bound if $d>J$. The error in averaging \eqref{profile}
is therefore
\[
 \ll\sum_{d\ge2} A(d)d^{-3/2}\min(1,d/J)
 \ll J^{-1/2}\log^2(2J).
\]
By \eqref{vasy} the same estimate holds for $V_m/\sqrt m$.
Indeed $\log^2(2t)/\sqrt t$ is eventually decreasing, and the
$j$th positive term is at least $j$.

In an interval of $H\ge l$ consecutive integers, each class modulo
$l$ occurs $H/l+O(1)$ times. Averaging over the classes with
greatest common divisor $g$ gives \eqref{blockmean}, with the
discrepancy between their relative weights contributing $O(l/H)$.
This proves Theorem~\ref{thm:variance}.

\subsection{A smooth density}\label{sec:profilelaw}
To prove smoothness of the limiting density in
Theorem~\ref{thm:variance} we need cancellation in the index $m$.

\begin{theorem}[Distribution of the normalized coefficients]\label{profilelaw}
Fix $g\mid l$. On $\Omega_{l,g}$ the variable $\mathcal V$ has
a compactly supported $C^\infty$ probability density $f_{l,g}$.
Its characteristic function satisfies, for $|t|\ge2$,
\begin{equation}\label{profiledecay}
 \left|\E_{l,g}\exp(it\mathcal V)\right|
 \ll_l \exp\left(-c\frac{|t|^{2/3}}{\log(2+|t|)}\right)
\end{equation}
with an absolute $c>0$. In the notation of \eqref{blockmean}, for
every $\epsilon>0$,
\begin{equation}\label{profdisc}
 \sup_{z\in\R}\left|
 \frac{\#\{m\in\mathcal I_{l,g}:V_m\le z\sqrt m\}}{|\mathcal I_{l,g}|}
 -\int_{-\infty}^z f_{l,g}(v)\,\dd v\right|
 \ll_{l,\epsilon}(\log(2H))^{-3/2+\epsilon}.
\end{equation}
The same statements hold with any fixed residue class modulo $l$
and its conditional density in place of the condition $\gcd(m,l)=g$ and $f_{l,g}$.
\end{theorem}

In all these cases the support is contained in
$\mathcal V(\widehat{\Z})\subset(-\infty,-1/(250\pi^2)]$
by \eqref{profsign}.

The proof selects primes of size $|t|^{2/3}$. At each selected prime $q$ the
Fourier coefficient of frequency $2/q$ in the index survives the
subtraction of the product of the means. We use this fact to control
the characteristic function even in the presence of terms involving
several selected primes.

For fixed $a$, the local factors within each product in \eqref{globalk} are
independent under Haar measure in the index. In \eqref{profile},
however, the numerators in the local characters depend on the
whole denominator. We keep these numerators in the calculation.

\subsection{Separating a set of primes}
Fix a finite set $\mathcal P$ of large odd primes not dividing $l$.
Condition on the coordinates $b_r$ of $b\in\widehat{\Z}$ at all
$r\notin\mathcal P$. Under the conditions in Theorem~\ref{profilelaw}
the remaining coordinates are independent and uniform. There is an
expansion into real functions
\begin{equation}\label{decomp}
 \mathcal V(b)=\sum_{S\subseteq\mathcal P} Z_S((b_q)_{q\in S}),
 \qquad
 \|Z_S\|_\infty\le C_3\prod_{q\in S}(C_4 q^{-3/2})
\end{equation}
with absolute constants, uniformly in the outside coordinates.
The functions here may have nonzero mean.

To obtain the expansion, write the factor
$e(nb/d)\widehat K_b(n/d)$ in \eqref{profile} as the difference
of two products. At $q^j\parallel d$, $j\ge1$, their respective
local factors are
\begin{equation}\label{twisted}
 e(ub_q/q^j)H_{q,j}(u,b_q),\qquad
 e(ub_q/q^j)H^0_{q,j}(u,b_q),\qquad
 u\equiv n(d/q^j)^{-1}\pmod{q^j}.
\end{equation}
For $q\nmid d$ both factors are $M_q(b_q)$. At selected primes
split the latter as $1+(M_q(b_q)-1)$. Use $S$ for the selected
primes dividing $d$ together with the selected primes at which the
second summand is taken. Sum the resulting terms, including the
real part and the prefactor in \eqref{profile}, to define $Z_S$.

Indeed at each prime in $S$ the contribution to the absolute bound
is at most
\[
 \sup_b|M_q(b)-1|+\sum_{j\ge1}q^{3j/2}
   \sup_{u,b}\max\big(|H_{q,j}(u,b)|,|H^0_{q,j}(u,b)|\big)
 \ll q^{-3/2},
\]
where $u$ is a unit. At other primes one can use $1+O(q^{-3/2})$
and the sum over $n$ costs at most $\zeta(3/2)$. This proves
\eqref{decomp}, including the absolute convergence needed to form it.

\begin{lemma}\label{freqtwo}
Uniformly in the outside coordinates and the choice of
$\mathcal P$, for $q\in\mathcal P$ we have
\begin{equation}\label{dominant}
 q^{3/2}\int_{\Z_q} Z_{\{q\}}(b_q)e(-2b_q/q)\,\dd b_q
  =\frac{e(-3/8)}{\pi^3}\prod_{r\notin\mathcal P}M_r(b_r)
    +O\big(q^{-1/2}\log^2(2q)\big).
\end{equation}
In particular
$\Var_{b_q}Z_{\{q\}}\gg q^{-3}$ with an absolute implied constant.
\end{lemma}
\begin{proof}
After multiplication by $q^{3/2}$ the terms with $q\nmid d$ or
$q^2\mid d$ are $O(q^{-1/2}+q^{-3/2})$ by the preceding bounds.
Write $d=qD$ in the remaining terms. Here $(D,\prod_{r\in\mathcal P}r)=1$.
The factor $q^{3/2}$ from $d^{3/2}$ combines with our scaling to
give $q^3$. On the units, with $z=e(ub_q/q)$, the two factors
of \eqref{twisted} multiplied by $q^3$ are
\[
 \frac{R^2}{1-1/q}\,z+R^3(1+z^2),
 \qquad B_qR^2 z .
\]
They are bounded on nonunits as well, so in computing the integral
we may use $1+z+z^2$ and $z$ on all of $\Z_q$ with error $O(1/q)$.
This follows from \eqref{localhat} and the measure of the nonunits.

For the remaining sum, after scaling, an absolute majorant is
$C A(D)D^{-3/2}n^{-3/2}$ with $A(1)=1$, by the local bounds
in Lemma~\ref{fourierrow}. Its sum is bounded independently of
the conditioning. This also bounds the accumulated error in the
local replacement by $O(1/q)$. By \eqref{Aavg} the terms with
$D>q/5$ or $n>q/5$ cost $O(q^{-1/2}\log^2(2q))$.

For $D,n\le q/5$, a contribution at frequency $2/q$ must have
$n/D=2$ from $z$ or $n/D=1$ from $z^2$. Indeed the
congruences are $\pm n\equiv2D$ or $\pm2n\equiv2D\bmod q$,
including the conjugates from the real part. As $2n+2D<q$,
only the positive signs are possible, and the congruences are
equalities. Since $(n,D)=1$, both force $D=1$. At $n=2$ the two $z$ terms cancel, since the outside
factors are then identical. At $n=1$ only $z^2$ remains, with
coefficient as in \eqref{dominant}. The real part contributes a
factor $1/2$, cancelling the factor $2$ in \eqref{profile}.
Since $\prod_{r\notin\mathcal P} M_r(b_r)\ge\prod_r B_r=\mu_1>0$,
the variance bound follows by orthogonality.
\end{proof}

\subsection{Decay of the characteristic function}
Let $T=|t|$ be large and take all primes in
$[B T^{2/3},2B T^{2/3}]$ not dividing $l$ for $\mathcal P$, with
$B$ a sufficiently large absolute constant. Put $L=|\mathcal P|$.
For each $q\in\mathcal P$, \eqref{decomp} gives
$2T\|Z_{\{q\}}\|_\infty\le1$. Using an independent copy and
$1-\cos x\gg x^2$ for $|x|\le1$, Lemma~\ref{freqtwo} gives
\[
 1-\big|\E_{b_q}\exp(it Z_{\{q\}})\big|^2
 \gg T^2\Var_{b_q} Z_{\{q\}}\gg B^{-3}.
\]
Thus the moduli of the individual expectations are bounded by a
fixed $\rho<1$, which we take positive.

For $|S|\ge2$ expand $\exp(itZ_S)=1+E_S$, where
$\|E_S\|_\infty\le T\|Z_S\|_\infty$. In the product expansion,
if a collection of such sets has union $U$, one can still average
the singleton factors outside $U$ independently, gaining
$\rho^{L-|U|}$. Since $|U|$ is at most the sum of the sizes of the
chosen sets, the conditional characteristic function has modulus at most
\begin{align*}
 \rho^L\prod_{\substack{S\subseteq\mathcal P\\|S|\ge2}}
       (1+\rho^{-|S|}T\|Z_S\|_\infty)
 &\le \rho^L\exp\left(C T\sum_{j\ge2}\binom Lj(C'/T)^j\right)\\
 &\le \rho^L\exp\big(O(L^2/T)\big).
\end{align*}
By the prime number theorem $L\asymp T^{2/3}/\log T$ for large $T$
with $l$ fixed. The last exponent is $o(L)$. Averaging over the
outside coordinates proves \eqref{profiledecay}. Fourier inversion
gives the smooth density, and compactness follows from continuity
of $\mathcal V$ on the compact group.

\subsection{An effective distribution estimate}
For $0\le\alpha<1/2$ and a function $F$ on $\widehat{\Z}$ put
\[
 \|F\|_\alpha=\sum_{\gamma\in\mathbb Q/\Z}
     \operatorname{den}(\gamma)^\alpha|\widehat F(\gamma)| ,
 \qquad \operatorname{den}(0)=1 .
\]
We use this norm on absolutely convergent Fourier series.
It is submultiplicative since denominators are submultiplicative
under addition. We first verify that
\begin{equation}\label{wnorm}
 \|\mathcal V\|_\alpha<\infty\qquad(0\le\alpha<1/2).
\end{equation}
In the variable $b_q$, the unweighted sum of the absolute Fourier
coefficients of a residue class indicator is one. For $q\nmid d$,
\eqref{meansall} therefore gives $\|M_q\|_\alpha\le1+O(q^{-2+\alpha})$.
For $q^j\parallel d$ both factors in \eqref{twisted} have norm
$O(q^{-(3-\alpha)j})$. Indeed \eqref{localhat} and \eqref{twohat}
are bounded sums of indicators times characters of denominator
dividing $q^j$, with coefficients $O(q^{-3j})$. For $j=1$ at $2$
only parity is used. For $j=2$ the entries depend only on the
class modulo $4$. The weights $d^{3/2}$ in \eqref{profile} therefore
give a convergent majorant
$C\zeta(3/2)\prod_q(1+O(q^{-3/2+\alpha}))$. This proves \eqref{wnorm}.

Take $J$ consecutive positive terms in a single class modulo $l$.
Let $\Delta_J F$ denote the difference between their mean and the
conditional Haar mean in that class. Completing periods of characters
gives
\[
 |\Delta_J F|\le 2J^{-\beta}\|F\|_\beta,\qquad 0<\beta<1/2.
\]
For $0<\beta<\alpha<1/2$ decompose $\mathcal V=P+R$ into frequencies
of denominator at most $D$ and the rest. Both are real and
$\|R\|_\beta\le D^{\beta-\alpha}\|\mathcal V\|_\alpha$.
The function $\exp(itP)$ has period dividing the least common multiple
of the integers up to $D$, which is $\exp(O(D))$ by Chebyshev's bound.
Parseval on this finite group and Cauchy--Schwarz thus give
$\|\exp(itP)\|_\beta\le\exp(O(D))$, uniformly in $t$. Indeed if $l'$ is this least common multiple,
the sum of the moduli of the coefficients is at most $\sqrt{l'}$
and each weight is at most $(l')^\beta$. Applying the
power series to $\exp(itR)$ and integrating the derivative of
$\exp(it\mathcal V)$ from $0$ to $t$ now gives
\begin{equation}\label{profcf}
 |\Delta_J\exp(it\mathcal V)|
 \ll_{\alpha,\beta} |t| J^{-\beta}
   \exp\big(CD+C_{\alpha,\beta}|t|D^{\beta-\alpha}\big).
\end{equation}
Take $D=c_2\log J$ and $T=c_3(\log J)^{1+\alpha-\beta}$ with
successively small positive constants. For $|t|\le T$ the last
bound is $O(|t|J^{-\beta/2})$. Replacing $\mathcal V(m)$ in the
finite mean by $V_m/\sqrt m$ costs $O(|t|J^{-1/2}\log^2(2J))$,
as in the proof of \eqref{blockmean}.

For completeness let $F,G$ be the empirical and limiting distribution
functions, with characteristic functions $\phi,\psi$. Here we take
$\exp(itx)$ as Fourier kernel. Let $K_T(x)=T K(Tx)$, where $K$ is a nonnegative Schwartz
probability density with Fourier transform supported in $[-1,1]$.
Such a kernel is obtained by squaring the modulus of the inverse
transform of a smooth function supported in $[-1/2,1/2]$ and
normalizing. Convolve $F-G$ with $K_T$. The result is bounded in supremum norm by
\[
 C\int_{-T}^T|\phi(t)-\psi(t)|\,\frac{\dd t}{|t|},
\]
by Fourier inversion of the primitive. Both laws have bounded support.
To remove the convolution, choose $A>0$ so that $K$ has mass at
least $7/8$ in $[-A,A]$. At a point arbitrarily close to a positive
maximum of $F-G$ in absolute value, evaluate the convolution $A/T$
to the right. On the central part of the kernel monotonicity of $F$
and boundedness of $G'$ lose at most $2A\|G'\|_\infty/T$. The
remaining part costs at most $\|F-G\|_\infty/8$. For a negative
extremum shift to the left. It follows that
$\|F-G\|_\infty\ll_l T^{-1}+TJ^{-\beta/2}$. Taking
$1+\alpha-\beta>3/2-\epsilon$ proves \eqref{profdisc} in one
residue class. Combining the finitely many classes as in
\eqref{blockmean} proves Theorem~\ref{profilelaw}.

Equations \eqref{vasy} and \eqref{weightasy} also give the limiting
mean $\lambda_k\lambda_{k'}\E_{l,g}\mathcal V$ of
$V_{k,k';m}/\sqrt m$ in each class. In particular
Theorems~\ref{thm:variance} and~\ref{profilelaw}, together with
Corollary~\ref{meanorder}, prove Theorem~\ref{introlaw}.

\subsection{Distribution over the indices at a fixed prime}
Let $p$ tend to infinity through primes and choose $\alpha$ as in
the proof of \eqref{empirical} in Section~\ref{sec:moving}.
For comparison with the distribution in Theorem~\ref{profilelaw},
put $M=p^\alpha$, $h=m^{-4}$ and $X=X(y_m+h)$. Uniformly for
$M<m\le2M$,
\begin{align*}
 m^{3/2}\big(\sigma_p^2(y_m+m^{-4})-\sigma_p^2(y_m)\big)
 &=\frac{V_m}{\sqrt m}+O_\theta(M^{-5/2}(\log(2M))^{2/3})\\
 &=\mathcal V(m)+O_\theta(M^{-1/2}\log^2(2M)).
\end{align*}
Here $m^{-4}$ can be smaller than $p^{-4\alpha}$. We use
\eqref{twowindows}, which has no lower restriction on $h$,
and \eqref{allvar}. The two errors after scaling in the first line are
$O(m^{-5/2}(\log(2m))^{2/3})$ and $O_\theta(m^{3/2}X^{-\delta})=o(M^{-5/2})$.
On restricting to
$\gcd(m,l)=g$, the mean is
$\E_{l,g}\mathcal V+O_{l,\theta}(M^{-1/2}\log^2(2M))$ by
\eqref{blockmean}. The distribution function differs from that of
$f_{l,g}$ by $O_{l,\theta,\alpha,\epsilon}((\log p)^{-3/2+\epsilon})$.
Indeed we may shift the comparison point in \eqref{profdisc} by the
uniform error in either direction, since $f_{l,g}$ is bounded.

\fi
\end{document}